\documentclass[10pt,reqno]{amsart}

\usepackage[all]{xy}
\usepackage{float, comment}
\usepackage{lmodern}
\usepackage{needspace}
\usepackage{mathtools}
\usepackage{amsmath}
\usepackage{amsthm}
\usepackage{amssymb}
\usepackage{amsbsy}
\usepackage{amstext}
\usepackage{amsopn}
\usepackage{mathrsfs} 
\usepackage[mathscr]{eucal}
\usepackage{enumerate}
\usepackage{enumitem}
\usepackage{xcolor}
\usepackage{graphicx} 
\usepackage{scalerel}
\usepackage{microtype} 
\usepackage[margin=1in,marginparwidth=0.8in, marginparsep=0.1in]{geometry}
\usepackage[bookmarks=true, bookmarksopen=true, bookmarksdepth=3,bookmarksopenlevel=2, colorlinks=true, linkcolor=blue, citecolor=blue, filecolor=blue, menucolor=blue, urlcolor=blue]{hyperref}
\usepackage{tikz}
\usepackage[all]{xy}
\usepackage{xspace}
\usetikzlibrary{3d,arrows,calc,positioning,decorations.pathreplacing,matrix} 

\DeclareMathOperator{\cHom}{\mathscr{H}\text{\kern -3pt {\calligra\large om}}\,}

\let\emptyset\varnothing

\numberwithin{equation}{subsection}

\newtheorem{Theorem}{Theorem}[subsection]
\newtheorem{Proposition}[Theorem]{Proposition}
\newtheorem{Lemma}[Theorem]{Lemma}

\newtheorem{Corollary}[Theorem]{Corollary}

\theoremstyle{definition}
\newtheorem{Remark}[Theorem]{Remark}
\newtheorem{Example}[Theorem]{Example}
\newtheorem{Definition}[Theorem]{Definition}

\numberwithin{figure}{section}

\newcommand{\Coh}{\mathrm{Coh}}

\def\C{\mathrm{C}}

\def\F{\mathrm{F}}

\def\K{\mathrm{K}}
\def\L{\mathrm{L}}

\def\P{\mathrm{P}}
\def\Q{\mathrm{Q}}
\def\R{\mathrm{R}}

\def\T{\mathrm{T}}

\def\W{\mathrm{W}}
\def\X{\mathrm{X}}

\def\v{\mathrm{v}}
\def\w{\mathrm{w}}

\def\e{\mathrm{e}}

\def\m{\mathrm{m}}

\def\bbC{\mathbb{C}}

\def\bbG{\mathbb{G}}

\def\bbN{\mathbb{N}}

\def\bbQ{\mathbb{Q}}
\def\bbR{\mathbb{R}}

\def\bbZ{\mathbb{Z}}

\def\scrL{\mathscr{L}}

\def\scrO{\mathscr{O}}
\def\scrP{\mathscr{P}}

\def\scrX{\mathscr{X}}

\def\scrZ{\mathscr{Z}}

\def\frakL{\mathfrak{L}}
\def\frakM{\mathfrak{M}}

\def\calO{\mathfrak{O}}

\def\frakS{\mathfrak{S}}

\def\frakZ{\mathfrak{Z}}

\def\calA{\mathcal{A}}

\def\calC{\mathcal{C}}

\def\calE{\mathcal{E}}
\def\calF{\mathcal{F}}

\def\calM{\mathcal{M}}

\def\calO{\mathcal{O}}

\def\calR{\mathcal{R}}

\def\calT{\mathcal{T}}

\def\frakg{\mathfrak{g}}
\def\frakh{\mathfrak{h}}

\def\bfa{\mathbf{a}}

\def\bfc{\mathbf{c}}
\def\bfd{\mathbf{d}}
\def\bfe{\mathbf{e}}

\def\bfm{\mathbf{m}}

\def\bfr{\mathbf{r}}

\def\bfw{\mathbf{w}}

\def\bfy{\mathbf{y}}
\def\bfz{\mathbf{z}}

\def\bfA{\mathbf{A}}

\def\bfC{\mathbf{C}}
\def\bfD{\mathbf{D}}
\def\bfE{\mathbf{E}}
\def\bfF{\mathbf{F}}
\def\bfG{\mathbf{G}}

\def\bfM{\mathbf{M}}

\def\bfP{\mathbf{P}}
\def\bfQ{\mathbf{Q}}
\def\bfR{{\mathbf{R}}}

\def\bfT{\mathbf{T}}
\def\bfU{\mathbf{U}}

\def\bfW{\mathbf{W}}

\def\bfZ{\mathbf{Z}}

\def\comega{{{\check \omega}}}
\def\calpha{{{\check\alpha}}}

\def\cbfw{{{\check\bfw}}}
\def\cbfz{{{\check\bfz}}}

\def\bcfQ{{\check\bfQ}}
\def\bcfP{{\check\bfP}}

\def\blambda{{{\pmb\lambda}}}

\def\bmu{{{\pmb\mu}}}
\def\bnu{{{\pmb\nu}}}
\def\bomega{{{\pmb\omega}}}
\def\balpha{{{\pmb\alpha}}}
\def\bcomega{{\check{\pmb{\omega}}}}
\def\bcalpha{{\check{\pmb{\alpha}}}}

\def\lf{{\operatorname{lf}\nolimits}}

\def\Det{\operatorname{Det}\nolimits}
\def\Irr{\operatorname{Irr}\nolimits}

\def\dim{\operatorname{dim}\nolimits}
\def\mod{\operatorname{mod}\nolimits}
\def\nilp{\operatorname{nil}\nolimits}

\def\Coh{\operatorname{Coh}\nolimits}

\def\Ker{\operatorname{Ker}\nolimits}

\def\det{{{\operatorname{det}}}}

\def\Res{\operatorname{Res}\nolimits}

\def\id{\operatorname{id}\nolimits}

\def\Spec{\operatorname{Spec}\nolimits}
\def\Max{\operatorname{Max}\nolimits}

\def\hw{{\operatorname{hw}\nolimits}}
\def\ld{{\ell\!\operatorname{d}\nolimits}}

\def\Ad{\operatorname{Ad}\nolimits}

\def\wt{\operatorname{wt}\nolimits}

\def\ch{\operatorname{ch}\nolimits}
\def\c1{\operatorname{c_1}\nolimits}

\def\gr{\operatorname{gr}\nolimits}
\def\GL{\operatorname{GL}}
\def\-{{{\text{-}}}}
\DeclareMathOperator{\calHom}{\mathscr{H}\text{\kern -3pt {\calligra\large om}}\,}
\def\Fl{{{\calF\ell}}}
\def\dG{{{\dot G}}}
\def\dH{{{\dot H}}}

\def\dbG{{{\dot\bfG}}}

\def\tG{{{\tilde G}}}

\usepackage{scalerel}
\newcommand\Wedge{\scalerel*{\bigwedge}{j}}

\def\bfzeta{{{\pmb\zeta}}}
\def\bGm{{{\pmb\bbG_m}}}

\newcommand{\llb}{[\![}
\newcommand{\rrb}{]\!]}
\newcommand{\llp}{(\!(}	
\newcommand{\rrp}{)\!)}

\def\r{{\bf{r}}}

\def\L{\Lambda}

\def\F{{\sf{F}}}

\def\loc{{\ell oc}}

\def\-{{{\text{-}}}}

\def\dalpha{{{\underline\alpha}}}
\def\dbeta{{{\underline\beta}}}
\def\dmu{{{\underline\mu}}}
\def\dlambda{{{\underline\lambda}}}

\def\dV{{{\underline V}}}
\def\dW{{{\underline W}}}
\def\dv{{{\underline v}}}
\def\dw{{{\underline w}}}
\def\dvv{{{\underline\v}}}

\def\dd{{{\mathrm{d}}}}
\def\dww{{{\underline\w}}}
\def\dI{{{\underline I}}}

\def\dE{{{\underline E}}}
\def\dG{{{\underline G}}}
\def\dN{{{\underline N}}}

\def\dQ{{{\underline Q}}}
\def\dC{{{\underline\C}}}
\def\dc{{{\underline c}}}
\def\dfrakg{{{\underline\frakg}}}

\def\dii{{{\underline i}}}
\def\djj{{{\underline j}}}

\def\Gr{\mathrm{Gr}}

\def\calF{{\mathcal{F}}}

\def\cN{{\mathcal{N}}}

\DeclareMathOperator{\Hom}{Hom}

\DeclareMathOperator{\End}{End}

\begin{document}

\title[Shifted affine quantum groups and ordered crystals]{Shifted affine quantum groups and crystals}

\author{M. Varagnolo} 
\address{\scriptsize{M.V. : ~CY Cergy Paris Universit\'e,  95302 Cergy-Pontoise, France,
UMR8088 (CNRS), ANR-24-CE40-3389 (GRAW).}}
\author{E. Vasserot} 
\address{\scriptsize{E.V. :~Universit\'e Paris Cit\'e, 75013 Paris, France, UMR7586 (CNRS), 
ANR-24-CE40-3389 (GRAW).
}}
\subjclass[2010]{17B37, 19E08, 81R10}

\begin{abstract}
We construct an explicit embedding of the crystal of simple objects
in the Coulomb truncation $\scrO^\rho$ of category $\scrO$ of a shifted affine quantum
group of finite type into a monomial crystal of unfolded symmetric type.
We characterize its image recursively using lowering crystal operators. 
The proof uses the Kashiwara-Saito crystal and our previous work  where we provided  an equivalence 
 of $\scrO^\rho$ with a module category over some quiver Hecke algebras.
At the decategorified level, it identifies  the Grothendieck group of $\scrO^\rho$  with a finite dimensional module 
over the unfolded simple Lie algebra. 
We also define a change of truncation functor on $\scrO^\rho$.
\end{abstract}

\maketitle
\setcounter{tocdepth}{1}
\tableofcontents

\bigskip\section{Introduction}

\medskip\subsection{Presentation}

We study the integral category $\scrO$ of geometric truncations of
shifted quantum affine groups associated with a symmetrizable Cartan
matrix $\bfC$ of finite type. Shifted quantum affine groups were
introduced in \cite{FT19}. Their category $\scrO$ is studied in \cite{H23}. We use the geometric
quotients given by the quantized K-theoretic Coulomb branches with
symmetrizers \cite{BFNa,BFNb,BFNc,NW23,VV25}.

Let $\dfrakg$ be the simple Lie algebra of unfolded type. For a truncation parameter $\rho$, the
algebra comparison of \cite{VV25} identifies $\scrO^\rho$ with a
category of nilpotent modules over a cyclotomic 
quiver Hecke algebra. It identifies the Grothendieck group $K(\scrO^\rho)$ with 
a $\dfrakg$-submodule ${}^0\!D(\rho)$ of a tensor product $D(\rho)$ of
irreducible finite dimensional modules. 
We compute the crystal basis ${}^0\!B(\rho)$ of ${}^0\!D(\rho)$, 
labelled by   simple objects in $\scrO^\rho$
in terms of their highest $\ell$-weights.

To do this, we introduce a monomial crystal
$(\calM,\tilde e_\dii,\tilde f_\dii)$. The 
highest $\ell$-weight of a simple module $L(\rho,\gamma)$  in $\scrO^\rho$ is encoded by the monomial
$\bfz_{\rho,\gamma}=\bfz_\rho\bfa_\gamma^{-1}$ in $\calM$, where $\rho$ is the truncation (or flavour) 
parameter and $\gamma$ a gauge parameter.
For any subset $S\subseteq\calM$, let $\mathscr F(S)$ be its closure under
lowering crystal operators $\tilde f_\dii$. We prove the following in Theorem~\ref{thm:Main3},
answering a conjecture in \cite[Conj.~4.4.7]{VV25}.

\begin{Theorem}
Let $\rho$ be a truncation parameter.
\begin{enumerate}[label=$\mathrm{(\alph*)}$,leftmargin=8mm,itemsep=1mm]
\item The map $\chi_\rho:L(\rho,\gamma)\mapsto\bfz_{\rho,\gamma}$
is a strict embedding ${}^0\!B(\rho)\hookrightarrow\calM$ of crystals.
Its image $\calM(\bfz_\rho)$ contains the connected component of
$\bfz_\rho$.
\item Write $\bfz_\rho=\prod_{a=1}^s\bfz_{i_a,k_a}$, with the factors
ordered so that
$k_1-2d_{i_1}\geqslant\cdots\geqslant k_s-2d_{i_s}$, where $d_i$ are
the normalized symmetrizers of $\bfC$. If we define
$B_0=\{1\}$ and $B_a=\mathscr F(\bfz_{i_a,k_a}B_{a-1})$, then we have 
\[ \calM(\bfz_\rho)=B_s.
\]
\end{enumerate}
\end{Theorem}

To prove (a), we first compare the monomial crystal operators
with the Kashiwara-Saito ones, and, then, we compare the latter with the
crystal operators of the quiver Hecke module category.
To do this, we attach to a simple module a $\bbZ$-flag which produces the Kashiwara-Saito string parameters. 
In \S\ref{sec:module-recursion} we deduce a recursive formula to determine the module ${}^0\!D(\rho)$
without computing the whole crystal.
Remark~\ref{rmk:B2-A3-distinct}(b) shows that the
module ${}^0\!D(\rho)$ is not only attach to
the unfolded Cartan matrix and the framing monomial :
it depends also on the original Cartan datum.

In simply laced types, monomial crystals were
introduced in \cite{KTWWY19a} to describe the highest
weights of truncated shifted Yangians, see also
\cite{KTWWY19b}.
By \cite[Thm.~2.2]{KTWWY19a}, a product of fundamental
monomial crystals is a subcrystal of the ambient
monomial crystal. This property fails in non symmetric
types, as shown in Remark~\ref{rmk:B2-A3-distinct}(a).
The  recursion in our theorem replaces this
product construction. 
The proof of loc.~cit. do not adapt to non symmetric types.
A key (new) ingredient of our proof
is the comparison with the Kashiwara-Saito crystal
associated with the unfolded graph enlarged by the
framing vertices.

In Section \ref{sec:geometric-crystal} we  give a geometric interpretation of our monomial
crystal in terms of irreducible components of a Lagrangian variety in  a Nakajima quiver variety of unfolded type.
For symmetric types one recovers the description in \cite{KTWWY19a}. 
Note that, in general, this Lagrangian variety can not be described as the attractive variety of a one parameter group, or
via graded quiver varieties.

We also prove the following change of truncation result in
Theorem~\ref{thm:onto}.

\begin{Theorem}
Let $\rho$ and $\rho'$ be truncation parameters with
$\bfz_{\rho'}=\bfz_{\rho,\gamma}$ for some gauge parameter $\gamma$.
There is a surjective algebra homomorphism
$\varepsilon:\calA^\rho\to\calA^{\rho'}$ which, on
Cartan algebras,  is the specialization to 
$G'\times\{\zeta^{2\gamma}\}\subset G$.
The pullback by $\varepsilon$ embeds $\scrO^{\rho'}$ into
$\scrO^\rho$.
\end{Theorem}

\medskip\subsection{Plan of the paper}

Section~2 introduces the quiver Hecke algebras and their
integral form associated with the unfolded quiver. 

Section~3 constructs
and studies Coulomb branches with symmetrizers, including Levi
restriction, forgetting matter, the K\"unneth homomorphism and partial
Fourier transform. 

Section~4 relates the  shifted truncated category
$\scrO^\rho$ to the quiver Hecke algebra module category  and describes its crystal
operators using Webster's tensor product algebras.

Section~5 introduces the monomial crystal, states the main theorem and
gives the recursive computation of ${}^0\!D(\rho)$. 
Then, we prove the
crystal embedding by comparison with the
Kashiwara-Saito crystal, and the recursion. 
Finally, we give a geometric
realization by irreducible components of a Lagrangian subvariety of
the unfolded quiver variety. 

Section~6 proves the change of truncation result.

 Appendix~A
recalls the Morita equivalences used in Section~4 and their transport
of functors. Appendices~B and C establish the identities needed for
partial Fourier transform and change of truncation, respectively.

\medskip\subsection{Notation}

Unless specified otherwise, all vector spaces, schemes or stacks are defined over $\bbC$.
 For any ordinary algebra $A$ let $A$-mod denote the category of all finitely generated ordinary $A$-modules.
Let $\calO=\bbC\llb z\rrb $ and $K$ its fraction field.
Let $K(\calC)$ denote the complexified Grothendieck group of an Abelian category $\calC$.
Taking $\calC$ to the category of finite dimensional rational representations of an affine group $G$,
we get $K(\calC)=R_G$ the complexified representation ring of $G$.
We abbreviate $H^\bullet_G=H^\bullet(BG,\bbC)$.
Given a coweight $\gamma$ of $G$, we write $z^\gamma$ for the element
$\gamma(z)$ in $G$ for any $z\in\bbC^\times$.
We may abbreviate $\gamma$ for $z^\gamma$ if no confusion is possible.
For each integers $d$, $\ell$, $m$ we will abbreviate $\ell\equiv_dm$ for $\ell-m\in d\bbZ$.
For any ring $R$ and any set $I$ let $RI\subset I^R$ denote the set of $I$-tuple of elements of $R$ with finite support.
In particular, let $\delta_i\in RI$ be the Dirac function at $i$ for each $i\in I$.
For each finite dimensional $I$-graded vector space $V$ let $\dim_IV$ be the dimension vector in $\bbN I$.
We abbreviate $\bullet=\Spec(\bbC)$.
We will always write a product in  the increasing order.
In particular if $a>b$ then we set
$\prod_{n=a}^b(...)=1.$

\bigskip\section{Quiver Hecke algebras}

\medskip\subsection{Preliminaries on quivers}\label{sec:Quivers}
For any connected finite quiver $Q=(I,E)$ with sets of vertices and arrows $I$ and $E$,
let $Q_f=(I_f,E_f)$ be the corresponding framed quiver.
The set of vertices is $I_f=I\times\{\circ, $\,\scalebox{0.6}{$\Box$}$\}$,
the set of arrows  $E_f$ consists of one arrow $(i,\circ)\to (j,\circ)$ for each arrow $i\to j$ in $E$,
and one arrow $(i,$\,\scalebox{0.6}{$\Box$}$)\to (i,\circ)$ for each vertex $i\in I$.
We will abbreviate $i\to j$ for $i\to j\in E$.
Let $Q'=(I,E')$ and $\overline Q=(I,\overline E)$
be the opposite and the double quiver.
Given finite dimensional $I$-graded vector spaces 
$$V=\bigoplus_{i\in I}V_i,\quad
W=\bigoplus_{i\in I}W_i,$$
the  representation space of $Q_f$ in $W\oplus V$ is the space of linear maps
\begin{align}\label{Rep}N_{V,W}=\Hom_I(W,V)\oplus\End_E(V)\end{align}
where
\begin{align*}
\Hom_I(W,V)=\bigoplus_{i\in I}\Hom(W_i,V_i),\quad
\End_E(V)=\bigoplus_{i\to j\in E}\Hom(V_i,V_j)
\end{align*}
Let $T_V$ and $T_W$ be the diagonal maximal tori in 
\begin{align}\label{G}
G_V=\prod_iG_{V_i}
,\quad
G_W=\prod_i\GL(W_i).
\end{align}
We abbreviate
$G=G_V$
and
$T=T_V.$
We assume that the quiver $Q$ is of finite type.
Let $\C$ be its Cartan matrix.
Set 
\begin{align}\label{lam1}
\alpha=\dim_IV
,\quad
\lambda=\dim_IW
,\quad
\alpha=\sum_{i\in I}a_i\delta_i
,\quad
\lambda=\sum_{i\in I}l_i\delta_i
,\quad
\mu=\lambda-\C\cdot\alpha.
\end{align}
Note that
$a_i=\dim V_i$ and
$l_i=\dim W_i$.
Let $\Lambda_V$ and $\Lambda_W$
be the sets of coweights of $T_V$  and $T_W$.
Set
\begin{align}\label{GTLL2}
\Lambda_\alpha=\Lambda_V,\quad
\Lambda_\lambda=\Lambda_W.
\end{align}
Let $\Lambda_\alpha^+$ denote the cone of dominant coweights.
The affine group $G\times G_W$ acts on the representation space $N_{V,W}$ in the obvious way.
Let 
$ (g, x)\mapsto g\cdot x$
denote the action map.
We abbreviate
\begin{align}\label{N}
N=N_\mu^\lambda=N_{V,W}.\end{align}
A point in $N$ is a tuple $x=(A,B)$ where 
\hfill
\begin{enumerate}[label=$\mathrm{(\alph*)}$,leftmargin=8mm,itemsep=1mm]
\item
$A=(A_i\,;\,i\in I)$ is a tuple of maps $W_i\to V_i$ for each vertex $i\in I$, 
\item 
$B=(B_h\,;\,h\in E)$ is a tuple of maps $V_i\to V_j$ for each arrow $h:i\to j$ in $E$.
\end{enumerate}

Let $\frakg$ be the complex simple Lie algebra of type $\C$.
For each $i\in I$ let $\omega_i$ be the $i$th fundamental coweight, $\alpha_i$ the simple coroot,
and $\comega_i$, $\calpha_i$ the corresponding fundamental weights and simple roots.
Let $D(\lambda)$ be the irreducible $\frakg$-module with highest weight $\sum_{i\in I}l_i\,\comega_i$.
Given a sequence $w=(w_l)$ of dimension vectors in $\bbN  I$ with finite support,  we define
\begin{align}\label{Llambda}D(w)=\bigotimes_l D(w_l).\end{align}
For any $\frakg$-module $M$ and any weight $\mu$,
let $M_\mu$ be the set of elements of $M$ of weight $\mu$.

\medskip\subsection{Quiver Hecke algebras}\label{sec:CQH}
In this section we recall the definition of $\bbZ$-weighted QH algebras.  
Set $I^\bullet=I\times\bbZ.$
We fix a $\bbZ$-grading $(W^k)$ on the $I$-graded vector space $W$.
Choosing this grading is the same as choosing an $I^\bullet$-graded
refinement of $W$, i.e., an $I^\bullet$-grading on $W$ compatible with its $I$-grading.

Let $\Fl_\alpha$ be the set of $\bbZ$-flags (i.e., $\bbZ$-weighted flags)
of $I$-graded vector subspaces of $V$, with its obvious algebraic structure.
A point of $\Fl_\alpha$ is a sequence of $I$-graded vector subspaces 
$F=(F^{\leqslant k})$ with $F^{\leqslant k}=0$ if $k\ll 0$, $F^{\leqslant k}\subseteq F^{\leqslant k+1}$ for all $k\in\bbZ$,
and  $F^{\leqslant k}=V$ if $k\gg 0$.
Set  $F^k=F^{\leqslant k}/F^{<k}$. 
We define the dimension sequence of the $\bbZ$-flag $F$ to be the sequence $\dim_IF=(v_k)$ such that $v_k=\dim_IF^k$.
Let $\scrP(\alpha)$ denote the set of all dimension sequences in $(\bbN I)^\bbZ$ with sum  $\alpha$.
The space $\Fl_\alpha$ is a disjoint union of infinitely many connected components labelled by the set
$\scrP(\alpha)$ such that, for each $v\in\scrP(\alpha)$, we have
\begin{align}\label{flag}\Fl_v=\{F\in\Fl_\alpha\,;\,\dim_IF=v\}.\end{align}
Let $w\in\scrP(\lambda)$ be the dimension sequence of $(W^k)$, i.e., the sequence $(w_k)$ such that $w_k=\dim_IW^k$.
We consider the scheme
\begin{align}\label{X}
\scrX_\mu^w=\{(F,A,B)\in \Fl_\alpha\times N\,;\,
A(W^{\leqslant k})\subset F^{\leqslant k}\,,\,
B(F^{\leqslant k})\subset F^{< k}\,,\,
\forall k\in\bbZ\}
\end{align}
It is the disjoint union of the smooth $G$-equivariant quasi-projective varieties
\begin{align}\label{XV}
\scrX_v^w=\{(F,A,B)\in \scrX_\mu^w\,;\,F\in\Fl_v\}
,\quad
v\in\scrP(\alpha).
\end{align}
Forgetting the $\bbZ$-flag $F$ yields the morphism
\begin{align}\label{XN1}\pi_\mu^w:\scrX_\mu^w\to N.\end{align}
Its restriction to every fixed component $\scrX_v^w$ is projective:
the incidence conditions are closed in $\Fl_v\times N$ and $\Fl_v$ is
projective. The infinite disjoint union itself is not a projective
morphism of finite type schemes. All constructions below are made
componentwise, with finite sums of the diagonal idempotents as local
units.
Let $\scrZ_\mu^w$ and $\scrZ_{v,v'}^w$ be the fibered products 
$$\scrZ_\mu^w=\scrX_\mu^w\times_{N} \scrX_\mu^w
,\quad
\scrZ_{v,v'}^w=\scrX_v^w\times_{N} \scrX_{v'}^w$$

We now define the convolution algebra.
Let $d_v^w=\dim\scrX_v^w$.
The $G$-equivariant Borel-Moore homology space of $\scrZ_\mu^w$ is the $\bbZ$-graded vector space 
$H_{[\bullet]}^G(\scrZ_\mu^w,\bbC)$ such that
$$H_{[k]}^G(\scrZ_\mu^w,\bbC)=\bigoplus_{v,v'\in\scrP(\alpha)}H_{2d_v^w+k}^G(\scrZ_{v,v'}^w,\bbC)
,\quad
k\in\bbZ.$$  
The closed embedding of each $\scrZ_{v,v'}^w$ in the smooth ordinary
product $\scrX_v^w\times\scrX_{v'}^w$ gives the usual convolution
product as in \cite{VV11}; properness of the maps with a fixed
intermediate $\bbZ$-flag type makes the pushforward well-defined. The
Steinberg fibre products $\scrZ_{v,v'}^w$ need not be smooth.
Taking direct sums gives an $H_G^\bullet$-bilinear convolution product
on $H_{[\bullet]}^G(\scrZ_\mu^w,\bbC)$.
This defines a $\bbZ$-graded $H^\bullet_G$-algebra, noted $\bfR_\mu^w$.
We call $\bfR_\mu^w$
the $\bbZ$-weighted quiver Hecke algebra.

\begin{Proposition}\label{prop:sink}
Let primes denote the data obtained by reversing a subset of arrows
and replacing $<k$ by $\leqslant k$ on those arrows in \eqref{X}.
Partial Fourier transform gives an $H_G^\bullet$-algebra isomorphism
$$\bfR_\mu^w\cong(\bfR_\mu^w)'$$ preserving the diagonal idempotents.
\end{Proposition}

\begin{proof}
For $h:i\to j$, the trace pairing gives, with all conditions imposed
for every $k$,
\[
 \{B:B(F_i^{\leqslant k})\subseteq F_j^{<k}\}^{\perp}
 =\{B:B(F_j^{\leqslant k})\subseteq F_i^{\leqslant k}\}.
\]
Write $\pi_v=\pi_\mu^w|_{\scrX_v^w}$.
By \cite[\S2.4, Lem.~2.10]{MM25}, the relative Fourier transform
identifies $(\pi_v)_*\bbC[d_v^w]$ with
$(\pi'_v)_*\bbC[d'_v]$.
\end{proof}

Next, we define the cyclotomic quotient of $\bfR_\mu^w$.
For each sequence $v\in\scrP(\alpha)$ the fundamental class of the diagonal in
$\scrX_v^w\times\scrX_v^w$ is an idempotent 
\begin{align}\label{eQH1}e_{w,v}\in\bfR_\mu^w\end{align} 
It is homogeneous of degree zero for the $\bbZ$-grading.
Set
$$\max(v)=\max\{k\in\bbZ\,;\,v_k\neq 0\}\in\bbZ\cup\{-\infty\}.$$
The cyclotomic ideal in  $\bfR_\mu^w$ is the two sided ideal 
generated by the idempotents $e_{w,v}$ such that
\begin{align*}\max(w)<\max(v)\end{align*}
Taking the quotient we get the $\bbZ$-graded $H^\bullet_G$-algebra
$\bfT_\mu^w$. 
We abbreviate
\begin{align}\label{cyclo}
\bfR^w=\bigoplus_\mu\bfR_\mu^w
,\quad
\bfT^w=\bigoplus_\mu\bfT_\mu^w.
\end{align}

We need some completion of the quiver Hecke algebras.
To define these completions, 
let $H_G^{+}\subset H_G^\bullet$ be the augmentation ideal.
The completion is taken on each matrix corner, with local units:
\begin{align}\label{completion}
\widehat\bfR_\mu^w
=\bigoplus_{v,v'}\lim_k
\frac{e_{w,v}\bfR_\mu^w e_{w,v'}}
{(H_G^+)^k e_{w,v}\bfR_\mu^w e_{w,v'}}.
\end{align}
Since the convolution product is $H_G^\bullet$-bilinear, the completion $\widehat\bfR_\mu^w$ 
is a topological algebra.

Finally, we consider the module categories. All modules are unital, meaning that $M=\bigoplus_v e_{w,v}M$. 
For a completed algebras, the continuity is understood cornerwise, i.e., after truncation with a finite number of idempotents
\eqref{eQH1}.
A smooth representation $M$ over $\widehat\bfR_\mu^w$ is a 
discrete module with a continuous action.
A nilpotent module of $\bfR_\mu^w$ is
a representation which extends to a smooth representation
of $\widehat\bfR_\mu^w$. 
For any module $M$ over  $\bfR_\mu^w$ and any sequence $v$, we call the subspace
$e_{w,v} M$ the $\ell$-weight subspace of $M$.
Let  $\bfR_\mu^w\-\nilp$ be the category of finitely generated nilpotent modules
with finite dimensional $\ell$-weight spaces.

Similarly, for any module $M$ over  $\bfT_\mu^w$ and any sequence $v$, we call the subspace
$e_{w,v} M$ the $\ell$-weight subspace of $M$, and we define
$\bfT_\mu^w\-\nilp$ to be the category of finitely generated nilpotent $\bfT_\mu^w$-modules
with finite dimensional $\ell$-weight spaces.
For $v\in\scrP(\alpha)$ we define 
$|v_k|=\sum_{i\in I}v_{k,i}$ and put
$$\chi(v)=\sum_k k\,|v_k|.$$
A nonzero space $e_{w,v}M$ has {highest charge} if
$$e_{w,v'}M=0\quad\text{for every }v'\in\scrP(\alpha)
\text{ with }\chi(v')>\chi(v).$$
 Highest $\ell$-weights for the quantum group
will be defined using its positive currents.
The comparison with the charge
description is given in \S\ref{sec:LCB1}.

\medskip\subsection{Non symmetric Cartan datum}\label{sec:NSCD}
Let $\bfC=(\bfc_{ij}\,;\,i,j\in I)$ be a Cartan matrix and $\bfD=(\bfd_i\,;\,i\in I)$ a symmetrizer of $\bfC$.
The $\bfd_i$'s are positive integers such that $\bfd_i\bfc_{ij}=\bfd_j\bfc_{ji}$.
Let 
$$\bfd=\gcd(\bfd_i\,;\,i\in I)
,\quad
\bfd_{ij}=\gcd(\bfd_i,\bfd_j)
,\quad
d_i=\bfd_i/\bfd
,\quad
d_{ij}=\gcd(d_i,d_j)
,\quad
b_{ij}=d_i\bfc_{ij}.$$
Let $\pmb\frakg$ be the complex simple Lie algebra with Cartan matrix $\bfC$.
For each $i\in I$ let $\bomega_i$ be the $i$th fundamental coweight and $\balpha_i$ the simple coroot.
Let $\bcomega_i$ and $\bcalpha_i$ be the corresponding fundamental weights and simple roots.
We write 
$$\bfP=\bigoplus_{i\in I}\bbZ\bomega_i
,\quad
\bfP_+=\bigoplus_{i\in I}\bbN\bomega_i
,\quad
\bfQ=\bigoplus_{i\in I}\bbZ\balpha_i
,\quad
\bfQ_+=\bigoplus_{i\in I}\bbN\balpha_i
$$
and
$$
\bcfP=\bigoplus_{i\in I}\bbZ\bcomega_i
,\quad
\bcfP_+=\bigoplus_{i\in I}\bbN\bcomega_i
,\quad
\bcfQ=\bigoplus_{i\in I}\bbZ\bcalpha_i
,\quad
\bcfQ_+=\bigoplus_{i\in I}\bbN\bcalpha_i.$$
The reflexive, symmetric and transitive closure of the relation in $I^\bullet$ given by
$$(i,r)\sim(j,s)\iff (b_{ij}\neq 0 \ \text{and}\ s=r+b_{ij})$$
has two equivalences classes, see \cite{HL16}.
Let
${}^0\!I$ 
be one of these equivalences classes, and
$\dI$ be
the subset of $I^\bullet$ given by
\begin{align*}
\dI=\{(i,r)\in{}^0\!I\,;\,i\in I\,,\,r\in[1,2\bfd_i]\}.
\end{align*}
Let $Q=(I,E)$ and $\dQ=(\dI,\dE)$ be simply laced quivers such that
\hfill
\begin{enumerate}[label=$\mathrm{(\alph*)}$,leftmargin=8mm,itemsep=1mm]
\item[$\bullet$]
$i\to j\in E$ or $j\to i\in E\iff \bfc_{ij}<0$,
\item[$\bullet$]
$\dE=\{(i,r)\to(j,s)\,;\,i\to j\in E\,,\,s-r+b_{ij}\in 2\bfd_{ij}\cdot\bbZ\}$ 
\end{enumerate}
Since the quiver $Q$ is simply laced, for each arrow $h:i\to j$ we may write $B_{ji}=B_h$ for each representation $(B_h)$ of $Q$.
Let $\C=(c_{ij}\,;\,i,j\in I)$ be the Cartan matrix of $Q$ and $\dC=(\dc_{ij}\,;\,i,j\in I)$ the Cartan matrix of $\dQ$.
Let $\dfrakg$ be the complex simple Lie algebra of type $\dC$.
The Lie algebra $\dfrakg$ is the unfolding of $\pmb\frakg$.
We call $\dQ$ the unfolded quiver.
Unless specified otherwise we will assume that $\bfd=1$,
hence $\bfd_i=d_i$ for each $i\in I$.
We also use the bipartite orientation of
\cite[\S2.2.1]{VV25}, with arrows from short to
long vertices on unequal edges.
A spectral index $k$ at vertex $i$ has degree $k-s_i$ in the $\bbZ$-flag, where
\begin{align}\label{SI}
 s_i=\begin{cases}2&\text{at the short vertex of type $G_2$,}\\
 0&\text{otherwise.}\end{cases}
\end{align}
Since $s_i\in2d_i\bbZ$, colours are unchanged
\cite[Prop.~3.1.3]{VV25}.

\medskip\subsection{Integral  quiver Hecke algebras}\label{sec:IQHA}
Let the quiver $\dQ=(\dI,\dE)$ be as in \S\ref{sec:NSCD}.
For any finite dimensional $\dI$-graded vector spaces $\dV$ and $\dW$, we define
\begin{align}\label{dlam1}
\dalpha=\dim_{\dI}\dV=\sum_{\dii\in \dI}a_\dii\delta_\dii
\quad
\dlambda=\dim_{\dI}\dW=\sum_{\dii\in \dI}l_\dii\delta_\dii
,\quad
\dmu=\dlambda-\dC\cdot\dalpha\end{align}
We apply the construction in \S\ref{sec:CQH} with $Q$ replaced by $\dQ$ :
We define
\begin{align}\label{dN} 
\dN=\dN_\dmu^\dlambda=
\Hom_\dI(\dW,\dV)\oplus\End_\dE(\dV),
\end{align} 
the $\dG$-equivariant quasi-projective varieties 
$\scrX_\dmu^\dw$ and $\scrX_\dv^\dw$ are as in \eqref{X} and \eqref{XV}.
We set
\begin{align*}\scrZ_\dmu^\dw=\scrX_\dmu^\dw\times_{ \dN} \scrX_\dmu^\dw
,\quad
\scrZ_{\dv,\dv'}^\dw=\scrX_\dv^\dw\times_{ \dN} \scrX_{\dv'}^\dw
\end{align*}
The $\dG$-equivariant Borel-Moore homology of $\scrZ_\dmu^\dw$ is a $\bbZ$-graded $H^\bullet_\dG$-algebra for the convolution 
product. Set 
$$\bfR_\dmu^\dw=H_{[\bullet]}^\dG(\scrZ_\dmu^\dw,\bbC)$$
and let $\bfT_\dmu^\dw$ be the cyclotomic quotient of $\bfR_\dmu^\dw$ defined in \eqref{cyclo}.

Next, we define the integral subalgebras
$${}^0\bfR_\dmu^\dw\subset \bfR_\dmu^\dw
,\quad
{}^0\bfT_\dmu^\dw\subset\bfT_\dmu^\dw$$
as follows.
Recall that $\dI^\bullet=\dI\times\bbZ$.
A pair $(\dii,k)\in\dI^\bullet$ with $\dii=(i,r)$  is called even if 
$k\equiv_{2d_i}r$.
A sequence of dimension vectors $\dw_k=\sum_\dii\dw_{k,\dii}\,\delta_\dii$ in $\bbN\dI$
is even if $\dw_{k,\dii}=0$ for each not even pair $(\dii,k)$.
Let 
$${}^0\scrP(\dlambda)\subset\scrP(\dlambda)$$ be the subset of all even sequences.
Now, assume that $\dw$ is even. 
Let ${}^0\!e_{\dw,\dmu}$ be the idempotent in $\bfR_\dmu^\dw$ or $\bfT_\dmu^\dw$ 
\begin{align}\label{idempotent0}
{}^0\!e_{\dw,\dmu}=\sum_{\dv\in{}^0\scrP(\dalpha)}e_{\dw,\dv}.
\end{align}
The integral (cyclotomic) $\bbZ$-weighted quiver Hecke algebra  is the subalgebra   given by
\begin{align}\label{0RT}
{}^0\bfR_\dmu^\dw={}^0\!e_{\dw,\dmu}\cdot\bfR_\dmu^\dw\cdot {}^0\!e_{\dw,\dmu}
,\quad
{}^0\bfT_\dmu^\dw={}^0\!e_{\dw,\dmu}\cdot\bfT_\dmu^\dw\cdot {}^0\!e_{\dw,\dmu}.
\end{align}
Taking the sum over all $\dmu$, we abbreviate
$${}^0\bfR^\dw=\bigoplus_\dmu{}^0\bfR_\dmu^\dw
,\quad
{}^0\bfT^\dw=\bigoplus_\dmu{}^0\bfT_\dmu^\dw.$$

We now recall the geometric realization of integral quiver Hecke algebras.
Let ${}^0\!\Fl_\dalpha$ be the set of all $\bbZ$-flags in $\Fl_\dalpha$ with even
dimension sequence.
Set
\begin{align}\label{0X}
\begin{split}
{}^0\scrX_\dmu^\dw=\{(F,A,B)\in \scrX_\dmu^\dw\,;\,F\in{}^0\!\Fl_\dalpha\}
\end{split}
\end{align}
The  $H_\dG^\bullet$-algebra ${}^0\bfR_\dmu^\dw$ 
 is the convolution algebra in Borel-Moore homology of the fibered product
 \begin{align}\label{Z-integral}{}^0\scrZ_\dmu^\dw={}^0\scrX_\dmu^\dw\times_{ \dN} {}^0\scrX_\dmu^\dw\end{align}
 The scheme ${}^0\scrX_\dmu^\dw$ is an union of connected components of $\scrX_\dmu^\dw$.
 Our goal is to recall in Proposition \ref{prop:X} the alternative description of those components given in \cite{VV25}.
 
Recall $\alpha$, $\lambda$, $\mu$ from \eqref{lam1}.
For any coweights
$$\gamma\in\Lambda_\alpha\otimes\bbQ
,\quad
\rho\in\Lambda_\lambda\otimes\bbQ$$
we view $\gamma$ and $\rho$ as $I$-tuples of coweights
$\gamma=(\gamma_i)$ and $\rho=(\rho_i)$
 of the tori $T_{V_i}$ and  $T_{W_i}$.
Thus $\gamma$ and $\rho$ are identified with tuples of rational numbers
$(\gamma_{i,r})$ and $(\rho_{i,s})$ in the obvious way.
We define
\begin{align}\label{evenrhogamma}
\begin{split}
{}^0\!\Lambda_\alpha&=\{\gamma\in\Lambda_\alpha\otimes\bbQ\,;\,(i,2d_i\gamma_{i,r})\in{}^0\!I\,,\,\forall i,r\},\\
{}^0\!\Lambda_\lambda&=\{\rho\in\Lambda_\lambda\otimes\bbQ\,;\,(i,2d_i\rho_{i,s})\in{}^0\!I\,,\,\forall i,s\}.
\end{split}
\end{align}
Fix
$\gamma\in{}^0\!\Lambda_\alpha$
and
$\rho\in{}^0\!\Lambda_\lambda$.
For each vertex $\dii=(i,r)$ in $\dI$ and each $k\in\bbZ$ we define the subspaces
$\dV_{\gamma,\dii}$ and $\dW_{\rho,\dii}$ of $V_i$ and $W_i$ given by 
\begin{align}\label{VW'}
\begin{split}
&\dV_{\gamma,\dii}=\Ker(\varepsilon^{2d_i\gamma_i}-\varepsilon^r)
,\quad
\dW_{\rho,\dii}=\Ker(\varepsilon^{2d_i\rho_i}-\varepsilon^r)\end{split}
\end{align}
and
\begin{align}\label{dbfVW}
\begin{split}
&\dV^k_{\gamma,\dii}=\Ker(\tau^{2d_i\gamma_i}-\tau^{k+s_i}\mid\dV_{\gamma,\dii})
,\quad
\dW^k_{\rho,\dii}=\Ker(\tau^{2d_i\rho_i}-\tau^{k+s_i}\mid\dW_{\rho,\dii})
\end{split}
\end{align}
where $\varepsilon=\exp(i\pi/d_i)$ and $\tau\in\bbC^\times$ is generic. 
Taking the sum over all vertices we get the $\dI^\bullet$-graded vector spaces $\dV_\gamma^\bullet$ and $\dW_\rho^\bullet$.
We also consider the $\bbZ$-flag of $\dI$-graded vector spaces $(\dV_\gamma^{\leqslant k})$ such that
$\dV_\gamma^{\leqslant k}=\sum_{l\leqslant k}\dV_\gamma^l.$
If the coweights $\gamma$ and $\rho$ are clear from the context we abbreviate 
\begin{align}\label{nogamma}
\dV=\dV_\gamma
,\quad
\dW=\dW_\rho
\quad
\dV^k=\dV_\gamma^k
,\quad
\dW^k=\dW_\rho^k
,\quad
\dV^{\leqslant k}=\dV_\gamma^{\leqslant k}.
\end{align}
Following \eqref{dlam1}, we denote the dimension vectors 
of the $\dI$-graded vectors space $\dV$, $\dW$ by
\begin{align}\label{dlam-refinement}
\dalpha,\dlambda\in\bbN\dI,\quad\dmu\in\bbZ\dI
\end{align} 
We will say that $\dalpha$, $\dlambda$, $\dmu$ refine $\alpha$, $\lambda$, $\mu$.
Let $\dG$ be the Levi subgroup of $G$  given by
\begin{align}\label{G'}
\dG=\prod_{\dii\in\dI}\GL(\dV_\dii)
\end{align}
We view $T$ as a maximal torus either in $G$ or in $\dG$.
So any coweight $\eta$ of $T$ decomposes as tuples of coweights
$(\eta_i)$ and $(\eta_\dii)$ of the tori $T_{V_i}$ and  $T_{\dV_\dii}$ where $i\in I$ and $\dii\in\dI$.
We set
\begin{align}\label{Lambda'}
\begin{split}
{}^0\!\Lambda_\dV
=\{\eta\in{}^0\!\Lambda_\alpha\,;\,\dV_\eta=\dV\}
=\{\eta\in{}^0\!\Lambda_\alpha\,;\,\eta_\dii\in \frac{r}{2d_i}(1,\ldots,1)+\bbZ^{a_\dii}\,,\,\forall \dii=(i,r)\in\dI\}
\end{split}
\end{align}
We say that $\eta$ is $\dG$-dominant if $\hat\eta_\dii=\eta_\dii-\frac{r}{2d_i}(1,\ldots,1)$ is a dominant coweight of $\GL(\dV_\dii)$ for each vertex $\dii\in\dI$.
Let ${}^0\!\Lambda_\dV^+$ be the set of all $\dG$-dominant even coweights in ${}^0\!\Lambda_\dV$.
For each $\tau\in\bbC^\times$ and $i\in I$ we set
\begin{align}\label{zeta-gamma}
\begin{split}
\tau^{2d_i\gamma_i}&=\text{diag}(\tau^{2d_i\gamma_{i,1}},\tau^{2d_i\gamma_{i,2}},\dots,\tau^{2d_i\gamma_{i,a_i}})
\end{split}
\end{align}
Taking the product over all vertices in $I$, we define
\begin{align}\label{tau-gamma}
\tau^{2\gamma}=(\tau^{2d_i\gamma_i})\in T,\quad
\tau^{2\tilde\gamma}=(\tau^{2\gamma}\,,\,\tau^2)\in\tilde T
,\quad
\tau^{2\dot\gamma}=(\tau^{2\tilde\gamma}\,,\,\tau^{2\rho})\in\dot T
\end{align}
We define $\tau^{2d_i\rho_i}$ and $\tau^{2\rho}$ similarly.
Taking $\varepsilon$ instead of $\tau$,
the group $\dG$ coincides with the centralizer of the element $\varepsilon^{2\gamma}$ in $G$ by \eqref{VW'}.
Let $\dG^{\eta}$ be the centralizer of $\tau^{\hat\eta}$  in $\dG$
and $\dG(\eta)$
 be the parabolic subgroup  of $\dG$ such that
\begin{align}\label{P}\dG(\eta)=\{g=(g_\dii)\in \dG\,;\,
 \lim_{\tau\to 0}\Ad(\tau^{-\hat\eta_\dii})(g_\dii) \text{\ exists\ in\ }\dG\ \text{for\ all}\ \dii\}
\end{align}
We abbreviate 
\begin{align}\label{0Lalpha}{}^0\!\Lambda_\dalpha={}^0\!\Lambda_\dV
,\quad
{}^0\!\Lambda_\dalpha^+={}^0\!\Lambda_\dV^+\end{align}
There is a bijection 
\begin{align}\label{v-gamma}
{}^0\!\Lambda_\dalpha^+\cong{}^0\scrP(\dalpha)
,\quad
\gamma\mapsto\dv_\gamma
\end{align} 
such that $\dv_\gamma$ is the sequence $(\dv_{\gamma,k})$
where $\dv_{\gamma,k}$ is the dimension vector of the $\dI$-graded vector space
$\dV_\gamma^k$ in \eqref{dbfVW}.
Similarly, we consider the sequence
\begin{align}\label{w-rho}
\dw_\rho\in {}^0\scrP(\dlambda)
\end{align}
given by $\dw_\rho=(\dw_{\rho,k})$ where $\dw_{\rho,k}$ is the dimension vector of the $\dI$-graded vector space
$\dW_\rho^k$ in \eqref{dbfVW}.
Let
$ \dN$ be the representation space in \eqref{dN}.
We abbreviate
\begin{align}\label{Xrhogamma}
\Fl_\gamma=\Fl_{\dv_\gamma}
,\quad
\scrX_\gamma^\rho=\scrX_{\dv_\gamma}^{\dw_\rho}
,\quad
\scrZ_{\gamma,\eta}^\rho=\scrX_{\dv_\gamma}^{\dw_\rho}\times_\dN\scrX_{\dv_{\eta}}^{\dw_\rho}
\end{align}
The map \eqref{XN1} yields a projective morphism $\scrX_\gamma^\rho\to  \dN$.
For each coweight $\eta\in{}^0\!\Lambda_\alpha$ we consider 
the $\dG(\eta)$-subvariety $ N_\eta^\rho$ of $\dN$ given by
\begin{align}\label{dNeta}
 N_\eta^\rho=\{(A,B)\in  \dN\,;\,A(\dW_\rho^k)\subset\dV_\eta^{\leqslant k}\,,\,
B(\dV_\eta^{\leqslant k})\subset\dV_\eta^{< k}\}
\end{align}

\begin{Proposition}\label{prop:X}
For each coweight $\eta\in{}^0\!\Lambda_\dalpha^+$
we have the following isomorphisms of $\dG$-varieties
$$\Fl_\eta\cong\dG/\dG(\eta)
,\quad
\scrX_\eta^\rho\cong\dG\times_{\dG(\eta)} N_\eta^\rho.$$
\qed
\end{Proposition}

\bigskip\section{Coulomb branches of 4D, N=2 quiver gauge theories with symmetrizers}

Let $Q=(I,E)$ be any quiver without 1-loops.
Fix $I$-graded vector spaces $V$ and $W$.

\medskip\subsection{BFN spaces with symmetrizers}
\label{sec:BFN1}
For each vertex $i\in I$  we abbreviate 
$$V_{i,\calO}=V_i\llb z_i\rrb
,\quad
V_{i,K}=V_i\llp z_i\rrp
,\quad
G_{V_i}=\GL(V_i)
,\quad
(G_{V_i})_\calO=G_{V_i}\llb z_i\rrb
,\quad
(G_{V_i})_K=G_{V_i}\llp z_i\rrp.$$
Then, we set $G_V=\prod_{i\in I}G_{V_i}$ and
\begin{align}\label{Hom-twist1}
\begin{split}
V_\calO=\bigoplus_{i\in I}V_{i,\calO}
,\quad
V_K=\bigoplus_{i\in I}V_{i,K}
,\quad 
G_\calO=\prod_{i\in I}(G_{V_i})_\calO
,\quad
G_K=\prod_{i\in I}(G_{V_i})_K
\end{split}
\end{align}
Following \cite[(3.1.1)]{VV25}, we define
\begin{align}\label{Hom-twist-intrinsic}
\begin{split}
\Hom_I(W_\calO,V_\calO)&=\bigoplus_{i\in I}\Hom_{\bbC\llb z_i\rrb }(W_{i,\calO},V_{i,\calO}),\\
\Hom_{E}(V_\calO,V'_\calO)&=\bigoplus_{i\to j\in E}\Hom_{\bbC\llb z^{-b_{ij}}\rrb }(V_{i,\calO},V'_{j,\calO}).
\end{split}
\end{align}
Here we set $z_i=z^{d_i}$, hence for any $i\neq j$ we have 
$z^{b_{ij}}=(z_i)^{\bfc_{ij}}=(z_j)^{\bfc_{ji}}.$
For each edge $i-j$ of the fixed finite-type Dynkin diagram,
$d_{ij}b_{ij}=-d_id_j$ and $d_i=-d_{ij}\bfc_{ji}$.
Then we have, see \cite[(3.1.70)]{VV25}
\begin{align}\label{Hom-twist2}
\begin{split}
\Hom_I(W_\calO,V_\calO)&=\bigoplus_{i\in I}\Hom(W_i,V_i)\llb z^{d_i}\rrb ,\\
\Hom_{E}(V_\calO,V'_\calO)&=\bigoplus_{i\to j\in E}\Hom(V_i,V'_j)\llb z^{d_{ij}}\rrb z^{d_i+b_{ij}}.
\end{split}
\end{align}
We define 
\begin{align*} 
N=N_{V,W}=\Hom_I(W,V)\oplus\End_E(V)
,\quad
N_\calO=\Hom_I(W_\calO,V_\calO)\oplus\End_E(V_\calO).\end{align*}
Replacing formal series by Laurent formal series we define $N_K$ in a similar way.
We view $N_\calO$ and $N_K$ as the set of $\bbC$-points of a classical scheme and ind-scheme.
The $G\times G_W$-action on $N$ in \S\ref{sec:Quivers} equips $ N_\calO$ and $ N_K$
with actions of the groups $G_\calO\times G_W$ and $G_K\times G_W$.
Let $\bGm\to\bbG_m$, $s\mapsto s^2$, be the double
cover of the loop rotation torus, with standard
character $\bfzeta(s)=s$.
The $\bGm$-action on the loop variable is
\begin{align}\label{loop1} s\cdot f(z_i)=f(z_i s^{2d_i}).\end{align}
Following the modified rotation convention of \cite[rem.~5.7]{NW23},
\cite{VV25}, for $h:i\to j$ we put
\begin{align}\label{sigma1}
\sigma_h=d_j-d_i-\frac12 b_{ij}\in\tfrac12\bbZ.
\end{align}
The action on the framing and arrow modes, respectively, is
\begin{align}\label{loop2}
 s^{2d_in}\id,\quad s^{2\sigma_h+2d_{ij}n}\id,
 \quad n\in\bbZ.
\end{align}
All exponents are integers, so this defines an algebraic $\bGm$-action
on $N_K$ preserving $N_\calO$. On $G_K$ and $\Gr$ it factors through
$\bbG_m$. On $N_K$ it need not descend to $\bbG_m$.
We abbreviate $F=T_W$ (the flavour torus) and define
\begin{align}\label{tGOK}
\begin{split}
&\tilde G=G\times\bGm,
\quad \tG_\calO=G_\calO\rtimes\bGm,
\quad \tG_K=G_K\rtimes\bGm,
\quad \tilde T=T\times\bGm,
\quad \tilde T_\calO=T_\calO\rtimes\bGm,\\
&\dot G=\tilde G\times F,\quad
\dot G_\calO=\tilde G_\calO\times F,\quad
\dot G_K=\tilde G_K\times F,\quad
\dot T=\tilde T\times F,\quad
\dot T_\calO=\tilde T_\calO\times F.
\end{split}
\end{align}
For a future use, we write
\begin{align}\label{RT2}
\begin{split}
R_T=\bbC[\,\cbfw_{i,r}^{\pm 1}\,;\,i\in I\,,\,r=1,2,\dots,a_i]
,\quad
R_F=\bbC[\,\cbfz_{i,s}^{\pm 1}\,;\,i\in I\,,\,s=1,2,\dots,l_i]
\end{split}
\end{align}

The affine Grassmannian of $G_{V_i}$ is the ind-scheme 
$\Gr_{G_{V_i}}$ representing the \'etale quotient
$(G_{V_i})_K/(G_{V_i})_\calO$.
Set $\Gr=\prod_i\Gr_{G_{V_i}}$.
Let $\calT$ be the classical $G_K\times G_W$-equivariant ind-scheme representing the twisted product
\begin{align}\label{T}\calT=G_K\times_{G_\calO} N_\calO.\end{align}
The first projection yields a $G_K$-equivariant morphism of ind-schemes
\begin{align}\label{p1}
p:\calT\to\Gr.
\end{align}
The $G_K\times G_W$-action on $ N_K$ and the inclusion 
$ N_\calO\subset  N_K$ yield a $G_K\times G_W$-equivariant morphism of ind-schemes
\begin{align}\label{pi2}\pi:\calT\to  N_K.\end{align}
Following  \cite{NW23}, the  BFN space with symmetrizers associated with the pair $(G,N)$
is the fibered product
\begin{align}\label{Coulomb}\calR=\calT\times_{ N_K} N_\calO.\end{align}
To avoid confusions, we may write $\calT_{G,N}$ and $\calR_{G,N}$ instead of $\calT$ and $\calR$.
The $G_K\times G_W$-action on $\calT$ restricts to a $G_\calO\times G_W$-action on $\calR$.
The group scheme $\dot G_\calO$ acts on the scheme $ N_\calO$ and the ind-scheme $\calR$.
The group ind-scheme $\dot G_K$ acts on the ind-schemes  $ N_K$ and $\calT$ so that the
map $\pi$ in \eqref{pi2} is $\dot G_K$-equivariant.
The group ind-scheme $\tilde G_K$ acts on the ind-scheme $\Gr$.

We need BFN spaces with symmetrizers for more general settings.
Let $(H,F,X)$ be a tuple consisting of reductive groups $H$, $F$ and a finite dimensional representation $X$ of $H\times F$.
We say that the pair $(H,F, X)$ is $Q$-graded if 
$$H=\prod_{i\in I}H_i,\quad F=\prod_{i\in I}F_i,$$
the $H\times F$-module $X$ splits as a direct sum
\begin{align}\label{Q-graded}X=\bigoplus_{i\in I}X_i\oplus\bigoplus_{h\in E}X_h\end{align}
where $H_j\times F_j$ acts trivially on $X_i$ for $j\ne i$,
and on $X_h$ for $j$ not an endpoint of $h$.
For the loop constructions we require, as part of the data, an
algebraic $H_K\times F$-action on $X_K$ extending this action.
It must preserve the displayed decomposition, make $X_\calO$ an
$H_\calO\times F$-stable lattice, and be compatible with the loop
rotation below. 
These conditions
hold for the quiver modules and their direct summands, duals and
restrictions used below. Finite dimensional modules without
loop actions are not considered.
Then, we define the groups $H_\calO$ and $H_K$ as in \eqref{Hom-twist1}
and  the spaces $X_\calO$ and $X_K$ as in \eqref{Hom-twist2}. 
More precisely, we set
\begin{align}\label{H-X1}
H_\calO=\prod_{i\in I}(H_i)_\calO
,\quad
H_K=\prod_{i\in I}(H_i)_K
,\quad
X_\calO=\bigoplus_{i\in I}(X_i)_\calO\oplus\bigoplus_{h\in E}(X_h)_\calO
\end{align}
where, for $h=i\to j$, we defined
\begin{align}\label{H-X2}
\begin{split}
(H_i)_\calO&=H_i\llb z^{d_i}\rrb
,\quad
(H_i)_K=H_i\llp z^{d_i}\rrp
,\quad
(X_i)_\calO=X_i\llb z^{d_i}\rrb
,\quad
(X_h)_\calO=X_h\llb z^{d_{ij}}\rrb z^{d_i+b_{ij}}
\end{split}
\end{align}
We also define as in \eqref{tGOK} the groups 
\begin{align}\label{tilde}
\tilde H=H\times\bGm
,\quad
\tilde H_\calO=H_\calO\rtimes\bGm
,\quad
\tilde H_K=H_K\rtimes\bGm
\end{align}
and the groups
\begin{align}\label{dot}
\dot H=\tilde H\times F
,\quad
\dot H_\calO=\tilde H_\calO\times F
,\quad
\dot H_K=\tilde H_K\times F
\end{align}
The group $\dH$ acts on $X_\calO$ and $X_K$ as in \eqref{loop2},
using \eqref{H-X1}, \eqref{H-X2}; we use the compatible actions of
$\dH_\calO$ on $X_\calO$ and $\dH_K$ on $X_K$ just specified.
This allows us to consider
the $H_K$-equivariant ind-scheme 
$\calT_{H,X}=\dot H_K\times_{\dot H_\calO}X_\calO$,
and the classical  closed ind-subscheme $\calR_{H,X}$ of $\calT_{H,X}$ 
as in \eqref{Coulomb}.

\medskip\subsection{Bruhat cells of the BFN space}
\label{sec:cell}
A coweight $\gamma\in\Lambda_V$  is an $I$-tuple 
of coweights $\gamma_i$ of the tori $T_{V_i}$.
It is dominant if each $\gamma_i$ is dominant.
Let $z^\gamma\in G_K$ be  the point given by
\begin{align}\label{zgamma}
z^\gamma=(z_i^{\gamma_i})
\end{align}
For each point $g\in G_K$ let $[g]=g\cdot G_\calO$ be the corresponding point in $\Gr$.
We abbreviate $[\gamma]=[z^\gamma].$
Let $\Gr_{\leqslant\gamma}$ be the closure in $\Gr$ of the $G_\calO$-orbit 
$\Gr_\gamma=G_\calO\cdot [\gamma].$
To avoid confusions we may write $\Gr_\gamma=\Gr_{G,\gamma}$.
For each dominant coweight $\gamma$ the map $p:\calR\to\Gr$ allows us to define the following schemes
\begin{align}\label{Rgamma}
\calR_{\gamma}=\Gr_{\gamma}\times_{\Gr}\calR
,\quad
\calR_{\leqslant\gamma}=\Gr_{\leqslant\gamma}\times_{\Gr}\calR
\end{align}
As above we may write $\calR_{\gamma}=\calR_{G,N,\gamma}$ and $\calR_{\leqslant\gamma}=\calR_{G,N,\leqslant\gamma}$.
We define $\calT_{\gamma}$ and $\calT_{\leqslant\gamma}$ similarly.
The obvious inclusion $\Gr_\gamma\subset\Gr_{\leqslant\gamma}$ is an open immersion.
By base change it yields an open immersion
$\calR_\gamma\subset\calR_{\leqslant\gamma}$.
The map $p$ in \eqref{p1} restricts to a $G_\calO$-equivariant vector bundle
\begin{align}\label{p2}
p:\calR_\gamma\to\Gr_\gamma
\end{align}
whose fiber at $[\gamma]$ is the vector space
$ N_\calO\cap z^{-\gamma} N_\calO$ given by 
$$ N_\calO\cap z^{-\gamma} N_\calO= N_\calO\cap\Ad\!\big(z^\gamma\big)^{-1}( N_\calO).$$
Let
$\{w_{i,r}\,;\,i\in I\,,\,r=1,\dots,a_i\}$
be the set of basic coweights of $T$.
The coweight lattice of $T$ is 
$$X_*(T)=\bigoplus_{i\in I}\bigoplus_{r=1}^{a_i}\bbZ w_{i,r}.$$
The fundamental coweights of  $G$ are
 \begin{align}\label{fundamental1}
 \omega_{i,r}=w_{i,1}+\cdots+w_{i,r}
 ,\quad
 \omega_{i,-r}=-w_0 (\omega_{i,r}).
 \end{align}
 where $i\in I$ and $r=1,\dots,a_i$.
Let $ \stackrel{r}{\subset}$ denote the inclusion of a codimension $r$ subspace.
The points of the affine Grassmannian can be described in terms of $I$-graded lattices in the $I$-graded $\calO$-module
$V_K$. We have
We have
\begin{align}\label{Gr-min}
\begin{split}
\Gr_{\omega_{i,r}} &= \{L=(L_j)\in\Gr\,;\,L_j=V_{j,\calO}\,,\,z_iV_{i,\calO} \subset L_i \stackrel{r}{\subset} V_{i,\calO}\,,\,j\neq i\},\\
\Gr_{\omega_{i,-r}}&= \{ L=(L_j)\in\Gr\,;\,L_j=V_{j,\calO}\,,\,V_{i,\calO} \stackrel{r}{\subset} L_i\subset z_i^{-1}V_{i,\calO}\,,\,j\neq i\}.
\end{split}
\end{align}
We define the closed ind-subschemes 
$\Gr^+\,,\,\Gr^-\subset\Gr$ 
by $\Gr^\pm=\bigsqcup_{\gamma\in\Lambda_\pm}\Gr_\gamma$ where $\Lambda_\pm\subset\Lambda_V$ is the set of all coweights
whose entries are all $\geqslant 0$ and $\leqslant 0$ respectively. We have
$$\Gr^+=\{L\in\Gr\,;\,L\subset V_\calO\}
,\quad
\Gr^-=\{L\in\Gr\,;\,L\supset V_\calO\}$$
We define similarly the closed ind-subchemes 
$\calR^+\,,\,\calR^-\subset\calR.$

\medskip\subsection{Coulomb branches with symmetrizers}\label{sec:CB}
For each $i\in I$ take the determinant cover
$$\bfG_{V_i}=\{(g_i,\delta_i):\delta_i^2=\det(g_i)\}.$$
The rotation group is already the cover $\bGm$ of \eqref{loop1}.
 Using the determinant covers
we define $\bfG$, $\bfG_\calO$, $\bfG_K$, and the dotted and tilded
versions as in \eqref{G}, \eqref{tGOK}, as well as the corresponding tori.
Pulling back the actions of \S\ref{sec:BFN1} along the determinant
covers gives the $\dbG_\calO$- and $\dbG_K$-actions on $\calR$ and $\calT$.
Let  $K^{\dot\bfG_\calO}(\calR)$ be the complexified 
Grothendieck group of the category
$\Coh^{\dot\bfG_\calO}(\calR)$.
It is equipped with an associative convolution product $\star$ as in \cite{CWb}.
We define the $R_{\bGm\times T_W}$-algebra
$\calA_{\mu,R}^\lambda$ to be the $R_{\dot\bfG_\calO}$-module $K^{\dot\bfG_\calO}(\calR)$ with the multiplication $\star$.
Let $\calR_0$ denote $\calR_\gamma$ with $\gamma=0$.
The unit is the class ${\bf1}$ of the object 
$\calO_{\calR_0/\dbG_\calO}.$
There is an $R_{\bGm\times T_W}$-algebra isomorphism
$$\calA_{\mu,R}^\lambda
\cong K^{\dot G_\calO}(\calR)[\det(V_i)^{\frac{1}{2}}]$$
where
\begin{align}\label{zeta}R_{\bbG_m}=\bbC[q,q^{-1}],\quad R=R_{\bGm}=\bbC[\bfzeta,\bfzeta^{-1}],\quad \bfzeta^2=q\end{align}
In the following we suppress the determinant covers in the group notation
and write $\calA_{\mu,R}^\lambda=K^{\dot G_\calO}(\calR)$.
All dotted groups still use the rotation cover $\bGm$.
We use freely the obvious identification
$R_{G_\calO}\cong R_{G}$.
We have an $R_{\dot G}$-action on $\calA_{\mu,R}^\lambda$ given by the tensor product of 
$\dot G_\calO$-equivariant coherent sheaves with representations of the group $\dot G_\calO$.
Let 
$$\otimes:R_{\dot G}\otimes\calA_{\mu,R}^\lambda\to\calA_{\mu,R}^\lambda$$
denote this action.
The monoidal product $\star$ is $R_{\bGm\times T_W}$-linear and
 $R_G$-linear in the first variable, but not in the second one.
We fix $\zeta\in\bbC^\times$ which is not a root of unity.
Recall the element $\zeta^{2\rho}$ of $T_W$ defined in \eqref{tau-gamma}.
Let $(-)|_\zeta$ and $(-)|_\rho$ be the base changes along the homomorphisms 
\begin{align}\label{specializations}
(-)|_\zeta:R\to\bbC,\quad (-)|_\rho:R_{T_W}\to\bbC
\end{align}
given by the specialization at $\zeta\in\bbC$ and $\zeta^{2\rho}\in T_W$.
We define 
$$\calA_\mu^\lambda=\calA_{\mu,R}^\lambda\big|_\zeta
,\quad
\calA_{\mu,R}^\rho=\calA_{\mu,R}^\lambda|_\rho
,\quad
\calA_\mu^\rho=\calA_\mu^\lambda\big|_\rho.$$
Since the product on $\calA_{\mu,R}^\lambda$ is $R_{\dot G}$-linear
in the first variable, we have an $R_{\bGm\times T_W}$-algebra embedding 
\begin{align*}
R_{\dot G}\cong R_{\dot G}\otimes{\bf1}\subset\calA_{\mu,R}^\lambda.
\end{align*}
We abbreviate 
\begin{align}\label{CL}
\calA_{\mu,R}^{\lambda,0}=R_{\dot G}\otimes{\bf1}
,\quad
\calA_\mu^{\rho,0}=\calA_{\mu,R}^{\lambda,0}|_{\zeta,\rho}.
\end{align}
Hence $\calA_\mu^{\rho,0}$ is a commutative subalgebra of $\calA_\mu^\rho$ which is isomorphic to $R_G$.

We now consider a generalized version of Coulomb branches with symmetrizers.
Let $(H,F, X)$ be a $Q$-graded tuple as in \S\ref{sec:BFN1}.
We define the groups $\dot H$, $\dot H_\calO$, $\dot H_K$ as in \eqref{H-X1}-\eqref{dot},
the representations $X_\calO$ and $X_K$ as in \eqref{H-X1}-\eqref{H-X2}, and the
corresponding $H_K$-equivariant ind-scheme 
$\calT_{H,X}=\dot H_K\times_{\dot H_\calO}X_\calO$,
and the classical closed ind-subscheme $\calR_{H,X}$ of $\calT_{H,X}$.
We assume that the derived subgroup of $H$ is simply connected.
We equip the $R_{\dot H_\calO}$-module
$\calA_{H,X}=K^{\dot H_\calO}(\calR_{H,X})$
with an associative multiplication $\star$ as in \S\ref{sec:CB}.
The multiplication is $R_{\bGm\times F}$-linear.
Hence we can specialize the $R_{\bGm\times F}$-algebra $\calA_{H,X}$.
More precisely, 
recall that $\zeta\in\bbC^\times$ is not a root of unity and choose
a cocharacter $\rho$ of $F$. We define
the element $\zeta^{2\rho}$ of $F$ as in \eqref{tau-gamma}.
Let 
$$\calA_{H,X}^\rho=\calA_{H,X}|_{\zeta,\rho}$$ 
be the base change of $\calA_{H,X}$ along the specialization map
$R_{\bGm\times F}\to\bbC$
at $(\zeta,\zeta^{2\rho})$ in $\bGm\times F$ (equivalently
$(\zeta^2,\zeta^{2\rho})$ on the original rotation torus).
It is an algebra.

For any cocharacter $\gamma$ of  $H$, let $[\gamma]$ be the corresponding closed point of the affine Grassmannian $\Gr_H$.
Let $\Gr_{H,\gamma}$ be the $H_\calO$-orbit of $[\gamma]$. We say that the coweight $\gamma$ is minuscule if the orbit $\Gr_{H,\gamma}$ is closed in $\Gr_H$. Note that this definition is not the usual one since it allows 0 to be minuscule.

Let $H_\gamma$   be the centralizer  in the group $H$ of $\gamma$.
The stabilizer  in $H$ of the point $[\gamma]$ is a parabolic subgroup whose Levi factor is isomorphic to $H_\gamma$.
We define the subgroup $\dot H_\gamma$ of $\dot H$ similarly.

Let $z^\gamma X_\calO$ be the image of the action of $z^\gamma$ on the $\dH$-module $X_\calO$ considered in \eqref{H-X1}.
Both $X_\calO$ and $z^\gamma X_\calO$ are stable under
$\dot H_\gamma$.
Let $X_\gamma$ be the finite dimensional $\dot H_\gamma$-module given by the quotient
\begin{align}\label{X-gamma}X_\gamma=\frac{z^\gamma  X_\calO}{X_\calO\cap z^\gamma  X_\calO}.\end{align}
We identify the fibers of the projections $\calT_{H,X}\to\Gr_H$ and $\calR_{H,X}\to\Gr_H$
over the closed point $[\gamma]$ in $\Gr_H$ with the $\dot H_\gamma$-modules 
$z^\gamma  X_\calO$ and $X_\calO\cap z^\gamma  X_\calO.$

Let $T_H\subset H$ be a maximal torus.
Let  $\frakS_H$, $\Phi_H^+$, $\Delta_H$ 
be the Weyl group, the positive root system and a basis of simple roots of the Cartan pair $(H,T_H)$.
For a character $\beta\in X^*(T_H)$, write $\cbfw_\beta$ for
its Laurent monomial, in particular when $\beta$ is a root. Then
\begin{align}\label{wbeta}
R_H\cong(R_{T_H})^{\frakS_H}
,\quad R_{T_H}=\bbC[X^*(T_H)].
\end{align}

Let $\calR_{H,X,\gamma}$ denote the restriction of $\calR_{H,X}$ to the $H_\calO$-orbit $\Gr_{H,\gamma}$.
If the cocharacter $\gamma$ is minuscule, we define the element $\bfr_{H,X}^\gamma$ in $\calA_{H,X}$ to be the fundamental class
$\bfr_{H,X}^\gamma=[\calO_{\calR_{H,X,\gamma}}].$
Note that $\bfr_{H,X}^0={\bf1}$ is the unit.
For any minuscule $\gamma$ we have 
\begin{align}\label{ind}
\calA_{H,X}\supset K^{\dot H_\calO}(\calR_{H,X,\gamma})\cong K^{\dot H_\calO}(\Gr_{H,\gamma})\cong R_{\dot H_\gamma}
\end{align}
The first isomorphism is the Thom isomorphism, the second one is the induction 
$\bullet/\dot H_\gamma\to\Gr_{H,\gamma}/\dot H$.
Let $\bfM_{H,X}^{\gamma}(f)$ be the image of $f$ 
by the inclusion  \eqref{ind}.
The projection formula yields
$$\bfM_{H,X}^{\gamma}(f|_{\dot H_\gamma})=(f\otimes{\bf1})\star \bfr_{H,X}^\gamma=f\otimes \bfr_{H,X}^\gamma
,\quad\forall f\in R_{\dot H}$$
see, e.g., \cite[(4.3.18)]{VV25}.
Here $\otimes$ is the $R_{\dot H}$-module structure on $\calA_{H,X}$.
If $\gamma=0$ then the image of $R_{\dot H}$ by the inclusion \eqref{ind} is the commutative subalgebra 
$\calA_{H,X}^0$ of $\calA_{H,X}$ considered in \eqref{CL} and the element
$\bfM_{H,X}^0(f)$ in $\calA_{H,X}^0$ with $f\in R_{\dot H}$ is identified with the element $f\otimes{\bf1}$ in $R_{\dot H}\otimes{\bf1}$.
If $H$ or $X$ are clear from the context we abbreviate
$$\bfr^\gamma=\bfr_{H,X}^\gamma
,\quad
\calR_\gamma=\calR_{H,X,\gamma}
,\quad
\bfM^\gamma(f)=\bfM_{H,X}^\gamma(f)
,\quad
\calA=\calA_{H,X}
,\quad\text{etc}.$$

For any finite dimensional representation $V$ of $H$  we define the element
$\Wedge_H(V)$ in $R_H$ to be the sum
$\Wedge_H(V)=\sum_{i\geqslant 0}(-1)^i\Wedge^i(V^\vee).$
Given a cocharacter $\gamma$ of $H$, let $\Wedge_{H,\gamma}$ be the element of $R_{\dot H_\gamma}$ given by
\begin{align}\label{Lambda1}
\Wedge_{H,\gamma}=\Wedge_{\dot H_\gamma}(T_{[\gamma]}\Gr_{H,\gamma}).
\end{align}
If $\gamma$ is dominant, then we have
\begin{align}\label{Lambda2}
\Wedge_{H,\gamma}=
\prod_{i\in I}\prod_{\beta\in\Phi^+_{H_i}}\prod_{n=0}^{(\beta,\gamma)-1}(1-\bfzeta^{-2d_in}\cbfw_\beta^{-1})
\end{align}
because the tangent space of the $H_\calO$-orbit $\Gr_{H,\gamma}$ at the point $[\gamma]$ is 
the sum of the weight spaces $\frakh_\beta\otimes z^n$ with $\beta\in\Phi_H^+$ and $n=0,\dots,(\beta,\gamma)-1$.
Recall the representation $X_\gamma$ of $\dot H_\gamma$ in \eqref{X-gamma}.
Let  $\Wedge_{H,X,\gamma}$ be the element of $R_{\dot H_\gamma}$ given by
\begin{align}\label{Lambda3}
\Wedge_{H,X,\gamma}=\Wedge_{\dH_\gamma}(X_\gamma)
\end{align}
Note that if $H_1\subset H$ is a Levi subgroup and $\gamma$ is a cocharacter of $H_1$ then
$$\Wedge_{H,X,\gamma}\big|_{H_1}=\Wedge_{H_1,X,\gamma}$$
Further, for any element $\sigma$ of the Weyl group $\frakS_H$ and any cocharacter $\gamma$ of $H$ we have
$$\Wedge_{T_H,X,\sigma(\gamma)}=\sigma\big(\Wedge_{T_H,X,\gamma}\big)
,\quad
\Wedge_{H,\sigma(\gamma)}=\sigma\big(\Wedge_{H,\gamma}\big)$$

\begin{Example}\label{ex:generalized-Coulomb}
We will use the following examples of Coulomb branches with symmetrizers. 
\hfill
\begin{enumerate}[label=$\mathrm{(\alph*)}$,leftmargin=8mm]
\item
If $(H,F,X)=(G_V,T_W,N_{V,W})$ then
$\calA_{H,X}=\calA_{\mu,R}^\lambda$ and $\calA_{H,X}^\rho=\calA_\mu^\rho$ are as in \S\ref{sec:CB}.
\item
Fix $I$-graded vector spaces $V$, $V'$, $V''$, $W$, $W'$, $W''$ such that
$V=V'\oplus V''$.
We abbreviate 
\begin{align}\label{MMM}
N'=N_{V',W'}
,\quad
N''=N_{V'',W''}
,\quad
M'=N_{V',W}
,\quad
M''=N_{V'',W}.
\end{align}
For $X=N', M'$ or $M''$ we define $X_\calO$ as in \eqref{H-X1}.
We abbreviate 
\begin{align}\label{GGD}G'=G_{V'},\quad G''=G_{V''},\quad D=G'\times G''\end{align}
For $H=G',G''$ or $D$ 
we define $H_\calO$ as in \eqref{H-X1},
$\tilde H_\calO$ as in \eqref{tilde},
and $\dot H_\calO$ as in \eqref{dot} with $F=T_W$.
We may also set $T_H=T\cap H$, $T'=T_{G'}$ and $T''=T_{G''}$.
\end{enumerate}
\end{Example}

\medskip\subsection{The Abelian case}\label{sec:Abelian}
Fix a $Q$-graded tuple $(H,F,X)$ as in \S\ref{sec:BFN1} with $H=T$ a torus.
For each cocharacters $\gamma$ and $\eta$ we define 
\begin{align}\label{Lambda0}
a_{H,X}^{\gamma,\eta}=
\Wedge_\dH(X_\gamma)\cdot
\Wedge_\dH(z^\gamma X_\eta)\cdot
\Wedge_\dH(X_{\gamma+\eta})^{-1}
\end{align}
Note that, since $H$ is a torus, we have
$\dH_\gamma=\dH_\eta=\dH$.
If $H$ or $X$ are clear from the context we abbreviate
$a^{\gamma,\eta}=a_{H,X}^{\gamma,\eta}$.
Recall that $R_{\dot H}=R_{T\times\bGm\times F}$ with
\begin{align*}
\begin{split}
R_T=\bbC[\,\cbfw_{i,r}^{\pm 1}\,;\,i\in I\,,\,r=1,2,\dots,a_i]
,\quad
R_{\bGm}=\bbC[\bfzeta,\bfzeta^{-1}]
,\quad
R_F=\bbC[\,\cbfz_{i,s}^{\pm 1}\,;\,i\in I\,,\,s=1,2,\dots,l_i]
\end{split}
\end{align*}
by   \eqref{RT2} and \eqref{zeta}.
Let $D_\gamma$ be the $R_{\bGm\times F}$-algebra endomorphism of $R_{\dot H}$ given by
\begin{align}\label{abelian3}
D_\gamma(\cbfw_{i,r}^{\pm 1})=\bfzeta_i^{\pm 2\gamma_{i,r}}\cbfw_{i,r}^{\pm 1}
,\quad
D_\gamma(\cbfz_{i,s}^{\pm 1})=\cbfz_{i,s}^{\pm 1}
\end{align}

\begin{Proposition}\label{prop:Abelian}
Assume that $H$ is a torus.
\hfill
\begin{enumerate}[label=$\mathrm{(\alph*)}$,leftmargin=8mm]
\item
We have $a^{\gamma,\eta}\in R_{\dot H}$.
\item
The elements $\bfM^\gamma(f)$ with $f\in R_{\dot H}$ generate the $R_{\bGm\times F}$-algebra $\calA_{H,X}$.
For each $f,$ $g$ we have
\begin{align}\label{abelian1}
\bfM^\gamma(f)\star \bfM^\eta(g)=
\bfM^{\gamma+\eta}\big(a^{\gamma,\eta}\cdot f\cdot D_\gamma(g)\big)
\end{align}
\item
The set of all non zero elements in $\calA^0$ satisfies the right Ore condition
for $\calA$. 
\end{enumerate}
\end{Proposition}

\begin{proof}
Parts (a), (b) are direct computations, see \cite[(3.2.19-21)]{VV25} or the proof of Lemma \ref{lem:Fourier1} below.
For (c),  we must check that
for all $\gamma$ and all $f\in R_{\dot H}$ and $g\in R_{\dot H_\gamma}$ there are elements 
$f'\in R_{\dot H}$ and $g'\in R_{\dot H_\gamma}$
such that
$$\bfM^0(f)\star \bfM^\gamma(g')=\bfM^\gamma(g)\star \bfM^0(f').$$
Note that $a^{\gamma,0}=a^{0,\gamma}=1$. 
Hence part (b) yields
$$\bfM^0(f)\star \bfM^\gamma(g')=\bfM^\gamma(fg')
,\quad
\bfM^\gamma(g)\star \bfM^0(f')=\bfM^\gamma(gD_\gamma(f')),$$
and the claim follows from the fact that quantum tori are Ore domains.
\end{proof}

Let $K_{\dot H}$ be the fraction fields of $R_{\dot H}$.
The proposition allows us to define the ring of right fractions
$$\calA_\loc=\calA\otimes_{R_{\dot H}}K_{\dot H}.$$
Recall that $R_{\dot H}\cong \calA^0$. 
For each right denominator set $\Sigma$ contained in $R_{\dot H}$ let 
$\calA[\Sigma^{-1}]$ be the ring of right fractions in $\calA_{\loc}$ with right denominator set $\Sigma$.

\medskip\subsection{Levi restriction}\label{sec:Levi}
Choose two $Q$-graded tuples $(H_1,F,X)$ and $(H,F,X)$ as in \S\ref{sec:BFN1} such that
$H_1$ is a Levi subgroup of $H$.
For Levi restriction, the determinant cover of $H_1$ always means the
inverse image of $H_1$ in the determinant cover of $H$; it is not in
general the product of the separate determinant covers of its blocks.
Throughout \S\S3.5-3.8 take finite closed unions $\Omega$ of
Schubert varieties in $\Gr_H$ and an $H_\calO$-stable lattice
$L_\Omega\subset X_\calO\cap gX_\calO$ for all $[g]\in\Omega$.
The finite type approximation is the closed incidence subscheme
of $\Omega\times(X_\calO/L_\Omega)$ with points
$$\{([g],x\bmod L_\Omega)\,;\,([g],x)\in\calR_{H,X},\ [g]\in\Omega\}.$$
A sufficiently deep congruence subgroup of $H_\calO$ acts
trivially. Proper pushforwards and refined pullbacks are taken on
compatible finite closed stages and passed to the limit
\cite[\S3.1.2]{VV25}.

The restriction of $\calR_{H,X}$ to an
$H_\calO$-orbit $\Gr_{H,\gamma}$ is an
equivariant pro-vector bundle, whose finite
approximations are vector bundles. Hence
\[
K^{\dot H_\calO}(\calR_{H,X,\gamma})
 \cong R_{\dot H_\gamma}.
\]
The equivariant localization sequences and
the Schubert filtration give an orbit
filtration of $\calA_{H,X}$ with these
successive quotients.
Since $H_\gamma$ is connected reductive,
restriction identifies
\[
R_{\dot H_\gamma}
 \cong R_{\dot T}^{W_{H_\gamma}}
 \subset R_{\dot T}.
\]
Independently of this assumption,
\[
R_{\dot H_\gamma}
 =R_{H_\gamma}\otimes_{\bbC}
   R_{\bGm\times F}
\]
is free over $R_{\bGm\times F}$.
Thus the orbit filtration implies that
$\calA_{H,X}$ is flat over the loop and
flavour coefficient ring.
Note that, since the derived
subgroup of $H$ is simply connected,
the Pittie-Steinberg theorem implies also that
$R_{H_\gamma}$ is free over $R_H$.

Given a cocharacter $\gamma$ of $H$ we write
\begin{align}\label{Lambda12}
\Wedge_{H_1\subset H,\gamma}=\Wedge_{H_1,\gamma}\cdot(\Wedge_{H,\gamma}|_{\dH_{1,\gamma}})^{-1}
\end{align}
Let $T$ be a maximal torus of $H_1$ and $H$.
Let $S_{H_1\subset H}\subset R_{\dot T}$ be the multiplicative set
generated by
\begin{align}\label{Sigma-iota}
\{1-\bfzeta^m\cbfw_\beta\,;\,m\in\bbZ\,,\,
\beta\in\Phi_H\smallsetminus\Phi_{H_1}\}.
\end{align}
Set $\Sigma_{H_1\subset H}=S_{H_1\subset H}\cap R_{\dot H_1}$.
Cocharacter translations preserve $S_{H_1\subset H}$, but need not
preserve $\Sigma_{H_1\subset H}$. Taking products over Weyl orbits gives
\[
\Sigma_{H_1\subset H}^{-1}R_{\dot H_1}
\cong(S_{H_1\subset H}^{-1}R_{\dot T})^{\frakS_{H_1}}.
\]
The noncommutative localization below is understood inside the torus
difference-operator algebra of \S\ref{sec:Abelian}, localized at the
translation-stable set $S_{H_1\subset H}$; we do not assert that
$\Sigma_{H_1\subset H}$ itself is an Ore set.

\begin{Proposition}\label{prop:iota} 
\hfill
\begin{enumerate}[label=$\mathrm{(\alph*)}$,leftmargin=8mm,itemsep=1mm]
\item
The Levi restriction is an $R_{\dot H}$-linear $R$-algebra embedding
$$(\iota_{H_1\subset H\,,\,X})_*^{-1}:\calA_{H,X}\to \calA_{H_1,X}[(\Sigma_{H_1\subset H})^{-1}]$$
\item
Let $\gamma$ be a minuscule dominant cocharacter of $H$ and $f\in R_{\dot H_\gamma}$.
Let $\gamma_1,\dots,\gamma_n$ be the $H_1$-dominant elements in the orbit $\frakS_{H}\cdot\gamma$ and
$\sigma_j\in \frakS_{H}$ are such that $\gamma_j=\sigma_j(\gamma)$.
Then we have
\begin{align}\label{P1}
(\iota_{H_1\subset H\,,\,X})_*^{-1}(\bfM_{H,X}^{\gamma}(f))=
\sum_{j=1}^n\bfM_{H_1,X}^{\gamma_j}\big((\sigma_j f)|_{\dot H_{1,\gamma_j}}\cdot\Wedge_{H_1\subset H,\gamma_j}\big)
\end{align}
\item
If $\gamma=0$ then we have
\begin{align}\label{P1-0}
(\iota_{H_1\subset H\,,\,X})_*^{-1}(\bfM_{H,X}^{0}(f))=
\bfM_{H_1,X}^{0}(f|_{\dot H_1})
\end{align}
\item
If $H_1\subset H_2\subset H$ then we have
$$(\iota_{H_1\subset H_2,X})_*^{-1}\circ(\iota_{H_2\subset H,X})_*^{-1}=
(\iota_{H_1\subset H,X})_*^{-1}.$$
\end{enumerate}
\end{Proposition}

\begin{proof}
As in \cite{BFNa}.
Use restriction of equivariance followed by the inverse of the
Levi pushforward, on the finite approximations just described.
On the associated graded of the orbit filtration, the latter is
the corresponding map for the affine Grassmannian, tensored with
normal Euler factors with weights
$\bfzeta^m\cbfw_\beta$ with
$\beta\in\Phi_H\smallsetminus\Phi_{H_1}$, which are invertible in
$\Sigma_{H_1\subset H}^{-1}R_{\dot H_1}$. The equivariant
K-theoretic localization formula makes the associated graded pushforward an
isomorphism. Induction on the finite orbit filtration gives the
same assertion for each approximation. The torsion freeness above
gives injectivity before localization.
A convolution bimodule construction, see, e.g., 
\cite[\S3.2.2]{VV25}, identifies the Levi pushforward with the convolution with some class,
hence it is an algebra homomorphism. This proves (a). 

For minuscule $\gamma$, the closed orbit is
$\Gr_{H,\gamma}\cong H/P_\gamma$, where $P_\gamma$ has Levi $H_\gamma$.
Its $Z(H_1)^\circ$-fixed locus is
$(H/P_\gamma)^{Z(H_1)^\circ}=\coprod_j H_1/P_{1,\gamma_j}$,
where $P_{1,\gamma_j}$ is the parabolic of $H_1$ determined by
$\gamma_j$. Localization on these components gives \eqref{P1}, with normal
Euler factor \eqref{Lambda12} and dressing
$(\sigma_j f)|_{\dot H_{1,\gamma_j}}$.

This also shows that the
answer is independent of the representative $\sigma_j$.
There is no normal factor for the zero cocharacter, giving (c).

For a chain of Levi subgroups the relative normal Euler classes
multiply, and the corresponding pushforwards compose. Their
localized inverses therefore compose as in (d). 
\end{proof}

\medskip\subsection{Forgetting matter}
Choose two $Q$-graded tuples $(H,F,X_1)$ and $(H,F,X_2)$ as in \S\ref{sec:BFN1}  such that
 $X_2= X_1\oplus X$.

\begin{Proposition}\label{prop:z} \hfill
\begin{enumerate}[label=$\mathrm{(\alph*)}$,leftmargin=8mm,itemsep=1mm]
\item
The  forgetting matter map is an $R_{\dot H}$-linear $R$-algebra embedding
$$(z_{H\,,\,X_1\subset X_2})^*:\calA_{H,X_2}\to \calA_{H,X_1}$$
\item
If $H$ is a torus, then 
\begin{align}\label{P2}
(z_{H\,,\,X_1\subset X_2})^*\big(\bfM_{H,X_2}^\gamma(f)\big)=\bfM_{H,X_1}^\gamma(f\cdot\Wedge_{H,X,\gamma}).
\end{align}
\item
If $\gamma=0$ we have
\begin{align}\label{P2-0}
(z_{H\,,\,X_1\subset X_2})^*\big(\bfM_{H,X_2}^0(f)\big)=\bfM_{H,X_1}^0(f).
\end{align}
\item
If $H_1\subset H$ is a Levi subgroup, the following square commutes
\begin{align}\label{P3}
\begin{split}
\xymatrix{
\calA_{H,X_2}\ar[r]^-{z^*}\ar[d]_-{(\iota_*)^{-1}}&\calA_{H,X_1}\ar[d]^-{(\iota_*)^{-1}}\\
\calA_{H_1,X_2,\loc}\ar[r]^-{z^*}&\calA_{H_1,X_1,\loc}}
\end{split}
\end{align}
\end{enumerate}
\end{Proposition}

\begin{proof}
As in \cite{BFNa}.
Recall from \S3.3 that the fibre of \(\mathcal R_{H,X}\) over \([g]\in\operatorname{Gr}_H\) is
$X_{\mathcal O}\cap gX_{\mathcal O}.$ We have
\[
\mathcal R_{H,X_2}=
\big\{([g],x_1,x)\,;\,
([g],x_1)\in\mathcal R_{H,X_1}\,,\,
x\in X_{\mathcal O}\cap gX_{\mathcal O}
\big\}.
\]
Consider instead
\[
\mathcal E=
\left\{
([g],x_1,x)\,;\,
([g],x_1)\in\mathcal R_{H,X_1},
\quad x\in gX_{\mathcal O}
\right\}.
\]
This is a pro-vector bundle over \(\mathcal R_{H,X_1}\).
There are two maps:
\[
\mathcal R_{H,X_2}
\xrightarrow{\ i\ }
\mathcal E
\xleftarrow{\ s\ }
\mathcal R_{H,X_1},
\]
where \(i\) is the closed inclusion imposing \(x\in X_{\mathcal O}\), and \(s\) is the zero section \(x=0\).
On a finite approximation over $\Omega\subset\Gr_H$, 
the bundle \(\mathcal E\) is then replaced by the finite-rank bundle \(\mathcal E_\Omega\), whose fibre over \(([g],x_1)\)
is $gX_\calO/L_\Omega$, and the maps $i$, $s$ are replaced by $i_\Omega$, $s_\Omega$.
Rhe homomorphism on equivariant K-groups is
\[s_\Omega^!\circ(i_\Omega)_*.\]
Base change and the projection formula give multiplicativity,
and homotopy invariance gives lattice independence
\cite[\S3.2.2, (3.2.7)]{VV25}, \cite[\S5.3]{CWb}.
At the fixed point \([\gamma]\), the quotient of the ambient fibre by the incidence fibre is
\[
\frac{z^\gamma X_{\mathcal O}}
{X_{\mathcal O}\cap z^\gamma X_{\mathcal O}}
=X_\gamma.
\]
Consequently, for a torus \(H\), we have
\[
z^*\bigl(\mathbf M_{H,X_2}^\gamma(f)\bigr)
=
\mathbf M_{H,X_1}^\gamma
\bigl(f\cdot\Wedge_{H,X,\gamma}\bigr),
\]
which is the formula \(\eqref{P2}\).
 The Levi comparison and the injectivity of
torus restriction prove injectivity for $H$, proving (a) and (b). Since $X_0=0$, the
zero-charge factor is $1$, proving (c). The two constructions in
(d) commute on the finite convolution diagrams. This gives (d). 
\end{proof}

Note that forgetting matter introduces no
denominators.

\medskip\subsection{Kunneth homomorphism}\label{sec:K}
Choose two $Q$-graded tuples $(H',F',X')$ and $(H'',F'',X'')$ as in
\S\ref{sec:BFN1}. Put 
$$H=H'\times H''
,\quad
F=F'\times F''
,\quad
X=X'\oplus X'',$$ 
with the same rotation cover $\bGm$ in both factors.
The inverse image 2-fold cover of $H$ need not be the product of
the covers of $H'$ and $H''$. On each  vertex, the obvious isogeny
sends $(\delta'_i,\delta''_i)$ to $\delta_i=\delta'_i\delta''_i$.
Its kernel is the diagonal $\mu_2$. Let $K$ be the product of these kernels.
Put $\calA=\calA_{H',X'}\otimes_R\calA_{H'',X''}$ and let
$\calA^{(0)}\subset\calA$ be its summand on which $K$ acts trivially on
the equivariant sheaves. It is a convolution subalgebra. The same
notation with ``$\loc$'' denotes the analogous localized summand.

\begin{Proposition}\label{prop:Kunneth}
\hfill
\begin{enumerate}[label=$\mathrm{(\alph*)}$,leftmargin=8mm,itemsep=1mm]
\item
For the inverse image determinant cover of $H$, the Kunneth map is
an $R_{\dot H}$-linear $R$-algebra isomorphism
\[
\kappa_{H',X',H'',X''}:\calA_{H,X}\xrightarrow{\cong}\calA^{(0)}.
\]
If the product cover is chosen on $H$, then $K=1$ and the target is
$\calA$.
\item
Let $\gamma=\gamma'\oplus\gamma''$ with $\gamma',$ $\gamma''$ minuscule.
Suppose that $f\in R_{\dot H_\gamma}$ pulls back to
the $K$-trivial tensor $f'\otimes f''$. Then
\begin{align}\label{Kunneth1}
\kappa\big(\bfM_{H,X}^{\gamma}(f)\big)=
\bfM_{H',X'}^{\gamma'}(f')\otimes\bfM_{H'',X''}^{\gamma''}(f'').
\end{align}
\item
If $H_1=H'_1\times H''_1$, where $H'_1\subset H'$ and
$H''_1\subset H''$ are Levi subgroups, then the square commutes:
\begin{align}\label{Kunneth2}
\xymatrix{
\calA_{H,X}\ar[d]_-{(\iota_*)^{-1}}\ar[rr]^-\kappa&&
\calA^{(0)}\ar[d]^-{(\iota'_*)^{-1}\otimes(\iota''_*)^{-1}}\\
\calA_{H_1,X,\loc}\ar[rr]^-\kappa&&\calA_{\loc}^{(0)}.
}
\end{align}
\end{enumerate}
\end{Proposition}

\begin{proof}
On product finite approximations and product congruence subgroups,
the incidence conditions and convolution correspondences split. After
pullback to the product determinant cover, external Kunneth gives
$\calA$, as in \cite{BFNa}. On each orbit stratum its map is
\[
R_{\dot H'_{\gamma'}}\otimes_R R_{\dot H''_{\gamma''}}.
\]
The finite central kernel $K$ acts trivially on the underlying spaces.
An equivariant coherent sheaf descends to the inverse image cover
exactly when its $K$-character is trivial. Thus equivariant descent
identifies $R_{\dot H_\gamma}$ with the trivial-character summand
of this tensor product, and similarly for the whole convolution
algebra. Over $\bbC$, taking this summand is exact, so it commutes
with the orbit filtrations and passage through finite approximations.
This proves (a). Thom classes split as external products, giving (b).
The finite isogeny commutes with Levi pushforward. Normal Euler
classes and localization denominators split on the product cover and
have trivial $K$-character. Hence their trivial-character summands
give the square in (c).
\end{proof}

\medskip\subsection{Fourier transform}
Let $(H,F,X)$ be a $Q$-graded tuple as in \S\ref{sec:BFN1}.
Recall that the $H\times F$ module $X$ is the sum of $X_i$'s and $X_h$'s. 
Let first introduce some new notation.
Let $h^\vee:j\to i$ be the arrow opposite to $h:i\to j$, and $E^\vee$ the orientation opposite to $E$.
The $H\times F$-module $X^\vee$ dual to $X$ is the sum of
$X_i^\vee$'s and $X_{h^\vee}^\vee$'s 
where
$X^\vee_i=(X_i)^\vee$ and $X^\vee_{h^\vee}=(X_h)^\vee$.
We define the $\dH$-module 
\begin{align}\label{tilde X}X^\sharp=\bigoplus_{i\in I}X^\sharp_i\oplus\bigoplus_{h\in E^\vee}X^\sharp_h\end{align} 
to be $X^\vee$ as an $H\times F$-module, with the action of
$s\in\bGm$ given by
$$\bigoplus_{i\in I}s^{2d_i}\id_{X^\sharp_i}\oplus\bigoplus_{h\in E^\vee}\id_{X^\sharp_h}.$$
Then, replacing $X$ by $X^\sharp$ with the $H\times\bGm\times F$-action above, one defines the $\dH_\calO$-module $X^\sharp_\calO$ as $X_\calO$ in \S\ref{sec:BFN1} and 
the $\dH_\gamma$-module $X^\sharp_\gamma$ as $X_\gamma$ in \eqref{X-gamma}
for each cocharacter $\gamma$ of $H$.
Set also
\begin{align}\label{b0}b_{H,X}^\gamma=(-1)^{\dim X_\gamma}\Det(X_\gamma)^{-1}\in R_{\dot H_\gamma}^{\times}.\end{align}
This unit is invariant under the Weyl group of $H_\gamma$, and
$b_{T,X}^{\sigma\gamma}=\sigma(b_{T,X}^\gamma)$ for $\sigma\in\frakS_H$.

Now, we choose two $Q$-graded tuples $(H,F,X_1)$ and $(H,F,X_2)$.
Set $X=X_1\oplus X_2$ and $Y=X_1\oplus X^\sharp_2$. 
We call $Y$ a partial dual of $X$.
Fix a cocharacter $\rho$ of $F$.
First we consider the abelian case. To do that, we assume that $H$ is a torus.
The following is proved in \S\ref{sec:b} below.

\begin{Lemma}\label{lem:Fourier1}
Assume that $H$ is a torus.
There is a Fourier transform $R_{\dot H}$-linear algebra isomorphism
$\phi_{H,X,Y}:\calA_{H,X}^\rho\to\calA_{H,Y}^\rho$
such that
\begin{align}\label{Fourier}
\phi_{H,X,Y}(\bfM_{H,X}^\gamma(f))=\bfM_{H,Y}^\gamma(b_{H,X_2}^\gamma f)
,\quad
\forall f\in R_{\dot H}
\end{align}
\qed
\end{Lemma}

Now, to simplify, we suppose that $H,F,X=G_V,T_W,N_{V,W}$ are as in \S\ref{sec:CB}. 
This is enough for us.

\begin{Lemma}\label{lem:surjectivity}
Assume that $H,F,X=G_V,T_W,N_{V,W}$.
The algebra $\calA_{H,X}^\rho$ is generated by the elements
$\bfM_{H,X}^\gamma(f)$ where $f\in R_{\dot H_\gamma}$ and $\gamma$ is a minuscule cocharacter of $H$.
The same assertion holds after partial dualization of its arrow and
framing summands.
\end{Lemma}

\begin{proof}
For $X=N_{V,W}$ this follows from the cited proposition. On a maximal
torus, by Lemma \ref{lem:Fourier1}, the
generation of the abelian algebra by the basic charges is preserved
by partial dualization. The Iwahori and nil Hecke comparison in
\cite[lem.~4.2.3, 4.2.5, prop.~4.2.2]{VV25} then gives
minuscule generation for the nonabelian algebra: these comparisons
use the flag projection, its full nil-Hecke idempotent, and the
orbit filtration, which are unchanged by replacing a matter
summand by its dual. No nonabelian Fourier isomorphism is used in
this argument.
\end{proof}

Using the lemma, we can prove the following result.

\begin{Proposition}\label{prop:Fourier2}
Assume that $H,F,X=G_V,T_W,N_{V,W}$.
\hfill
\begin{enumerate}[label=$\mathrm{(\alph*)}$,leftmargin=8mm,itemsep=1mm]
\item
There is a Fourier transform $R_{\dot H}$-linear algebra isomorphism
$\phi_{H,X,Y}:\calA_{H,X}^\rho\to\calA_{H,Y}^\rho.$
\item
If $H_1\subset H$ is a Levi subgroup, then the following square commutes
\begin{align}\label{P4}
\begin{split}
\xymatrix{
\calA_{H,X}^\rho\ar[d]_-{(\iota_*)^{-1}}\ar[rr]^-{\phi_{H,X,Y}}&&\calA_{H,Y}^\rho
\ar[d]^-{(\iota_*)^{-1}}\\
\calA_{H_1,X,\loc}^\rho\ar[rr]^-{\phi_{H_1,X,Y}}&&\calA_{H_1,Y,\loc}^\rho
}
\end{split}
\end{align}
\end{enumerate}
\end{Proposition}

\begin{proof}
By transitivity we can assume that $H_1\subset H$ is a maximal torus. 
Then, Lemma \ref{lem:Fourier1} yields the algebra isomorphism
$\phi_{H_1,X,Y}:\calA_{H_1,X,\loc}^\rho\to\calA_{H_1,Y,\loc}^\rho$.
We must check that 
\begin{align*}
\phi_{H_1,X,Y}(\iota_{H_1\subset H,X})_*^{-1}(\calA_{H,X}^\rho)\subset(\iota_{H_1\subset H,Y})^{-1}(\calA_{H,Y}^\rho).
\end{align*}
The inclusion follows from Lemma \ref{lem:surjectivity} and \eqref{P1}, \eqref{Fourier}, which imply that
for each minuscule cocharacter $\gamma$ of $H$ and each $f\in R_{\dot H_{\gamma}}$ we have
$$\phi_{H_1,X,Y}(\iota_{H_1\subset H\,,\,X})_*^{-1}(\bfM_{H,X}^{\gamma}(f))
=(\iota_{H_1\subset H\,,\,Y})_*^{-1}(\bfM_{H,Y}^{\gamma}(b_{H,X_2}^\gamma f)).
$$
Here the Weyl group invariance of $b_{H,X_2}^\gamma$ makes the Weyl
sums in Levi restrictions agree term by term. Applying the inverse torus map replaces this
unit by $(b_{H,X_2}^\gamma)^{-1}$. Minuscule generation for $Y$
therefore gives the reverse inclusion. The two restricted maps are
inverse algebra isomorphisms. Transitivity of Levi restriction
proves (b) for every Levi subgroup.
\end{proof}

For Coulomb algebras, Proposition~\ref{prop:Fourier2} gives the following corollary.

\begin{Corollary}\label{cor:orientation}
The algebra $\calA_\mu^\rho$ in $\S\ref{sec:CB}$ does not depend on the choice of the orientation
of $Q$. 
\qed
\end{Corollary}


\bigskip\section{Shifted truncated affine quantum groups and Coulomb branches}

This section is a reminder on shifted affine quantum groups and truncated ones.
We follow  \cite{FT19} and \cite{H23}.

\medskip\subsection{Shifted affine quantum groups}\label{sec:SQG}

For each integer $m\in\bbN$ and each $i\in I$ let
$\bfzeta_i=\bfzeta^{d_i}$, let
$[m]_\bfzeta$, $[m]_\bfzeta!$ be the $\bfzeta$-analogs of $m$ and $m!$, and set 
$$\delta(u)=\sum_{n\in\bbZ}u^n
,\quad
g_{ij}(u)=(\bfzeta_i^{\bfc_{ij}}u-1)\cdot(u-\bfzeta_i^{\bfc_{ij}})^{-1}$$
Given $m_i^\pm\in\bbZ$ we set
\begin{align}
\begin{split}
\bmu^\pm=\sum_{i\in I}m_i^\pm\bomega_i
,\quad
\bmu=\bmu^++\bmu^-
,\quad
m_i=m_i^++m_i^-
.
\end{split}
\end{align}
Consider the formal series 
\begin{align*}
x^\pm_i(u)=\sum_{n\in\bbZ}x^\pm_{i,n}\,u^{-n}
 ,\quad
\psi^\pm_i(u)=\sum_{n\geqslant-m_i^\pm}\psi^\pm_{i,\pm n}\,u^{\mp n}.
\end{align*}
Let $F$ be the fraction field of the ring $R$  in \eqref{zeta}.
Let $\bfU_{\mu^+,\mu^-,F}$ be the $(\bmu^+,\bmu^-)$-shifted adjoint quantum loop group over $F$ 
with quantum parameter $\bfzeta$ of type $\bfC$.
It is the $F$-algebra generated by the elements
$$x^\pm_{i,m}
 ,\quad
\psi^\pm_{i,\pm n}
,\quad
(\phi^\pm_{i})^{\pm1}
,\quad
i\in I
 ,\quad
m,n\in\bbZ
 ,\quad
n\geqslant-m^\pm_i$$
with the following defining relations  
where  $i,j\in I$
\hfill
\begin{enumerate}[label=$\mathrm{(\alph*)}$,leftmargin=8mm,itemsep=3mm]
\item $\phi^\pm_i$ commutes with $\phi_j^+$ , $\phi_j^-$, and is invertible with inverse $(\phi^\pm_i)^{-1}$,
\item
$\psi_{i,\mp m_i^\pm}^\pm=\prod_j(\phi_j^\pm)^{ \bfc_{ji}}$, 
\item
$\phi^\pm_j\psi_i^+(u)=\psi_i^+(u)\phi^\pm_j$ 
and
$\phi^\pm_j\psi_i^-(u)=\psi_i^-(u)\phi^\pm_j$, 
\item
$\phi^\pm_j\,x^+_i(u)=\bfzeta_j^{\pm \delta_{ij}}x^+_i(u)\,\phi_j^\pm$
and
$\phi^\pm_j\,x^-_i(u)=\bfzeta_j^{\mp\delta_{ij}}x^-_i(u)\,\phi_j^\pm$,
\item 
$\psi^+_i(u)\,\psi^\pm_j(v)=\psi^\pm_j(v)\,\psi^+_i(u)$
and
$\psi^-_i(u)\,\psi^\pm_j(v)=\psi^\pm_j(v)\,\psi^-_i(u)$,
\item 
$\psi^+_i(u)\,x^\pm_j(v)=x^\pm_j(v)\,\psi^+_i(u)\,g_{ij}(u/v)^{\pm 1}$
and
$\psi^-_i(u)\,x^\pm_j(v)=x^\pm_j(v)\,\psi^-_i(u)\,g_{ij}(u/v)^{\pm 1}$,
\item $x^\pm_i(u)\,x^\pm_j(v)=x^\pm_j(v)\,x^\pm_i(u)\,g_{ij}(u/v)^{\pm 1}$,
\item $(\bfzeta_i-\bfzeta_i^{-1})[x^+_i(u)\,,\,x^-_j(v)]=\delta_{ij}\,\delta(u/v)\,(\psi^+_i(u)-\psi^-_j(u))$,
\hspace{-1mm}
\item 
${\displaystyle{\sum_{\sigma\in \frakS_s}\sum_{r=0}^{s}(-1)^r\Big[\begin{matrix}s\\r\end{matrix}\Big]_{\bfzeta_i}
x^\pm_i(u_{\sigma(1)})\cdots x^\pm_i(u_{\sigma(r)})x^\pm_j(v)x^\pm_i(u_{\sigma(r+1)})\cdots
x^\pm_i(u_{\sigma(s)})=0
,\quad
s=1-\bfc_{ij}
,\quad
i\neq j}}$
\end{enumerate}
\setcounter{equation}{7}
The rational function $g_{ij}(u)$ is expanded as a power series of $u$.
Let $\bfU_{\mu^+,\mu^-,F}^\pm$ 
be the subalgebra generated by the $x_{i,n}^\pm$'s
and $\bfU_{\mu^+,\mu^-,F}^0$ the subalgebra generated by 
the elements $\psi_{i,\pm n}^\pm$ and $(\phi_i^\pm)^{\pm 1}$.
We define $(x^\pm_{i,n})^{[m]}$ and $h_{i,\pm m}$ such that
\begin{align*}
(x^\pm_{i,n})^{[m]}&=\frac{1}{[m]_{\bfzeta_i}!}(x^\pm_{i,n})^{m},\\[1mm]
\psi_i^\pm(u)&= u^{\pm m^\pm_i}\psi_{i,\mp m^\pm_i}^\pm
\exp\Big(\pm(\bfzeta_i-\bfzeta_i^{-1})\sum_{m>0}h_{i,\pm m}u^{\mp m}\Big).
\end{align*}
We define $\bfU_{\mu^+,\mu^-,R}$ 
to be the $R$-subalgebra of $\bfU_{\mu^+,\mu^-,F}$ generated by 
\begin{align}\label{SLGR}
(\phi^\pm_{i})^{\pm 1}
 ,\quad
h_{i,\pm m}/[m]_{\bfzeta_i}
 ,\quad
(x^\pm_{i,n})^{[m]}
,\quad
i\in I
,\quad
n\in\bbZ
,\quad
m\in\bbN^\times.
\end{align}
Specializing $\bfzeta$ to $\zeta$ as in \eqref{specializations}, we define
$\bfU_{\mu^+,\mu^-}=\bfU_{\mu^+,\mu^-,R}|_\zeta.$
Up to isomorphisms, the algebra $\bfU_{\mu^+,\mu^-}$ only depends on the coweight $\bmu$.
From now on, we will assume that $\bmu^+=0$.
We set
$\bfU_\mu=\bfU_{0,\bmu}$,
$\bfU_{\mu,F}=\bfU_{0,\bmu,F}$ and
$\bfU_{\mu,R}=\bfU_{0,\bmu,R}.$
We define $\bfU_{\mu}^+$, $\bfU_{\mu}^0$ and $\bfU_{\mu}^-$ similarly.
The triangular decomposition for $\bfU_\mu$ states that the multiplication gives an isomorphism
\begin{align}\label{triangle}
\bfU_{\mu}^\pm\otimes\bfU_{\mu}^0\otimes\bfU_{\mu}^\mp\to\bfU_\mu
\end{align}
We abbreviate 
$$
\zeta_i=\zeta^{d_i}
,\quad
\bfE_{i,n}=(\zeta_i-\zeta_i^{-1})\,x^+_{i,n}
,\quad
\bfF_{i,n}=(\zeta_i-\zeta_i^{-1})\,x^-_{i,n}
.$$
Given complex numbers $a,a_j\in\bbC^\times$ such that $\prod_ja_j^{\bfc_{ji}}=a^{m_i}$ for all $i$, 
let $\tau_a$ be the spectral twist automorphism of the algebra $\bfU_\mu$, which is given by
\begin{align}\label{twist}
\tau_a(x^\pm_{i,m})=a^m x^\pm_{i,m}
 ,\quad
\tau_a(\psi^\pm_{i,\pm n})=a^{\pm n}\psi^\pm_{i,\pm n}
,\quad
\tau_a(\phi^+_{i})=\phi^+_{i}
\quad
\tau_a(\phi^-_{i})=a_i\phi^-_{i}
\end{align}

\smallskip

We now consider shifted truncated affine quantum groups.
Fix the dimension vectors $\alpha$, $\lambda$ and $\mu$ as in \eqref{lam1}.
We define the coweights
$\blambda\in\bfP_+$, $\bmu\in\bfP$ and $\balpha\in\bfQ_+$
as follows
\begin{align}\label{blam}
\blambda=\sum_{i\in I}l_i\,\bomega_i
,\quad
\balpha=\sum_{i\in I}a_i\,\balpha_i,
\quad
\bmu=\blambda-\balpha=\sum_{i\in I}m_i\,\bomega_i
,\quad
m_i=l_i-\sum_{j\in I}a_j\bfc_{ji}.
\end{align}
Recall the notation \eqref{RT2}.
We consider the elements
$\bfZ_i(u)\in R_{T_W}[u^{-1}]$
and
$\bfW_i(u)\in R_T[u^{-1}]$ given by
\begin{align}\label{Z-W}
\bfZ_i(u)=\prod_{s=1}^{l_i}\big(1-\bfzeta_i^2\cbfz_{i,s}u^{-1}\big)
,\quad
\bfW_i(u)=\prod_{s=1}^{a_i}\big(1-\cbfw_{i,s}u^{-1}\big).
\end{align}
By \cite[\S 7]{FT19} there are unique formal series 
$\bfA^\pm_i(u)=\sum_{n\geqslant 0}\bfA^\pm_{i,\pm n}u^{\mp n}$
in $\bfU_{\mu,R}^0\otimes R_{T_W}\llb u^{\mp 1}\rrb$ such that  
\begin{align}\label{psi-A}
\begin{split}
\phi_i^\pm&=(\bfA_{i,0}^\pm)^{-1},\\
\psi^+_i(u)&=
\bfZ_i(u)\cdot \bfA^+_i(u)^{-1}\cdot \bfA^+_i(\zeta_i^{-2}u)^{-1}\cdot
\prod_{i\neq j}\prod_{k=1}^{|\bfc_{ji}|}\bfA^+_j(\zeta_j^{-\bfc_{ji}-2k}u),\\
\psi^-_i(u)&=u^{l_i-m_i}\cdot
\bfZ_i(u)\cdot \bfA^-_i(u)^{-1}\cdot \bfA^-_i(\zeta_i^{-2}u)^{-1}\cdot
\prod_{i\neq j}\prod_{k=1}^{|\bfc_{ji}|}\bfA^-_j(\zeta_j^{-\bfc_{ji}-2k}u).
\end{split}
\end{align}
Here the defining relations of $\phi_i^\pm$ in (a) of \S\ref{sec:SQG} are modified in the following way
\begin{align}\label{psi-phi}
\psi_{i,0}^+=\prod_j(\phi_j^+)^{\bfc_{ji}}
,\quad
\psi_{i,m_i}^-=\prod_{s=1}^{l_i}(-\bfzeta_i^2\cbfz_{i,s})\cdot\prod_j(\phi_j^-)^{\bfc_{ji}}.
\end{align}
Set $\bfD_i=\prod_{t=1}^{a_i}(\cbfw_{i,t})^{\frac12}$.
Recall that $\calA_{\mu,R}^{\lambda,0}=R_{\dot G}\otimes\bf1$.
Let $A_{i,n}^\pm\in\calA_{\mu,R}^{\lambda,0}$ be the coefficient of $u^{-n}$ in 
\begin{align}\label{formula-A2}
\begin{split}
A_i^+(u)=\bfD_i^{-1}\cdot \bfW_i(u)\otimes{\bf1},\quad
A_i^-(u)=\bfzeta_i^{a_i}\cdot u^{a_i}\cdot \bfD_i^{-1}\cdot \bfW_i(u)\otimes {\bf1}
\end{split}
\end{align}

\begin{Proposition}[\cite{VV25}] \label{prop:Phi}
Fix $\zeta\in\bbC^\times$ which  is not a root of unity and $\rho\in {}^0\!\Lambda_\lambda$.
\hfill
\begin{enumerate}[label=$\mathrm{(\alph*)}$,leftmargin=8mm,itemsep=1mm]
\item
There are elements $f^\pm_{i,n}$ in $R_{\dot G^{\omega_{i,\pm 1}}}$  such that the assignment
$$
{\cbfz_{i,s}}\mapsto{\cbfz_{i,s}}\otimes{\bf1}
,\quad
{\bfA_{i,n}^\pm}\mapsto A_{i,n}^\pm
,\quad
{\bfE_{i,n}}\mapsto\bfM^{\omega_{i,-1}}(f^-_{i,n})
,\quad
{\bfF_{i,n}}\mapsto\bfM^{\omega_{i,1}}(f^+_{i,n})$$ 
extends to an $R_{\bGm\times T_W}$-algebra homomorphism 
$$\Psi:\bfU_{\mu,R}\otimes R_{T_W}\to\calA_{\mu,R}^\lambda.$$

\item
Composing $\Psi$ and the specializations at $\rho$ and $\zeta$ yields a surjective algebra homomorphism
\begin{align}\label{Psi1}\Psi:\bfU_\mu\to \calA_\mu^\rho\end{align}
such that $\Psi(\bfU_\mu^0)=\calA_\mu^{\rho,0}$.
\qed
\end{enumerate}
\end{Proposition}

\begin{Remark}\label{rem:A-A}
\hfill
\begin{enumerate}[label=$\mathrm{(\alph*)}$,leftmargin=8mm,itemsep=1mm]
\item
Let $\bfU_\mu^\rho$ be the quotient of $\bfU_{\mu}$ by the two sided ideal generated
the  elements
$
\bfA_{i,\pm m}^\pm
$,
$
\bfA_{i,0}^+\bfA_{i,a_i}^+-(-1)^{a_i}
$
and
$
\bfA_{i,-n}^--\zeta_i^{a_i}\bfA_{i,a_i-n}^+
$
with
$
0\leqslant n\leqslant a_i<m.
$
By \cite[\S 8.3]{FT19}, the map $\Psi$ factorizes through a map
\begin{align}\label{Psi2}\Psi:\bfU_\mu^\rho\to\calA_\mu^\rho\end{align}
This map is surjective. We use the geometric quotient $\calA_\mu^\rho$ throughout.
\item
By \S\ref{sec:CB} we have $f\otimes{\bf1}=\bfM^0(f)$ for each element $f$ in $R_{\dot G}$. 
Up to invertible constants, the map $\Psi$ takes $\bfA_{i,n}^+$ to $A_{i,n}^+=\bfM^0(f_{i,n}^0)$ where
$f_{i,n}^0$ is the class of $\Wedge^n(V_i)$ in $R_{\dot G}$.
\item
In Proposition \ref{prop:Phi}, the algebra $\calA_\mu^\rho$ is the specialization at $\zeta$ and $\rho$
of the Coulomb branch attached to $I$-graded vector spaces $V$, $W$ of dimension $\alpha=\sum_{i\in I}a_i\,\delta_i$ and 
$\sum_{i\in I}l_i\,\delta_i$
for an even coweight $\rho$ as above.
In particular we have $\mu=\lambda-\C\cdot\alpha=\sum_{i\in I}m'_i\,\delta_i$ with $m'_i=l_i-\sum_{j\in I}a_jc_{ji}$.
On the other hand the algebra $\bfU_\mu$ is the $\bmu$-shifted quantum group where 
$\bmu=\sum_{i\in I}m_i\,\bomega_i$ 
and $m_i=l_i-\sum_{j\in I}a_j\bfc_{ji}$
\end{enumerate}
\end{Remark}

\medskip\subsection{Category \texorpdfstring{$\scrO$}{O} and Coulomb branches}\label{sec:O}
Fix $\upsilon^2=\zeta$. We set
$\zeta_i^{k/(2d_i)}=\upsilon^k$ for $k\in\bbZ$.
The lattice $\upsilon^{\bbZ}$ is stable under the root shifts
$\zeta_i^{\pm1}$.
\begin{Definition}\label{def:O1}
Let $\scrO_\mu$ be the category of all finitely generated $\bfU_\mu$-modules $M$ such that
\begin{enumerate}[label=$\mathrm{(\alph*)}$,leftmargin=8mm,itemsep=1mm]
\item the central element $\phi^+_{i}\,\phi^-_{i}-(-\zeta_i)^{-a_i}$ acts by 0 for each $i\in I$,
\item $M=\bigoplus_{n\in\bbZ^I}M[n]$, where
$M[n]=\{v\in M:(\phi_i^+-\upsilon^{n_i})^Nv=0\text{ for all }i
\text{ and some }N\}$,
\item each generalized weight space $M[n]$ is finite dimensional,
\item for each $i$ there is $N_i\in\bbZ$ such that
$n_i\leqslant N_i$ whenever $M[n]\ne0$.

\end{enumerate}
\end{Definition}

An $\ell$-weight is an $I$-tuple  $Z=(Z_i(u))$ of rational functions in $\bbC(u)$
such that $Z_i(u)$ is regular and non zero at $u=\infty$ for all $i\in I$.
Assume that the expansions of the rational function $Z_i(u)$
in powers of $u$ are of the following form
\begin{align*}
Z^+_i(u)=\sum_{n\in\bbN}Z_{i,n}^+\,u^{-n}
 ,\quad
Z^-_i(u)=\sum_{n\geqslant-m_i}Z_{i,-n}^-\,u^{n}
,\quad
Z_{i,0}^+,\,Z_{i,m_i}^-\neq 0
\end{align*} 
where the integers $m_i$ are as in \eqref{blam}.
Then, we will say that $Z$ is an $\ell$-weight of degree $\bmu$. 
For any $\bfU_\mu$-module $M$ in $\scrO_\mu$
the generalized $\ell$-weight space of $M$ of $\ell$-weight $Z$ is
\begin{align}\label{MPsi}
M_Z=\{v\in M\,;\,(\psi^+_{i,n}-Z^+_{i,n})^\infty\cdot v=0\,,\,i\in I\,,\,n\in\bbN\}.
\end{align}
We have
$M=\bigoplus_ZM_Z$, with finite dimensional summands and all $Z$ of degree $\bmu$. 
If $\phi_i^+$ has generalized eigenvalue $\upsilon^{n_i}$ on $M_Z$, then
\begin{align}\label{Cartan-constant}
 Z_j(\infty)=\prod_{i\in I}(\upsilon^{n_i})^{\bfc_{ij}}
       =\upsilon^{\sum_i\bfc_{ij}n_i}.
\end{align}
Because $\bfC$ is invertible and $\upsilon$ is not a root of unity,
\eqref{Cartan-constant} determines $n=(n_i)$ uniquely when it exists.
The simple $L(Z)$ with compatible highest $\ell$-weight $Z$
is generated by a vector $v$ such that
$$x_{i,n}^+\cdot v=0
 ,\quad
\psi^+_{i,n}\cdot v=Z^+_{i,n}v
 ,\quad
i\in I
,\quad
n\in\bbZ.$$
The $q$-character of a module $M\in\scrO_\mu$ is the formal series
$$q\text{-}\!\ch(M)=\sum_Z\dim(M_Z)\,Z.$$
Given two $\ell$-weights $Z=(Z_i)$ and $Z'=(Z'_i)$ the product
$ZZ'$ is the $\ell$-weight such that
\begin{align}\label{ZZ'}(ZZ')_i=Z_iZ'_i.\end{align}
Let $Z_{i,r}$ be the $\ell$-weight of degree $\bomega_i$ given by
$$(Z_{i,r})_j(u)=(1-\zeta^ru^{-1})\ \text{if}\ j=i,\ \text{and}\ (Z_{i,r})_j(u)=1\ \text{else}.$$
The module $L(Z_{i,r})$ is one dimensional and is called a positive
prefundamental representation. A $\ell$-weight $Z$ has a
{constant tuple} $Z(\infty)=(Z_i(\infty))$ and a normalized tuple
$\overline Z=(\overline Z_i)$, where
\[
 \overline Z_i(u)=Z_i(u)/c_i
 ,\quad
 Z=c\,\overline Z
 ,\quad
 c_i=Z_i(\infty)
 ,\quad
 c=(c_i)
\]
We say that $Z$ is $\ell$-dominant if all $Z_i(u)$ are polynomials.
Such a simple $L(Z)$ is one dimensional by \cite[Thm.~5.5]{H23}.

Let ${}^0\scrO_\mu\subset\scrO_\mu$ be the full subcategory of modules
$M$ such that $M_Z=0$ unless
\begin{align}\label{even2}
 \overline Z=\prod_{(i,r)\in{}^0\!I}(Z_{i,r})^{v_{i,r}},
 \quad v=(v_{i,r})\in\bbZ {}^0\!I.
\end{align}
This condition is on the normalized spectral factors $\overline Z_i(u)$, not on $Z_i(\infty)$. 
Define the monomial attached to a full integral $\ell$-weight by
\begin{align}\label{Z-to-monomial}
 \mathbf m(Z)=\prod_{(i,r)\in{}^0\!I}\bfz_{i,r}^{v_{i,r}}.
\end{align}
We call ${}^0\scrO_\mu$ the integral category of $\bfU_\mu$.
Let ${}^0\scrO$ be the sum of all categories ${}^0\scrO_\mu$ over all possible shifts $\bmu$.
Since in  this paper we only consider the integral category $\scrO$, from now on we abbreviate
$\scrO={}^0\scrO$ and $\scrO_\mu={}^0\scrO_\mu.$

Let $\bfC^{(\alpha)}$ be the set of $I$-graded gauge eigenvalue
multisets $(w_{i,r})$ with $a_i$ entries at vertex $i$.
Since $G$ is the determinant cover, a point of $\Max(R_G)$
consists of such a multiset together with $\delta_i\in\bbC^\times$
satisfying $\delta_i^2=\prod_r w_{i,r}$. With $\upsilon^2=\zeta$ as in \S\ref{sec:O}, put
\[
w_{i,r}=\zeta^{2d_i\gamma_{i,r}},\quad
\delta_i=\upsilon^{\sum_r2d_i\gamma_{i,r}}
,\quad\gamma\in{}^0\!\Lambda_\alpha.
\]
These values define the chosen lifted point
$\m_{\rho,\gamma}\in\Max(R_G)$.
Let ${}^0\!\Max(R_G)$ be the set of all these lifted points.
Under the algebra isomorphisms 
$\calA_\mu^{\rho,0}\cong R_G$
in \eqref{CL} we identify $\Max(\calA_\mu^{\rho,0})\cong \Max(R_G)$.
Let ${}^0\!\Max(\calA_\mu^{\rho,0})$ be the pre-image of ${}^0\!\Max(R_G)$ 
and $\bfm_{\rho,\gamma}\in{}^0\!\Max(\calA_\mu^{\rho,0})$ the pre-image of $\m_{\rho,\gamma}$.
For each $\gamma,$ $\eta$ in ${}^0\!\Lambda_\alpha$ we set
\begin{align}\label{A-gamma-eta}
\calA_{\gamma,\eta}^\rho=\lim_k\calA_\mu^\rho\,/\,(\bfm_{\rho,\gamma}^k\star\calA_\mu^\rho+
\calA_\mu^\rho\star\bfm_{\rho,\eta}^k).
\end{align}
We define
\begin{align*}
\widehat\calA_\mu^\rho=\bigoplus_{\gamma,\eta\in{}^0\!\Lambda_\alpha^+}\calA_{\gamma,\eta}^\rho
\end{align*}
The multiplication $\star$ equips $\widehat\calA_\mu^\rho$ with a complete topological algebra structure by \cite{VV25}.
Let 
$\bfe_{\rho,\gamma}$ denote the unit in $\calA_{\gamma,\gamma}^\rho$.
We have
$$\calA_{\gamma,\eta}^\rho=\bfe_{\rho,\gamma}\star\widehat\calA_\mu^\rho \star\bfe_{\rho,\eta}.$$
For each $\calA_\mu^\rho$-module $M$, we set
\begin{align}\label{WM}M^\lf=\bigoplus_{\gamma}M_{\rho,\gamma}
\end{align}
where the sum runs over the set of all refinements $\dalpha$ of $\alpha$ and all coweights $\gamma$ in ${}^0\!\Lambda_\dalpha^+$,
and
\begin{align}\label{Mrg0}M_{\rho,\gamma}=\{x\in M\,;\,\exists k\,,\,(\bfm_{\rho,\gamma})^kx=0\}.\end{align}
The action of $\calA_\mu^\rho$ on $M$ yields a smooth representation of 
$\widehat\calA_\mu^\rho$ on $M^\lf$
such that 
$\bfe_{\rho,\gamma}\cdot M^\lf=M_{\rho,\gamma}.$
We abbreviate
\begin{align}\label{lambda-gamma}
\begin{split}
\|\gamma_i\|=\gamma_{i,1}+\gamma_{i,2}+\cdots+\gamma_{i,a_i},\quad
\|\gamma\|=\sum_{i\in I}\|\gamma_i\|,\quad
\blambda_\gamma=\sum_{i\in I}\|\gamma_i\|\cdot\bcalpha_i
\end{split}
\end{align}
Since the morphism $\Psi:\bfU_\mu\to\calA_\mu^\rho$ is surjective, 
the pullback yields an embedding of categories 
$\calA_\mu^\rho\text{-}\mod\to\bfU_\mu\text{-}\mod.$
The truncated integral
category is the full subcategory
\begin{align}\label{Orho}
\scrO_\mu^\rho=\{M\in\scrO_\mu\cap\calA_\mu^\rho\text{-}\mod:
 M=\bigoplus_{\gamma\in{}^0\!\Lambda_\alpha^+}M_{\rho,\gamma}\}.
\end{align}
The spaces $M_{\rho,\gamma}$ in \eqref{Mrg0} retain the 
Cartan character and its determinant lift.
Taking the sum over all coweights $\bmu$ gives $\scrO^\rho$.
Let $\Irr(\scrO_\mu^\rho)$ be the set of isomorphism classes of simple objects in $\scrO_\mu^\rho$.
We need the following result proved in \cite{VV25}.

\begin{Proposition}[\cite{VV25}]\label{prop:HC}
The assignment $M\mapsto M^\lf$ is an equivalence from
$\scrO_\mu^\rho$ to the category of finitely generated unital smooth
$\widehat\calA_\mu^\rho$-modules such that the sums
$\bigoplus_{\blambda_\gamma=\nu}M_{\rho,\gamma}$
are finite dimensional for all $\nu\in\bcfQ$, and each
$\{\|\gamma_i\|:M_{\rho,\gamma}\neq0\}$ is bounded above.
\end{Proposition}

\begin{proof}
Let us recall briefly the proof.
Put $A=\calA_\mu^\rho$ and $B=\calA_\mu^{\rho,0}$.
For each $a\in A$, the bimodule $BaB$ is finite over $B$ on both
sides by \cite[Lem.~4.2.7(c)]{VV25}.
The quotient $BaB/(BaB)(\bfm_{\rho,\eta})^k$ is finite dimensional and has only finitely
many left $B$-characters. Hence, if $\bfm_{\rho,\eta}^k x=0$ and $\bfe_{\rho,\eta}x=x$, then
\[
a x=\sum_\gamma a_{\gamma,\eta}x
\]
has finitely many nonzero terms. 
Here $a_{\gamma,\eta}$ is the image
of $a$ in \eqref{A-gamma-eta}.
Thus  a smooth completed module belongs to $\scrO_\mu^\rho$.
Conversely, if $M=\bigoplus_\eta M_{\rho,\eta}$ is an $A$-module
with finite dimensional generalized $B$-weight spaces, each map
$a\mapsto\operatorname{pr}_\gamma(a|_{M_{\rho,\eta}})$
annihilates $\bfm_\gamma^k A+A\bfm_\eta^k$ for $k\gg0$,
so extends uniquely to the completed $(\gamma,\eta)$-corner.
These constructions are inverse and preserve finite generation.

Finally, \eqref{psi-A}-\eqref{formula-A2} give the integral
$\ell$-weights and the generalized eigenvalue
$\phi_i^+=\zeta_i^{\|\gamma_i\|}
=\upsilon^{2d_i\|\gamma_i\|}$ on $M_{\rho,\gamma}$.
Thus $\blambda_\gamma=\nu$ fixes the weight in
Definition~\ref{def:O1}.
\end{proof}

We now consider the simple modules in the category $\scrO$.
For each dominant coweight $\gamma$ in ${}^0\!\Lambda_\alpha^+$
we define the $\ell$-weight
\begin{align}\label{ZRG}
Z_{\rho,\gamma}=Z_\rho\cdot (A_\gamma)^{-1}\end{align}
The multiplication is the componentwise multiplication in \eqref{ZZ'}.
The $I$-tuples $Z_\rho=(Z_{\rho,i})$ and $A_\gamma=(A_{\gamma,i})$ are given by
\begin{align}
\label{Z-A-gamma}
\begin{split}
Z_{\rho,i}(u)=\prod_{s=1}^{l_i}\big(1-\zeta_i^{2+2\rho_{i,s}}u^{-1}\big),\quad
A_{\gamma,i}(u)= a_{\gamma_i}(u)\cdot a_{\gamma_i}(\zeta_i^{-2}u)\cdot
\prod_{i\neq j}\prod_{k=1}^{|\bfc_{ji}|}a_{\gamma_j}(\zeta_j^{-\bfc_{ji}-2k}u)^{-1}
\end{split}
\end{align}
where
\begin{align}\label{a}a_{\gamma_i}(u)=\zeta_i^{-\|\gamma_i\|}\prod_{r=1}^{a_i}\big(1-\zeta_i^{2\gamma_{i,r}}u^{-1}\big).\end{align}
The factors in
\eqref{Z-A-gamma}-\eqref{a} give
\begin{align}\label{full-weight-constant}
 Z_{\rho,\gamma,j}(\infty)
 =\prod_{i\in I}\zeta_i^{\bfc_{ij}\|\gamma_i\|}
 =\upsilon^{\sum_i\bfc_{ij}\sum_r 2d_i\gamma_{i,r}}.
\end{align}
The generalized eigenvalue of $\phi_i^+$ is
$\upsilon^{\sum_r 2d_i\gamma_{i,r}}$.
That of $\phi_i^-$ follows from
the central relation.
Since $(i,2d_i\gamma_{i,r})\in{}^0\!I$, the {normalized} tuple
$\overline Z_{\rho,\gamma}$ satisfies \eqref{even2}, and
\begin{align}\label{geometric-monomial}
 \mathbf m(Z_{\rho,\gamma})=\bfz_\rho\bfa_\gamma^{-1}
 =\bfz_{\rho,\gamma}.
\end{align}
Here the monomials are those of \eqref{z-a}. The $\ell$-weight
has degree $\bmu$ in the sense of \S\ref{sec:O}.
Consequently $L(Z_{\rho,\gamma})\in\Irr(\scrO_\mu)$.
We abbreviate
$L(\rho,\gamma)=L(Z_{\rho,\gamma})$.
Our goal is to characterize the set of simple modules $\Irr(\scrO_\mu^\rho)$.
Recall the following result.

\begin{Proposition}[\cite{VV25}]\label{prop:Irr-O}
We have $\Irr(\scrO_\mu^\rho)\subset\{L(\rho,\gamma)\,;\,\gamma\in{}^0\!\Lambda_\alpha^+\}$.
\qed
\end{Proposition}

For any module $M$ in $\scrO_\mu$ we abbreviate  
\begin{align}\label{Mrg}M_{\rho,\gamma}=M_{Z_{\rho,\gamma}}.\end{align}
This notation is compatible with the notations \eqref{Mrg0} and \eqref{Orho}.
We define the weight of the $\ell$-weight subspace $M_{\rho,\gamma}$ to be the element of $\bcfP$ given by
\begin{align}\label{weight}\sum_{i\in I}\|\rho_i\|\cdot\bcomega_i-\blambda_\gamma.\end{align}
On $M_{\rho,\gamma}$, the element $\phi_i^+$ has generalized eigenvalue
$\zeta_i^{\|\gamma_i\|}=\upsilon^{\sum_r 2d_i\gamma_{i,r}}$.

\begin{Remark}\label{rem:degree}\hfill
\begin{enumerate}[label=$\mathrm{(\alph*)}$,leftmargin=8mm,itemsep=1mm]
\item
Recall the prefundamental $\ell$-weight $Z_{i,k}$ introduced in
Definition~\ref{def:O1}. Write
\[
\overline A_{i,k}=Z_{i,k}Z_{i,k+2d_i}
\prod_{j\neq i}\prod_{n=1}^{|\bfc_{ij}|}
Z_{j,k+b_{ij}+2d_in}^{-1}.
\]
The full root tuple has componentwise Cartan constants:
\begin{align}\label{Aik}
 (A_{i,k})_j=\upsilon^{-k\bfc_{ij}}
                    (\overline A_{i,k})_j.
\end{align}
Then, we have
\begin{align}\label{Z-A}
Z_\rho=\prod_{i\in I}\prod_{s=1}^{l_i}Z_{i,2d_i+2d_i\rho_{i,s}},\quad
A_\gamma=\prod_{i\in I}\prod_{r=1}^{a_i}A_{i,2d_i\gamma_{i,r}}
\end{align}
\item
The triangular decomposition \eqref{triangle} implies that for each
dominant coweights $\gamma$, $\eta$ in ${}^0\!\Lambda_\alpha^+$
we have
\begin{align}\label{L-weights}
L(\rho,\gamma)_{\rho,\eta}\neq 0\Rightarrow \blambda_\eta\in\blambda_\gamma-\bcfQ_+.
\end{align}
\end{enumerate}
\end{Remark}

\medskip\subsection{Decategorification of the category \texorpdfstring{$\scrO$}{O}}\label{sec:LCB1}
Fix $\balpha$, $\blambda$, $\bmu$ as in \eqref{blam} and
$\alpha$, $\lambda$, $\mu$ and $V$, $W$ as in \eqref{lam1}.
Fix $\rho\in{}^0\!\Lambda_\lambda$. If $W=0$, the empty tensor product
below is understood to be $\bbC$.
We define the $\dI$-graded vector space $\dW$ as in \eqref{VW'}
and the $\dI^\bullet$-graded vector space $\dW^\bullet$ as in \eqref{dbfVW}.
Set $\dlambda=\dim_{\dI}\dW$.
Given an $\dI$-graded vector space $\dV$ of dimension $\dalpha$ which refines the $I$-graded vector space $V$,
we define the dimension vector $\dmu$ as in \eqref{dlam1}.
Consider the sequence $\dw_\rho=(\dw_{\rho,k})$ with
$\dw_{\rho,k}=\dim_{\dI}\dW^k$ as in \eqref{w-rho}.
We have 
$$\dw_{\rho,k}=\sum_{\dii\in\dI}\sharp\{s\,;\,2d_i\rho_{i,s}=k+s_i\}\,\delta_\dii
,\quad
\dii=(i,r)
,\quad
r\equiv_{2d_i}k.$$
Recall the subset $\scrP(\dlambda)\subset(\bbN\dI)^\bbZ$ introduced in \S\ref{sec:CQH}.
Set
\begin{align*}
\P(\dlambda)&=\{\dww=(\dww_1,\dww_2,\dots,\dww_m)\,;\,
\dww_s\in\bbN\dI\smallsetminus\{0\}\,,\,m\in\bbN\,,\,\dww_1+\dww_2+\cdots+\dww_m=\dlambda\}
\end{align*}
For any $\dw\in \scrP(\dlambda)$, let $m\in\bbN$ and $l_1<l_2<\dots<l_m$ be the integers such that
$$\{l_1,l_2,\dots,l_m\}=\{l\in\bbZ\,;\,\dw_l\neq 0\}.$$
Assigning to the sequence $\dw$ the $m$-tuple 
$\dww$ such that 
$\dw_{l_s}=\dww_s$ for all $s=1,\dots,m$ yields a map
\begin{align}\label{pi1}
\pi:\scrP(\dlambda)\to \P(\dlambda),\quad \dw\mapsto \dww
\end{align}
Let $\dww_\rho=\pi(\dw_\rho)$ where $\dw_\rho$ is as above.
We abbreviate 
 $$
{}^0\bfT_\dmu^\rho={}^0\bfT_\dmu^{\dw_\rho}
,\quad
{}^0\bfR_\dmu^\rho={}^0\bfR_\dmu^{\dw_\rho}
,\quad
{}^0\!e_{\rho,\dmu}={}^0\!e_{\dw_\rho,\dmu}
,\quad \text{etc}.$$

A $\bfT_\dmu^\rho$-module is said to be odd if it is killed by the idempotent ${}^0\!e_{\rho,\dmu}$. 
The category of nilpotent ${}^0\bfT_\dmu^\rho$-modules is
the quotient of the category of nilpotent $\bfT_\dmu^\rho$-modules by the Serre subcategory generated by all
odd nilpotent modules. 
Let ${}^0\bfT_\dmu^\rho\-\nilp$ denote this category.
We have the quotient functor 
$$\bfT_\dmu^\rho\-\nilp\to {}^0\bfT_\dmu^\rho\-\nilp,\quad M\mapsto {}^0\!e_{\rho,\dmu}\cdot M$$ 
It yields a surjective morphism of complexified Grothendieck groups
\begin{align}\label{decat1}
K(\bfT_\dmu^\rho\-\nilp)\to
K({}^0\bfT_\dmu^\rho\-\nilp)
\end{align}
Following \eqref{Llambda}, we abbreviate   
$$D(\rho)=D(\dww_\rho)=\bigotimes_kD(\dw_{\rho,k}).$$
If $W=0$, the cyclotomic ideal following \eqref{eQH1} kills all
idempotents in nonzero dimension vectors, and the only remaining
algebra is $\bbC$ in dimension zero. For $W\ne0$, by \cite[Prop.~2.2.2]{VV25} and
\eqref{decat1} (and for $W=0$ directly), there is a surjective linear map
\begin{align}\label{decat2}
D(\rho)_\dmu^\vee\to
K({}^0\bfT_\dmu^\rho\-\nilp)
\end{align}
where $D(\rho)^\vee$ is the dual of the $\dfrakg$-module $D(\rho)$.
Let ${}^0\!D(\rho)_\dmu$
be the image of the transpose of \eqref{decat2} and
\begin{align}\label{0L}{}^0\!D(\rho)=\bigoplus_\dmu{}^0\!D(\rho)_\dmu.\end{align}
Let ${}^0\!D(\rho)_\mu$ be the sum of the weight spaces ${}^0\!D(\rho)_\dmu$ 
where $\dalpha$ runs
over the set of all refinements of $\alpha$ and $\dalpha$ and $\dmu$ are as in \eqref{dlam1}.
Similalrly, we set
\begin{align}\label{0Tbmu}
{}^0\bfT_\mu^\rho=\bigoplus_{\dmu}{}^0\bfT_{\dmu}^\rho
,\quad
{}^0\bfR_\mu^\rho=\bigoplus_{\dmu}{}^0\bfR_\dmu^\rho\end{align}
where the sums run over the set of all dimension vectors $\dalpha$ in $\bbN \dI$ which refine the dimension vector $\alpha$ in $\bbN I$.

\begin{Proposition}[\cite{VV25}]\label{prop:Parity} \hfill
\begin{enumerate}[label=$\mathrm{(\alph*)}$,leftmargin=8mm,itemsep=2mm]
\item
The map \eqref{decat2} identifies the vector space $K({}^0\bfT^\rho\-\nilp)^\vee$ with ${}^0\!D(\rho)$, 
and $K({}^0\bfT_\mu^\rho\-\nilp)^\vee$ with ${}^0\!D(\rho)_\mu$. 
\item
The subspace ${}^0\!D(\rho)$ of $D(\rho)$ is a $\dfrakg$-submodule which is
spanned by a subset of the canonical basis.
\end{enumerate}
\qed
\end{Proposition}

Now, we consider two dominant even coweights $\gamma$ and $\eta$ in ${}^0\!\Lambda_\dalpha^+$ we consider the fibered product
\begin{align}\label{Z-completed}
{}^0\scrZ_{\gamma,\eta}^\rho={}^0\scrX_\gamma^\rho\times_{ \dN}{}^0\scrX_\eta^\rho.\end{align}
Taking the disjoint union over all  $\gamma$, $\eta$ we get the following scheme
$${}^0\scrZ_{\dmu}^\rho=\bigsqcup_{\gamma,\eta\in{}^0\!\Lambda_\dalpha^+}{}^0\scrZ_{\gamma,\eta}^\rho.$$
Since
${}^0\bfR_{\dmu}^\rho$ is the convolution algebra of ${}^0\scrZ_{\dmu}^\rho$,
it is the sum of the direct summands
${}^0\bfR_{\gamma,\eta}^\rho$
over all pairs $(\gamma,\eta)$ as above. 
For $\dv_\gamma$ as in \eqref{v-gamma} we abbreviate
\begin{align}\label{erg}e_{\rho,\gamma}=e_{\dw_\rho,\dv_\gamma}\end{align}
where $e_{\dw,\dv}$ is as in \eqref{eQH1}.
We have 
$${}^0\bfR_{\gamma,\eta}^\rho=e_{\rho,\gamma}\cdot{}^0\bfR_\mu^\rho \cdot e_{\rho,\eta}$$
Let ${}^0\widehat\bfR_\mu^\rho$ be the nilpotent completion of 
${}^0\bfR_\mu^\rho$, see \S\ref{sec:CQH}.
The algebra comparison of \cite{VV25}, together with
Proposition~\ref{prop:HC}, gives the following.

\begin{Theorem}\label{thm:Main}\hfill
\begin{enumerate}[label=$\mathrm{(\alph*)}$,leftmargin=8mm,itemsep=1mm]
\item
There is a topological algebra isomorphism 
\begin{align}\label{Theta}\Theta:\widehat\calA_\mu^\rho\to{}^0\widehat\bfR_\mu^\rho.\end{align}
\item
For every pair $\gamma,\eta$ indexing \eqref{A-gamma-eta},
composing $\Psi$, the $(\gamma,\eta)$-completion and $\Theta$
yields a linear map with dense image
\begin{align}\label{Omega}
\Omega_{\gamma,\eta}:\bfU_\mu\to
 e_{\rho,\gamma}\,{}^0\widehat\bfR_\mu^\rho e_{\rho,\eta}.
\end{align}
\item
The pushforward along $\Theta$ yields an equivalence of categories 
\begin{align}\label{Theta*}\Theta_*:\scrO_\mu^\rho\to{}^0\bfT_\mu^\rho\-\nilp.\end{align} 
For $M\in\scrO_\mu^\rho$
there is a linear isomorphism $M\cong\Theta_*(M)$ which identifies the $\ell$-weight spaces
$M_{\rho,\gamma}$ and $e_{\rho,\gamma}\cdot\Theta_*(M)$. 
\item
There is a linear isomorphism 
$K(\scrO^\rho)\cong{}^0\!D(\rho)^\vee$ which identifies the subspaces
$K(\scrO_\mu^\rho)$ and ${}^0\!D(\rho)_\mu^\vee$.
This isomorphism takes the classes of the simple modules in $K(\scrO^\rho)$ to the elements of the
dual canonical basis of ${}^0\!D(\rho)^\vee$ and yields a bijection 
\begin{align}\label{Irr-B}\Irr(\scrO^\rho)\cong {}^0\!B(\rho).\end{align}
\item
There is a representation of $\dfrakg$ on  $\scrO^\rho$ by exact functors, yielding
a representation of $\dfrakg$ on $K(\scrO^\rho)$ which is identified with the $\dfrakg$-module ${}^0\!D(\rho)^\vee$.
\end{enumerate}
\end{Theorem}

\begin{proof}
Part (a) follows from \cite{VV25} and Proposition~\ref{prop:HC}.
For (b), the surjection $\Psi$ and \eqref{A-gamma-eta} give a dense
image in each $\calA_{\gamma,\eta}^\rho$. For (c), let $M$ be a finitely generated nilpotent
${}^0\bfR_\mu^\rho$-module with finite dimensional $e_{\rho,\gamma}M$.
The cyclotomic ideal is generated by $e_{\rho,\gamma}$ with
$\max(\dv_\gamma)>\max(\dw_\rho)$. If these act by zero,
at fixed
$(\|\gamma_i\|)_i$ only finitely many $\gamma$ occur, giving
finite dimensional weight spaces and the bounds of Definition~\ref{def:O1}.
Conversely, assume these bounds and suppose $e_{\rho,\gamma}M\ne0$
with $k=\max(\dv_\gamma)>\max(\dw_\rho)$.
Choose a positive integer $p$ divisible by all $2d_i$ and define $\gamma'$ via
\eqref{v-gamma} by replacing the term $\dv_{\gamma,k}$ at degree $k$
by the same term at degree $k+p$, leaving all other degrees unchanged.
This changes only the index of the last nonzero quotient of the $\bbZ$-flag. 
Let $f:{}^0\scrX_\gamma^\rho\xrightarrow{\sim}{}^0\scrX_{\gamma'}^\rho$
be the resulting equivariant isomorphism over $\dN$.
The fundamental classes of the graphs of $f$ and $f^{-1}$
in the corresponding fibre products give convolution elements $a$ and $b$ such that
$ba=e_{\rho,\gamma}$ and $ab=e_{\rho,\gamma'}$.
Thus multiplication by $a$ identifies $e_{\rho,\gamma}M$ with
$e_{\rho,\gamma'}M$, so $e_{\rho,\gamma'}M\ne0$. Iteration makes some $\|\gamma_i\|$
unbounded above, contrary to the assumed bounds, compare 
\cite[Thm.~4.3.1(b)]{VV25}. Thus the action factors through the cyclotomic
quotient.
Parts (d), (e) follow from Proposition~\ref{prop:Parity} and the
exact quiver Hecke functors transported by (c).
\end{proof}

Other orientations are obtained by the Fourier
transforms of Proposition~\ref{prop:sink} and
Corollary~\ref{cor:orientation}, with the corresponding
incidence conditions on the $\bbZ$-flags in \eqref{X}.

For $L(\rho,\gamma)\in\scrO_\mu^\rho$, put
\begin{align}\label{L-D}
\scrL(\rho,\gamma)=\Theta_*(L(\rho,\gamma)).
\end{align}
By Theorem~\ref{thm:Main}(c), these are all simple objects of
${}^0\bfT_\mu^\rho\-\nilp$, up to isomorphism.
Theorem \ref{thm:Main} and \eqref{L-weights} imply that
\begin{align}\label{scrL-weights}
e_{\rho,\eta}\cdot\scrL(\rho,\gamma)\neq 0\Rightarrow \blambda_\eta\in\blambda_\gamma-\bcfQ_+\ \text{and}\ 
e_{\rho,\gamma}\cdot\scrL(\rho,\gamma)\cong\bbC.
\end{align}

\medskip\subsection{The crystal of the category \texorpdfstring{$\scrO$}{O}}
\label{sec:crystal}
In this section we consider the crystal bases 
\begin{align}\label{B-B}{}^0\!B(\rho),\quad B(\rho)\end{align} 
of the $\dfrakg$-modules ${}^0\!D(\rho)$ and $D(\rho)$ in \eqref{0L} and \eqref{Llambda}.
Proposition \ref{prop:Parity} identifies the crystal basis ${}^0\!B(\rho)$ of the $\dfrakg$-module ${}^0D(\rho)$
with the set $\Irr({}^0\bfT^\rho\-\nilp)$
of isomorphism classes of simple objects in the category ${}^0\bfT^\rho\-\nilp$.
Our goal is to describe the crystal operators on the set $\Irr({}^0\bfT^\rho\-\nilp)$ for a future use.
Recall first the following fact.

\begin{Proposition}\label{prop:EF}
There are exact endofunctors 
$\calE_\dii,$ $\calF_\dii$ of ${}^0\bfT^\rho\text{-}\nilp$ with $\dii\in\dI$
which categorify the $\dfrakg$-action on ${}^0\!D(\rho)$
under the identification $K({}^0\bfT^\rho\-\nilp)^\vee\cong{}^0\!D(\rho)$.
\end{Proposition}

\begin{proof}
For $W=0$, the assertion is immediate from the preceding description.
Assume $W\ne0$. Let us first review a few facts on Webster's tensor
product algebras, following \cite[\S2.1.4]{VV25}.
Fix $\dalpha,$ $\dlambda,$ $\dmu$ and $\dV$, $\dW$, $\dN$ as in  \S\ref{sec:LCB1}, as well as
the sequence $\dw=\dw_\rho$ and the $m$-tuple $\dww=\pi(\dw)=(\dww_1,\dww_2,\dots,\dww_m)$
where the map $\pi$ is as in \eqref{pi1}.
Let $\T_\dmu^\rho$ be the tensor product algebra associated with the quiver $\dQ$ and the tuple $\dww$ and let
$\T_\dmu^\rho\,\-\nilp$ be its category of finite dimensional nilpotent representations, see below for more details.
The tensor-product induction and restriction functors are realized by
adjoining an initial one-dimensional subspace supported at $\dii$
to a complete flag, see
\cite[\S2.1.4 and the proof of Prop.~2.2.2(b)]{VV25}. 
Hence, there is a pair $(F_\dii,E_\dii)$ of adjoint exact functors 
which categorify the $\dfrakg$-action on $D(\dww)$
$$E_\dii:\T_\dmu^\rho\,\-\nilp\to\T_{\dmu+\dC\delta_\dii}^\rho\-\nilp,
\quad F_\dii:\T_\dmu^\rho\,\-\nilp\to\T_{\dmu-\dC\delta_\dii}^\rho\-\nilp.$$ 
Let $\T^\rho=\bigoplus_\dmu\T_\dmu^\rho$.
There is an idempotent ${}^0\e_\rho$ of $\T^\rho$
 and an equivalence of categories
\begin{align}\label{T-T-abstract}
{}^0\bfT^\rho\,\-\nilp\cong{}^0\T^\rho\,\-\nilp
\end{align}
where ${}^0\T^\rho\,\-\nilp$ is the category of finite dimensional representations of the subalgebra 
$${}^0\T^\rho:={}^0\e_\rho\cdot \T^\rho\cdot {}^0\e_\rho.$$
The idempotent ${}^0\e_\rho$ is denoted ${}^0\e_\dww$ in \cite[\S2.2.2]{VV25}.
Every object of ${}^0\T^\rho\-\nilp$ has finite length
since it is a finite dimensional module.
By \eqref{T-T-abstract} and \eqref{Theta*}, the same holds
for ${}^0\bfT^\rho\-\nilp$ and $\scrO^\rho$.
The functors $E_\dii,F_\dii$ descend to exact functors on
${}^0\T^\rho\-\nilp$. Transport through \eqref{T-T-abstract}
gives $\calE_\dii,$ $\calF_\dii$. Transport through \eqref{Theta*}
gives exact functors on the generalized weight category $\scrO^\rho$,
categorifying the same $\dfrakg$-module. 
\end{proof}

For a finite length $B$-module $M$, write
$\operatorname{hd}(M)=M/\operatorname{rad}M$ for its head.
If $M$ has simple head $L$ and $e\in B$ is an idempotent with $eL\ne0$,
we have $\operatorname{hd}(eM)=eL$. Indeed, if $N\subsetneq eM$ is an
$eBe$-submodule, then $eBN=N$, so $BN\subsetneq M$ and
$N\subseteq e\operatorname{rad}M$.

By \cite[Thm.~7.2]{LW15}, the heads of the tensor product induction
and restriction functors define the normal crystal $B(\rho)$.
Both functors preserve the Serre subcategory of odd modules by
\cite[proof of Prop.~2.2.2(b)]{VV25}. Hence the odd simple labels
form a union of connected components, by the partial-inverse property
of the crystal operators. By the head property above, idempotent
truncation and \eqref{T-T-abstract} identify the complementary
components with the normal crystal ${}^0\!B(\rho)$, with operators
\begin{align}\label{EFBB}
\widetilde\calE_\dii,\widetilde\calF_\dii:{}^0\!B(\rho)\to{}^0\!B(\rho)\sqcup\{0\}
\end{align}
given by the heads of $\calE_\dii(M)$ and $\calF_\dii(M)$, respectively,
for each simple $M$, with value $0$ for the zero module.

We describe the functors of Proposition~\ref{prop:EF} using the
geometric realization of the tensor product algebra \cite[\S2.1.4]{VV25}.
Keep the notation of \S\ref{sec:LCB1}. Write $n=|\dalpha|=\sum_\dii a_\dii$,
let $l_1<\cdots<l_m$ be the support of $\dw_\rho$, and put
$\W^{\leqslant s}=\bigoplus_{k\leqslant l_s}\dW^k$.
A complete flag type of dimension $\dalpha$ is a pair 
\begin{align}\label{DVK}\dd=(\dvv,\kappa)\end{align}
 with
\[
 \dvv\in\dI^n,\quad \sum_{l=1}^n\delta_{\dvv_l}=\dalpha,\quad
 \kappa\in\bbN^m,\quad 0\leqslant\kappa_1\leqslant\cdots\leqslant\kappa_m\leqslant n.
\]
Let $\F\ell_\dvv$ be the variety of complete $\dI$-graded flags
$0=\F^{\leqslant0}\subseteq\cdots\subseteq\F^{\leqslant n}=\dV$
with $\dim_\dI(\F^{\leqslant l}/\F^{<l})=\delta_{\dvv_l}$. Put
\begin{align}\label{XX}
 \X_\dd^\rho=\{(\F,A,B)\in\F\ell_\dvv\times\dN\,;\,
 A(\W^{\leqslant s})\subseteq\F^{\leqslant\kappa_s}\,,\,
 B(\F^{\leqslant l})\subseteq\F^{<l}\ \text{for all }s,l\}.
\end{align}
The projection 
\begin{align}\label{PD}\pi_\dd:\X_\dd^\rho\to\dN\end{align} is projective, and
$\X_\dd^\rho$ is a vector bundle over $\F\ell_\dvv$.
Let $\R^\rho$ be the convolution algebra with corners
\begin{align}\label{ERE}
 \e_{\rho,\dd}\R^\rho\e_{\rho,\dd'}
 =H_\bullet^\dG(\X_\dd^\rho\times_\dN\X_{\dd'}^\rho,\bbC),
\end{align}
with diagonal idempotents $\e_{\rho,\dd}=\e_{\dww_\rho,\dd}$. 
Recall that the tensor product algebra is the cyclotomic quotient 
\begin{align}\label{tT-T}
 \R^\rho\longrightarrow\T^\rho
\end{align}
of \cite[\S2.1.4]{VV25}.

Fix a total order on $\dI$ with $\dii<\djj$ for each arrow $\dii\to\djj$.
For $\dv\in{}^0\scrP(\dalpha)$ define the complete flag type
\begin{align}\label{pi}
 \pi(\dv)=(\dvv,\kappa),\quad
 \kappa_s=\sum_{k\leqslant l_s}|\dv_k|,
\end{align}
where $\dvv$ lists the vertices of each $\dv_k$ with multiplicities,
in the chosen order, for increasing $k$.
Restricting to the idempotents indexed by $\pi(\dv)$ for all even
sequences $\dv$ defines ${}^0\R^\rho$ and its image
${}^0\T^\rho$ in $\T^\rho$.
If $\pi(\dv)=\dd$, forgetting the refining steps of the complete flag gives
\begin{align}\label{FB}\X_\dd^\rho\cong\F\ell_\dvv\times_{\Fl_\dv}\scrX_\dv^\rho.
\end{align}
The fibre of $\F\ell_\dvv\to\Fl_\dv$ is a product of complete flag
varieties. In dimension $\dalpha$, define the
$({}^0\bfR^\rho,{}^0\R^\rho)$- and
$({}^0\R^\rho,{}^0\bfR^\rho)$-bimodules $P_\dalpha,Q_\dalpha$
as the direct sums of the components
\begin{align}\label{Morita-geometric}
\begin{split}
 e_{\dw_\rho,\dv}P_\dalpha\e_{\rho,\dd}
 =H_\bullet^\dG(\scrX_\dv^\rho\times_\dN\X_\dd^\rho,\bbC),\quad
 \e_{\rho,\dd}Q_\dalpha e_{\dw_\rho,\dv}
 =H_\bullet^\dG(\X_\dd^\rho\times_\dN\scrX_\dv^\rho,\bbC),
\end{split}
\end{align}
for $\dv\in{}^0\scrP(\dalpha)$ and
$\dd\in\pi({}^0\scrP(\dalpha))$, with both actions given by convolution.
By the flag bundle formula, the two families of incidence complexes
on $\dN$ generate the same additive category up to shifts.
Thus convolution gives the inverse Morita bimodules of
Proposition~\ref{prop:1}, see
\cite[proof of Prop.~2.1.4, (2.1.38), (2.1.42)]{VV25}.
Their base changes on both sides to the cyclotomic quotients,
denoted by the same symbols, are again inverse bimodules by
\cite[Rem.~2.1.7(b), Prop.~2.2.2(b), (2.2.19)]{VV25}.
We obtain the Morita equivalences
\begin{align}\label{T-T}
 {}^0\R^\rho\-\nilp\cong{}^0\bfR^\rho\-\nilp,
 \quad {}^0\T^\rho\-\nilp\cong{}^0\bfT^\rho\-\nilp.
\end{align}

Put $\dbeta=\dalpha+\delta_\dii$. For a dimension vector $\nu\in\bbN\dI$,
write ${}^0\R^\rho_\nu$, ${}^0\T^\rho_\nu$ and ${}^0\bfT^\rho_\nu$ for the
summands of ${}^0\R^\rho$, ${}^0\T^\rho$ and ${}^0\bfT^\rho$ of dimension
$\nu$, respectively (corresponding to the weight $\dlambda-\dC\nu$).
For $\dd=(\dvv,\kappa)\in\pi({}^0\scrP(\dalpha))$ set
\[
 (\dii,\dd)=((\dii,\dvv_1,\ldots,\dvv_n),\kappa+(1,\ldots,1)),\quad
 f_{\dii,\dalpha}=\sum_{\dd\in\pi({}^0\scrP(\dalpha))}\e_{\rho,(\dii,\dd)}.
\]
The type $(\dii,\dd)$ belongs to $\pi({}^0\scrP(\dbeta))$:
if $\dd=\pi(\dv)$, add $\delta_\dii$ to $\dv$ at an even position
below the supports of $\dv$ and $\dw_\rho$. Adjoining the first line of the complete flag
induces the homomorphism
\begin{align}\label{crystal-embedding}
 \phi_{\dii,\dalpha}:{}^0\T^\rho_\dalpha\longrightarrow
 f_{\dii,\dalpha}{}^0\T^\rho_\dbeta f_{\dii,\dalpha}.
\end{align}
It takes $\e_{\rho,\dd}$ to $\e_{\rho,(\dii,\dd)}$,
the equivariant first Chern class of the tautological line bundle
$\F^{\leqslant l}/\F^{<l}$ to that of
$\F^{\leqslant l+1}/\F^{<l+1}$, and the crossing
correspondences to those on the complete flag in the quotient. These formulas on
convolution generators define the map before the cyclotomic quotient
and descend to it
\cite[Rem.~2.1.7(a), Prop.~2.2.2(b), (2.2.20)-(2.2.22)]{VV25}.
As in Appendix~\ref{sec:Morita-functors}, restriction and induction
are given by tensor products with the $({}^0\T^\rho_\dalpha,{}^0\T^\rho_\dbeta)$- and
$({}^0\T^\rho_\dbeta,{}^0\T^\rho_\dalpha)$-bimodules
\[
 B^E_{\dii,\dalpha}={}_{\phi_{\dii,\dalpha}}(f_{\dii,\dalpha}{}^0\T^\rho_\dbeta),
 \quad
 B^F_{\dii,\dalpha}=({}^0\T^\rho_\dbeta f_{\dii,\dalpha})_{\phi_{\dii,\dalpha}},
\]
where the subscript $\phi_{\dii,\dalpha}$ indicates restriction of
scalars along \eqref{crystal-embedding}.
We use the same notation before the cyclotomic quotient. Let $P_\dalpha,Q_\dalpha$
be the equivalence bimodules \eqref{Morita-geometric}. By Proposition~\ref{prop:2} the transported functors are
\begin{align}\label{crystal-transport}
\begin{split}
 \calE_\dii(M)
 &=\bigl(P_\dalpha\otimes_{{}^0\T^\rho_\dalpha} B^E_{\dii,\dalpha}
                  \otimes_{{}^0\T^\rho_\dbeta}Q_\dbeta\bigr)\otimes_{{}^0\bfT^\rho_\dbeta}M,\\
 \calF_\dii(N)
 &=\bigl(P_\dbeta\otimes_{{}^0\T^\rho_\dbeta} B^F_{\dii,\dalpha}
                  \otimes_{{}^0\T^\rho_\dalpha}Q_\dalpha\bigr)\otimes_{{}^0\bfT^\rho_\dalpha}N.
\end{split}
\end{align}

\bigskip\section{The monomial crystal}

We introduce the monomial crystal and prove Theorem~\ref{thm:Main3}.
The crystal embedding was conjectured in \cite{VV25}.

\medskip\subsection{The monomial crystal}
\label{sec:MC}

Our goal is to give a combinatorial description of the crystal ${}^0\!B(\rho)$
for any even coweight $\rho$.
To do this, we consider the set of all Laurent monomials
$$\bfz^u=\prod_{(i,k)\in I^\bullet}(\bfz_{i,k})^{u_{i,k}}
,\quad
u=(u_{i,k})\in\bbZ I^\bullet.$$
We say that the monomial $\bfz^u$ is 
even if $u_{i,k}=0$ for all  $(i,k)\notin {}^0\!I$.
Let $\calM\subset\{\bfz^u\,;\,u\in\bbZ I^\bullet\}$ be the subset of all even monomials. 
Following \eqref{Aik} we define
\begin{align}\label{aik}
\bfa_{i,k}=\bfz_{i,k}\cdot \bfz_{i,k+2d_i}\cdot\prod_{i\neq j}\prod_{n=1}^{|\bfc_{ij}|}(\bfz_{j,k+b_{ij}+2d_in})^{-1}.
\end{align}
Note that
$\bfa_{i,k}\in\calM$ if $\bfz_{i,k}\in\calM.$
Following \eqref{Z-A}, we also write
\begin{align}\label{z-a}
\bfz_{\rho,\gamma}=\bfz_\rho\bfa_\gamma^{-1}
,\quad
\bfz_\rho=\prod_{i\in I}\prod_{s=1}^{l_i}\bfz_{i,2d_i+2d_i\rho_{i,s}},\quad
\bfa_\gamma=\prod_{i\in I}\prod_{r=1}^{a_i}\bfa_{i,2d_i\gamma_{i,r}}.
\end{align}
Recall that a pair $(\dii,k)\in\dI^\bullet$ with $\dii=(i,r)$ is even if $k\equiv_{2d_i}r$.
For $\dii=(i,r)$, write $J_\dii=r+2d_i\bbZ$.
If  $(\dii,k)$ and $\bfz^u$ are both even, we may write
$$u_{\dii,k}=u_{i,k}
,\quad
\bfz_{\dii,k}=\bfz_{i,k}
,\quad 
\bfa_{\dii,k}=\bfa_{i,k}.$$
Now, we define 
\begin{align}\label{crystal0}
\begin{split}
\text{wt}(\bfz^u)&=\sum_{k,\dii}u_{\dii,k}\,\delta_\dii, \\
\varepsilon_{\dii,l}(\bfz^u)&=-\sum_{k\leqslant l}u_{\dii,k},\\
\varphi_{\dii,l}(\bfz^u)&=\sum_{k> l}u_{\dii,k},\\
\varepsilon_\dii(\bfz^u)&=\max\{\varepsilon_{\dii,l}(\bfz^u)\,;\,l\in J_\dii\},\\[2mm]
\varphi_\dii(\bfz^u)&=\max\{\varphi_{\dii,l}(\bfz^u)\,;\,l\in J_\dii\},
\end{split}
\end{align}
and
\begin{align}\label{crystal1}
\begin{split}
m_\dii&=\min\{l\in J_\dii\,;\,\varepsilon_{\dii,l}(\bfz^u)=\varepsilon_\dii(\bfz^u)\}
=\min\{l\in J_\dii\,;\,\varphi_{\dii,l}(\bfz^u)=\varphi_\dii(\bfz^u)\},\\
n_\dii&=\max\{l\in J_\dii\,;\,\varepsilon_{\dii,l}(\bfz^u)=\varepsilon_\dii(\bfz^u)\}
=\max\{l\in J_\dii\,;\,\varphi_{\dii,l}(\bfz^u)=\varphi_\dii(\bfz^u)\}.
\end{split}
\end{align}
The minimum $m_\dii$ is used only when $\varepsilon_\dii>0$,
and the maximum $n_\dii$ only when $\varphi_\dii>0$; the corresponding
extremum then exists. No value is assigned to an unused extremum.
To avoid confusions we may write 
$n_\dii(\bfz^u)=n_\dii$ and $m_\dii(\bfz^u)=m_\dii$.
Note that 
\begin{align*}
\varepsilon_\dii(\bfz^u)\,,\,\varphi_\dii(\bfz^u)\geqslant 0,\quad
\varepsilon_\dii(\bfz^u)>0\Rightarrow (\dii,m_\dii)\ \text{even},\quad
\varphi_\dii(\bfz^u)>0\Rightarrow (\dii,n_\dii)\ \text{even}
\end{align*}
We consider the operators $\tilde e_\dii, \tilde f_\dii:\calM\to\calM\sqcup\{0\}$ such that
\begin{align}\label{crystal2}
\begin{split}
\tilde e_\dii(\bfz^u)&=\begin{cases}0&\text{if}\ \varepsilon_\dii(\bfz^u)=0\\ \bfz^u\bfa_{\dii,m_\dii}&\text{else,}\end{cases}\\
\tilde f_\dii(\bfz^u)&=\begin{cases}0&\text{if}\ \varphi_\dii(\bfz^u)=0\\ \bfz^u\bfa_{\dii,n_\dii}^{-1}&\text{else.}\end{cases}
\end{split}
\end{align}

\begin{Proposition}[\cite{VV25}]\label{prop:crystal}
The tuple $(\calM, \varepsilon_\dii, \varphi_\dii, \tilde e_\dii, \tilde f_\dii)$ is a crystal of type $\dC$.
\qed
\end{Proposition}

\begin{Remark}
The map $\wt$ in \eqref{crystal0} gives a grading of the set of monomials $\calM$ by weights of type $\dC$.
The weight of the operator $\tilde e_\dii$ is the simple root $\alpha_\dii$ if
the Dirac function $\delta_\dii$ is identified with the fundamental weight $\omega_\dii$.
\end{Remark}

\medskip\subsection{The main theorem}

Let $\bfz^u$ be an even monomial. We say that
\hfill
\begin{itemize}[leftmargin=8mm,itemsep=1mm]
\item $\bfz^u$ is $\ell$-dominant if $u_{i,k}\in\bbN$ for all $i,$ $k$,
\item $\bfz^u$ is highest weight if $\bfz^u$ a product  of monomials of the form 
$\bfz_{\dii,k}$ or $\bfy_{\dii,k}=\bfz_{\dii,k}\bfz_{\dii,k+2d_i}^{-1}$.
\end{itemize}
Let $\calM_\ld$ and $\calM_\hw$ be the sets of $\ell$-dominant and highest weights monomials.

\begin{Proposition}\label{prop:hw}
\hfill
\begin{enumerate}[label=$\mathrm{(\alph*)}$,leftmargin=8mm,itemsep=1mm]
\item
$\bfz^u\in\calM_\hw$ if and only if $\bfz^u$ is an highest weight element of the monomial crystal.
\item
$\bfz_{\rho,\gamma}\in\calM_\hw$ if and only if
 $\dim L(\rho,\gamma)<\infty$.
\end{enumerate}
\end{Proposition}

\begin{proof}
Part (b) follows from \cite[thm.~6.5]{H23}.
Let us prove (a).
For all $\djj\in\dI$ and all $l\in\bbZ$, we have $\varepsilon_{\djj,l}(\bfz_{\dii,k}), \varepsilon_{\djj,l}(\bfy_{\dii,k})\leqslant 0$.
Since $\varepsilon_{\djj,l}(\bfz^u)$ is linear in the sequence $u$, we deduce that $\varepsilon_{\djj}(\bfz^u)=0$ for all
$\djj\in\dI$ and all highest weight monomial $\bfz^u$. Thus a highest weight monomial is also highest weight in the crystal sense.
Conversely, if the monomial 
$\bfz^u$ is highest weight in the crystal sense then the sum $\sum_{k\leqslant l}u_{\djj,k}$ is non-negative for all $\djj\in\dI$ and all $l\in\bbZ$.
Hence $\mathbf{z}^u$ is a highest weight vector by the following fact:
Let $u=(u_k)$ be a sequence of integers with finite support 
and let $\delta_k$ be the Dirac sequence whose entries are 0 except a 1  at the $k$th spot.
If the sum $\sum_{k \leqslant l} u_k$ is nonnegative
for all $l$, then $u$ decomposes as the sum of a sequence of nonnegative integers with finite support 
and a finite number of sequences of the form $\delta_k - \delta_{k+1}$.
\end{proof}

For $S\subseteq\calM$,  let
\[
 \mathscr F(S)=\{\tilde f_{\dii_r}\cdots\tilde f_{\dii_1}(m)\,;\,
        m\in S,\ r\geqslant0,\ \dii_a\in\dI\}\smallsetminus\{0\}.
\]
The empty word is allowed. Thus $\mathscr F$ uses only lowering
operators. Write $\mathscr F(m)=\mathscr F(\{m\})$.
Fix an even coweight $\rho$. Using the bijection
${}^0\!B(\rho)\cong\Irr(\scrO^\rho)$ in \eqref{Irr-B}, we have
a map
\begin{align}\label{chi}
\chi_\rho:{}^0\!B(\rho)\sqcup\{0\}\to\calM\sqcup\{0\},\quad
L(\rho,\gamma)\mapsto\bfz_{\rho,\gamma},\quad 0\mapsto 0.
\end{align}
Let $\calM(\bfz_\rho)$ be the image of ${}^0\!B(\rho)$.

\Needspace{14\baselineskip}
\begin{Theorem}\label{thm:Main3}
Let $\rho$ be an even coweight.
\begin{enumerate}[label=$\mathrm{(\alph*)}$,leftmargin=8mm,itemsep=1mm]
\item The map $\chi_\rho$ is a strict embedding of crystals, and
$\calM(\bfz_\rho)$ contains $\mathscr F(\bfz_\rho)$, the connected
component of $\calM$ containing $\bfz_\rho$.
\item Write
$ \bfz_\rho=\prod_{a=1}^s\bfz_{i_a,k_a}$ with
$ k_1-2d_{i_1}\geqslant\cdots\geqslant k_s-2d_{i_s}.$
Set $B_0=\{1\}$ and $B_a=\mathscr F(\bfz_{i_a,k_a}B_{a-1})$
for $1\leqslant a\leqslant s$. These sets are finite and
$\calM(\bfz_\rho)=B_s.$
In other words, for $s>0$, we have
\[
 \calM(\bfz_\rho)=\mathscr F\left(\bfz_{i_s,k_s}\,
 \mathscr F\left(\cdots\mathscr F(\bfz_{i_1,k_1})\cdots\right)\right).
\]
\end{enumerate}
\end{Theorem}

Parts (a) and (b) are proved in \S\ref{sec:proof-TA} and
\S\ref{sec:proof-TB}, respectively.

\begin{Remark}\label{rmk:B2-A3-distinct}
\hfill
\begin{enumerate}[label=$\mathrm{(\alph*)}$,leftmargin=8mm,itemsep=1mm]
\item
For an $\ell$-dominant monomial $\bfz^u=\prod_{r=1}^s\bfz_{i_r,k_r}$, define
$$\prod_{r=1}^s\calM(\bfz_{i_r,k_r})=\{\bfz^{u_1}\cdot\bfz^{u_2}\cdots\bfz^{u_s}\,;\,\bfz^{u_r}\in\mathscr F(\bfz_{i_r,k_r})\,,\,r=1,2,\dots,s\}$$
The subset $\prod_{r=1}^s\calM(\bfz_{i_r,k_r})$ of $\calM$ may not be a subcrystal in non symmetric types.
For instance, if $\bfC=B_2$ and $\dC=A_3$ we can choose $\bfz^u=\bfz_{\underline{2},0}\cdot\bfz_{\underline{2},-2}$, 
see \cite[ex.~4.4.4(d)]{VV25}. In this case, a direct computation yields
\begin{align*}
\mathscr F(\bfz_{\underline{2},0})&=\{\bfz_{\underline{2},0}\,,\,
\bfz_{\underline{1},0}\cdot\bfz_{\underline{2},-2}^{-1}\cdot\bfz_{\underline{3},-2}\,,\,
\bfz_{\underline{1},-4}^{-1}\cdot\bfz_{\underline{3},-2}\,,\,\\
&\quad\bfz_{\underline{1},0}\cdot\bfz_{\underline{2},-4}\cdot\bfz_{\underline{2},-2}^{-1}\cdot\bfz_{\underline{3},-6}^{-1}\,,\,
\bfz_{\underline{1},-4}^{-1}\cdot\bfz_{\underline{2},-4}\cdot\bfz_{\underline{3},-6}^{-1}\,,\,
\bfz_{\underline{2},-6}^{-1}\},\\
\mathscr F(\bfz_{\underline{2},-2})&=\{\bfz_{\underline{2},-2}\,,\,
\bfz_{\underline{1},-4}\cdot\bfz_{\underline{2},-4}^{-1}\cdot\bfz_{\underline{3},-2}\,,\,
\bfz_{\underline{1},-4}\cdot\bfz_{\underline{3},-6}^{-1}\,,\,\\
&\quad\bfz_{\underline{1},-8}^{-1}\cdot\bfz_{\underline{2},-6}\cdot\bfz_{\underline{2},-4}^{-1}\cdot\bfz_{\underline{3},-2}\,,\,
\bfz_{\underline{1},-8}^{-1}\cdot\bfz_{\underline{2},-6}\cdot\bfz_{\underline{3},-6}^{-1}\,,\,
\bfz_{\underline{2},-8}^{-1}\}
\end{align*}
Hence, we have
$$
\bfz_{\underline{1},0}\cdot\bfz_{\underline{3},-2}=(\bfz_{\underline{1},0}\cdot\bfz_{\underline{2},-2}^{-1}\cdot\bfz_{\underline{3},-2})\cdot 
\bfz_{\underline{2},-2}\in\calM(\bfz_{\underline{2},0})\cdot\calM(\bfz_{\underline{2},-2})
$$
However, we also have
\begin{align*}
\bfz_{\underline{1},0}\cdot\bfz_{\underline{1},-8}^{-1}&=
\tilde f_{\underline{1}}\tilde f_{\underline{2}}\tilde f_{\underline{3}}(\bfz_{\underline{1},0}\cdot\bfz_{\underline{3},-2})
\in\mathscr F(\bfz_{\underline{1},0}\cdot\bfz_{\underline{3},-2}),\\
\bfz_{\underline{1},0}\cdot\bfz_{\underline{1},-8}^{-1}&\notin\calM^1(\bfz_{\underline{2},0}\cdot\bfz_{\underline{2},-2}).
\end{align*}
Hence $\calM(\bfz_{\underline{2},0})\cdot\calM(\bfz_{\underline{2},-2})$ is not a crystal.
\item
We want to compare the modules
for the non symmetric Cartan matrix of type $B_2$ and for the symmetric unfolded Cartan matrix of type $A_3$.
Both examples yield a module for the same unfolded
Lie algebra $\mathfrak{sl}_4$.
For $B_2$, take a two dimensional framing at the short vertex $\underline{2}$ and
no framing at the long vertex. For the symmetric Cartan matrix of type
$A_3$, take a two dimensional framing at the central vertex
$\underline{2}$ and no framing at the other vertices. Choose
\[
 \rho^B_{\underline{2}}=(-1,-3),\quad
 \rho^A_{\underline{2}}=(-1,-3).
\]
All other framing tuples are empty. Since the symmetrizer at the framed
vertex is $1$ in both settings, the convention in \eqref{z-a} gives
\[
 \bfz_{\rho^B}=\bfz_{\rho^A}
 =\bfz_{\underline{2},0}\bfz_{\underline{2},-4}.
\]
We use the same notation for the framing monomials, while keeping the
two monomial crystal structures distinct.
Put
\[
 X_k=\bfz_{\underline{1},k},\quad
 Y_k=\bfz_{\underline{2},k},\quad
 Z_k=\bfz_{\underline{3},k}.
\]
By Theorem~\ref{thm:Main3}(b), in either setting the required crystal is
\[
 \calM(\bfz_{\underline{2},0}\bfz_{\underline{2},-4})=\mathscr F\bigl(Y_{-4}\mathscr F(Y_0)\bigr).
\]
The six monomials in the two fundamental components are as follows:
\[
\renewcommand{\arraystretch}{1.7}
\begin{array}{c|c|c}
 j&m_j^B\in\mathscr F_{B_2}(Y_0)&m_j^A\in\mathscr F_{A_3}(Y_0)\\ \hline
 1&Y_0&Y_0\\
 2&\dfrac{X_0Z_{-2}}{Y_{-2}}
   &\dfrac{X_{-1}Z_{-1}}{Y_{-2}}\\
 3&\dfrac{Z_{-2}}{X_{-4}}
   &\dfrac{Z_{-1}}{X_{-3}}\\
 4&\dfrac{X_0Y_{-4}}{Y_{-2}Z_{-6}}
   &\dfrac{X_{-1}}{Z_{-3}}\\
 5&\dfrac{Y_{-4}}{X_{-4}Z_{-6}}
   &\dfrac{Y_{-2}}{X_{-3}Z_{-3}}\\
 6&Y_{-6}^{-1}&Y_{-4}^{-1}
\end{array}
\]
Applying $\mathscr F$ we get 
\[
 \calM_{B_2}(\bfz_{\underline{2},0}\bfz_{\underline{2},-4})\cong B(2\omega_2)\sqcup B(\omega_1+\omega_3)
 ,\quad
 \calM_{A_3}(\bfz_{\underline{2},0}\bfz_{\underline{2},-4})\cong
 B(2\omega_2)\sqcup B(\omega_1+\omega_3)\sqcup B(0).
\]
Consequently, as modules for the same Lie algebra $\mathfrak{sl}_4$, we have
\[
\begin{aligned}
 {}^0D_{B_2}(\rho^B)
 \cong V(2\omega_2)\oplus V(\omega_1+\omega_3),\quad
 {}^0D_{A_3}(\rho^A)
 \cong V(2\omega_2)\oplus V(\omega_1+\omega_3)\oplus\mathbb C.
\end{aligned}
\]
They
are not isomorphic, even though their framing spaces have the same
unfolded dimension vector.
\end{enumerate}
\end{Remark}

\medskip\subsection{Recursive computation of the module}
\label{sec:module-recursion}
The isomorphism class of ${}^0\!D(\rho)$ can be computed without
constructing the whole crystal ${}^0\!B(\rho)$. To do this, order the framing factors as in
Theorem~\ref{thm:Main3}(b), and let $\rho^{(a)}$ contain the first
$a$ factors. Fix a reduced expression $w_0=s_{\dii_N}\cdots s_{\dii_1}$
for the longest element of the Weyl group of $\dfrakg$, with
$\dii_t\in\dI$, and put $H_0=\{1\}$.
Given $H_{a-1}$, for each element $h\in H_{a-1}$ we enumerate the tuples
$(n_1,\ldots,n_N)$ in $\bbN^N$ such that
\[
 \operatorname{wt}(h)+\operatorname{wt}(\bfz_{i_a,k_a})
 -\dC\sum_{t=1}^N n_t\delta_{\dii_t}\in\bbN\dI,
\]
where $\operatorname{wt}$ is defined in \eqref{crystal0}.
There are finitely many such tuples, since the matrix $\dC^{-1}$ has
nonnegative entries. For each tuple compute the monomial
\[
 m=\tilde f_{\dii_N}^{n_N}\cdots\tilde f_{\dii_1}^{n_1}h
\]
using \eqref{crystal2}. Let $H_a$ be the set of monomials of the form
$\bfz_{i_a,k_a}m$ with $m\ne0$ and
$\varepsilon_\dii(\bfz_{i_a,k_a}m)=0$ for every $\dii\in\dI$.
Recall that $D(\mu)$ is the irreducible $\dfrakg$-module of highest weight $\mu$. 
Then
\begin{align}\label{D-highest-recursion}
 {}^0\!D(\rho^{(a)})\cong
 \bigoplus_{h\in H_a}D(\operatorname{wt}(h)).
\end{align}

Indeed, by the reduced word description of a highest weight crystal
\cite[\S12.4]{K95}, every $m\in B_{a-1}$ for which
$\bfz_{i_a,k_a}m$ is highest occurs among the strings above,
since the corresponding weight is then dominant. Every highest element in the set
$B_a=\mathscr F(\bfz_{i_a,k_a}B_{a-1})$ belongs indeed to
$\bfz_{i_a,k_a}B_{a-1}$, since a nonempty lowering word has a
nonzero inverse. Thus $H_a$ consists exactly of the
highest elements of $B_a$, proving \eqref{D-highest-recursion} by
Theorem~\ref{thm:Main3}(a).

\begin{Example}
Consider the two examples in Remark~\ref{rmk:B2-A3-distinct}(b), with
$\bfz_\rho=Y_0Y_{-4}$.
In both cases $H_1=\{Y_0\}$. Identify the unfolded vertices with
$1,2,3$ and choose 
$$(\dii_1,\ldots,\dii_6)=(2,1,3,2,1,3).$$
At the second step put $p_\djj=\sum_{t:\dii_t=\djj}n_t$.
The dominance condition for $2\omega_2-\dC(p_1,p_2,p_3)^t$ is
\[
 p_2-2p_1\geqslant0,\quad
 2+p_1-2p_2+p_3\geqslant0,\quad p_2-2p_3\geqslant0.
\]
Thus $p_2\leqslant2$ and the only possible triples are
$(0,0,0)$, $(0,1,0)$ and $(1,2,1)$.
The corresponding nonzero string outputs are $Y_0$,
$\tilde f_2Y_0$ and $\tilde f_2\tilde f_3\tilde f_1\tilde f_2Y_0$,
respectively: the fundamental crystal of weight $\omega_2$ has
one element at each of its weights. Using \eqref{crystal2}, the products
$Y_{-4}m$ to be tested are therefore
\[
\renewcommand{\arraystretch}{1.6}
\begin{array}{c|c|c}
 \operatorname{wt}(Y_{-4}m)&B_2&A_3\\ \hline
 2\omega_2 &Y_0Y_{-4}&Y_0Y_{-4}\\
 \omega_1+\omega_3&\dfrac{Y_{-4}X_0Z_{-2}}{Y_{-2}}
                  &\dfrac{Y_{-4}X_{-1}Z_{-1}}{Y_{-2}}\\
 0&\dfrac{Y_{-4}}{Y_{-6}}&1
\end{array}
\]
All the partial sums in \eqref{crystal0} are nonnegative for the
first two rows and for $1$. For $Y_{-4}/Y_{-6}$ the partial sum at
vertex $2$ and index $-6$ is $-1$, hence $Y_4/Y_6$ is not of highest weight. Thus $H_2^B$ consists of the
first two entries in the $B_2$ column, while $H_2^A$ consists of
all three entries in the $A_3$ column. By \eqref{D-highest-recursion}, we have
\[
\begin{aligned}
 {}^0D_{B_2}(\rho^B)&\cong D(2\omega_2)\oplus D(\omega_1+\omega_3),\quad
 {}^0D_{A_3}(\rho^A)&\cong D(2\omega_2)\oplus D(\omega_1+\omega_3)\oplus D(0).
\end{aligned}
\]
\end{Example}

\medskip\subsection{Proof of Theorem \ref{thm:Main3}(a)}
\label{sec:proof-TA}

\smallskip\subsubsection{Spectral indices, centred positions and types}
\label{sec:KS-dictionary}
Fix $\rho\in{}^0\!\Lambda_\lambda$ and
$\gamma\in{}^0\!\Lambda_\alpha^+$, and let $\dalpha$ be the refinement
of $\alpha$ in \eqref{dlam-refinement}. For entries $\gamma_{i,t}$ and
$\rho_{i,s}$ set
\[
 k=2d_i\gamma_{i,t},\quad P=k+d_i,
 \quad l=2d_i\rho_{i,s},\quad L=l+d_i.
\]
The corresponding factors in \eqref{z-a} are $\bfa_{i,k}^{-1}$
and $\bfz_{i,l+2d_i}$. 
We call $k$, $l$ the uncentred positions and $P,$ $L$ the centred positions.
For $\dii=(i,r)\in\dI$ set
\begin{align}\label{KS-centres}
\begin{gathered}
 c=\theta(\dii)=(i,r_c),\quad
 1\leqslant r_c\leqslant 2d_i,\quad r_c\equiv_{2d_i}r+d_i,\quad
 p_c=2d_i,\quad S_c=r_c+p_c\bbZ.
\end{gathered}
\end{align}
Let $\underline H$ be the graph with vertex set
\begin{align}\label{DIC}\dI^{\rm cen}=\theta(\dI)\end{align} 
obtained
from the underlying graph of the unfolded quiver $\dQ$ by relabelling
its vertices via $\theta$, with Cartan
matrix $\dC$ under the same identification. We use the 
orientation induced by $Q$ when writing arrows $h:c\to d$.
Recall the integer $s_i$ defined in \eqref{SI}. Using the gradings in \eqref{dbfVW}, set
\[
 V_c(P)=\dV^{P-d_i-s_i}_{\gamma,\dii},\quad
 W_c(L)=\dW^{L-d_i-s_i}_{\rho,\dii},
 \quad c=\theta(\dii),\quad \dii=(i,r),\quad P,L\in S_c,
\]
\[
 \dV_c=\dV_{\gamma,\dii}=\bigoplus_{P\in S_c} V_c(P),\quad
 \dW_c=\dW_{\rho,\dii}=\bigoplus_{L\in S_c} W_c(L),\quad
 v_c(P)=\dim V_c(P),\quad w_c(L)=\dim W_c(L).
\]
Unless otherwise specified, position indices at $c$ in the following
formulas belong to $S_c$.
For $\eta\in{}^0\!\Lambda_\dalpha^+$ define $v_c(\eta,P)$ as $v_c(P)$
with $\eta$ in place of $\gamma$. Thus $v_c(P)=v_c(\gamma,P)$.
A $\bbZ$-flag of type $\eta$ is a family $F_c^{\leqslant P}$, $P\in S_c$, of
increasing subspaces of $\dV_c$, zero for $P\ll0$, equal to $\dV_c$
for $P\gg0$, with
\[
 \dim(F_c^{\leqslant P}/F_c^{<P})=v_c(\eta,P),\quad
 F_c^{<P}=\bigcup_{\substack{Q\in S_c\\Q<P}}F_c^{\leqslant Q}.
\]
For any real $a$, set
\[
 F_c^{\leqslant a}=\bigcup_{\substack{P\in S_c\\P\leqslant a}}F_c^{\leqslant P},
 \quad
 F_c^{<a}=\bigcup_{\substack{P\in S_c\\P<a}}F_c^{\leqslant P}.
\]
The variety of $\bbZ$-flags of type $\eta$ is $\Fl_\eta$ of \eqref{Xrhogamma}, with
its steps relabelled by $k-s_i\mapsto k+d_i$.
The standard $\bbZ$-flag is 
$$F_{\gamma,c}^{\leqslant P}=\bigoplus_{Q\leqslant P}V_c(Q).$$
For $\eta,\eta'\in{}^0\!\Lambda_\dalpha^+$ put $\eta'\leqslant\eta$ if 
\[
 \sum_{Q\leqslant P}v_c(\eta,Q)
 \leqslant\sum_{Q\leqslant P}v_c(\eta',Q)
 \quad\text{for all }c,P.
\]
Equivalently, the positions of $\eta$ are obtained from those of
$\eta'$ by replacing positions $P\in S_c$ by positions $Q\in S_c$
with $Q\geqslant P$ at the same vertex $c$.

The reindexing of the flag degrees
$k-s_i\mapsto k+d_i$ preserves the incidence
conditions of \eqref{X}.
For adjacent vertices of equal symmetrizer the two shifts agree and
spectral indices differ by an odd multiple of $d_i$.
On a double edge, oriented from short to long, the shifts are $1,2$
and spectral differences are even. Thus a strict decrease in flag
degree is equivalent to a strict decrease in centred position.
On the triple edge the shifts are both $3$ by \eqref{SI},
and spectral differences are odd. In particular, $S_c\cap S_d=\emptyset$
for all adjacent vertices $c\sim d$ of $\underline H$.
For reversed arrows,
Proposition~\ref{prop:sink} replaces the strict inequality in \eqref{X} by a
non strict one. After centring it is again strict. Hence the incidence
varieties of \eqref{Xrhogamma} are unchanged by this reindexing.

\smallskip\subsubsection{Incidence complexes and the stable cotangent locus}
\label{sec:KS-incidence}
Put $\dG=\prod_c\GL(\dV_c)$, and keep the representation space
$\dN$ of \eqref{dN}, with points $x=(A,B)$.
For a $\bbZ$-flag $F$ of $\dV$ with jumps at $c$ in the set $S_c$ of \eqref{KS-centres}, set
\begin{align}\label{DNF}
 \dN_F=\{(A,B)\,;\,A_c(\dW_c^{\leqslant L})\subseteq F_c^{\leqslant L}\,,\,
 B_h(F_c^{\leqslant P})\subseteq F_d^{<P}\,,\,\forall h:c\to d\},
 \quad \dW_c^{\leqslant L}=\bigoplus_{R\leqslant L}W_c(R).
\end{align}
Define the {incidence variety}, its projective projection, and
its {incidence complex} by
\begin{align}\label{XXK}
 \scrX_\eta=\{(F,x)\,;\,F\in\Fl_\eta,\ x\in\dN_F\},\quad
 \pi_\eta:\scrX_\eta\to\dN,\quad\pi_\eta(F,x)=x,\quad
 \mathscr K_\eta=(\pi_\eta)_*\bbC_{\scrX_\eta}[2d_\eta]
\end{align}
where $d_\eta=\dim_\bbC\scrX_\eta$.
Here $\scrX_\eta=\scrX_\eta^\rho$ of \eqref{Xrhogamma} in centred positions.
It is a vector bundle over $\Fl_\eta$.
The symbol $\mathscr K_\eta$ corresponds to $\mathscr L_\eta$ in \cite{VV26b}. 
The decomposition theorem writes $\mathscr K_\eta$
as a finite direct sum of shifts of simple perverse sheaves.
After forgetting the grading, the algebra of equivariant derived
endomorphisms of this family is identified with the integral quiver Hecke
algebra ${}^0\bfR^\rho$ in \S\ref{sec:LCB1}, with composition corresponding
to convolution and the identity of $\mathscr K_\eta$ to $e_{\rho,\eta}$.
More precisely, for $\eta,\eta'\in{}^0\!\Lambda_\dalpha^+$ we have
\begin{align}\label{ERRE}
 e_{\rho,\eta}\,{}^0\bfR^\rho\,e_{\rho,\eta'}
 \cong \bigoplus_{k\in\bbZ}
 \Hom_{D^b_{\dG}(\dN)}(\mathscr K_{\eta'},\mathscr K_\eta[k]).
\end{align}
See \cite{VV11} and
\cite[\S\S2.1-2.2, 4.3]{VV25}.

Write a cotangent point as 
$$\xi=(x,y)\in T^*\dN
,\quad
x=(A,B)
,\quad
y=(A^*,B^*)$$ under the trace pairing.
The moment map is 
$\mu(x,y)(z)=\langle z\cdot x,y\rangle$ for
$z\in\operatorname{Lie}\dG$.
The annihilator 
\begin{align}\label{DNFP}\dN_F^\perp\subset\dN^*\end{align}
 consists of the maps
\[
 B_h^*(F_d^{\leqslant Q})\subseteq F_c^{\leqslant Q}
 ,\quad
 A_c^*(F_c^{\leqslant P})\subseteq\dW_c^{<P}
 ,\quad h:c\to d.
\]
Define
\begin{align}\label{KS-cotangent-def}
 \calC_\eta
 =\{(F,x,y):F\in\Fl_\eta,\ x\in\dN_F,
                 \ y\in\dN_F^\perp,\ \mu(x,y)=0\},\quad
 p_\eta(F,x,y)=(x,y),\quad Z_\eta=p_\eta(\calC_\eta).
\end{align}
The subvariety $Z_\eta\subset T^*\dN$ is called the {cotangent incidence image}. The map $p_\eta$ is proper.
The variety $\calC_\eta$  is
denoted $\Lambda_\eta$ in \cite{VV26b}.
The singular support $\operatorname{SS}(\mathcal F)$ is the closed
conic cotangent support of a constructible complex. The proper
microlocal pushforward gives
$\operatorname{SS}(\mathscr K_\eta)\subseteq Z_\eta$, see 
\cite[Lem.~3.2(b)]{VV26b}.

For $\xi=(A,B,A^*,B^*)$, let $F_\xi$ be the smallest increasing
family with jumps at $c$ in $S_c$ satisfying
\[
 A_c(\dW_c^{\leqslant L})\subseteq F_{\xi,c}^{\leqslant L},\quad
 B_h(F_{\xi,c}^{\leqslant P})\subseteq F_{\xi,d}^{<P},\quad
 B_h^*(F_{\xi,d}^{\leqslant Q})\subseteq F_{\xi,c}^{\leqslant Q}.
\]
Equivalently, using the notation of \S\ref{sec:geometric-crystal},
\[
 F_{\xi,c}^{\leqslant P}=
 \sum_{\substack{d,L,\ q:d\to c\\ P_q(L)\leqslant P}}
 B_q A_{d,L}(W_d(L)),
\]
where $q$ runs over paths in the doubled quiver. See \cite[\S3.2]{VV26b}.
For $(F,\xi)\in\calC_\eta$ we have $F_\xi\subseteq F$.
Set
\begin{align}\label{KS-stable-def}
 Z_\eta^{\rm st}=\{\xi\,;\,\exists(F,\xi)\in\calC_\eta
                           \text{ with }F_\xi=F\}\subset T^*\dN.
\end{align}
When nonempty, the variety $Z_\eta^{\rm st}$ is smooth irreducible Lagrangian of
dimension $\dim\dN$. Moreover
\begin{align}\label{ZEN}Z_\eta^{\rm st}\cap Z_\nu\ne\emptyset\Rightarrow\nu\leqslant\eta\end{align}
and $Z_\eta^{\rm st}$ is disjoint from $Z_\nu$ for every cyclotomic type $\nu$
\cite[Lems.~3.4, 3.7, 3.9]{VV26b}.
Here {cyclotomic type} means one of the dimension sequences/type
whose idempotent generates the cyclotomic ideal. The comparison
with the centred convention is via the preceding reindexing.
Indeed, in the original flag degrees both directions of an arrow
weakly decrease the degree, so a stable type $\eta$ satisfies
$\max(\dv_\eta)\leqslant\max(\dw_\rho)$. If $\nu\leqslant\eta$,
then $\max(\dv_\nu)\leqslant\max(\dv_\eta)$.

\smallskip\subsubsection{The Lusztig category for the extended graph}
\label{sec:KS-removals}
For each pair $(c,L)$ such that $w_c(L)\ne0$, we adjoin to $\underline H$ a new vertex $r_{c,L}$ and
one edge joining it to the vertex $c$ in $\underline H$, oriented $r_{c,L}\to c$.
This vertex is a {leaf}, meaning that it has exactly one
neighbour. Denote the resulting finite loopless graph by
$\widehat{\underline H}$, with vertex set
\begin{align}\label{HI}\widehat{\underline I}=\dI^{\rm cen}\sqcup\{r_{c,L}:w_c(L)\ne0\}.\end{align}
The corresponding vertex graded space is
\[
 E=\dV\oplus\bigoplus_{c,L}W_c(L),\quad
 E_c=\dV_c,\quad E_{r_{c,L}}=W_c(L).
\]
The oriented representation space of $\widehat{\underline H}$ on $E$ is $\dN$.
Its double has both directions for every edge, with maps
$A_{c,L},$ $A_{c,L}^*$ on the framing edge. The preprojective algebra
$\Pi(\widehat{\underline H})$ is the path algebra of this double modulo
the relation $\sum_{h:t(h)=\hat{\underline{\imath}}}\epsilon(h)h\bar h=0$ at each
$\hat{\underline{\imath}}\in\widehat{\underline I}$, where
$\bar h$ is the reverse arrow and
$\epsilon(\bar h)=-\epsilon(h)$.

A point $(F,\xi)\in\calC_\eta$ determines a representation of $\Pi(\widehat{\underline H})$ on the graded space $E$.
The preprojective relations at the vertices $c$ follow from $\mu=0$.
The preprojective relation at $r_{c,L}$ is $A_{c,L}^*A_{c,L}=0$.
It follows from the incidence and annihilator conditions, since
$A_{c,L}(W_c(L))\subseteq F_c^{\leqslant L}$ and
$A_c^*(F_c^{\leqslant L})\subseteq\dW_c^{<L}$,
whose projection to $W_c(L)$ is zero.
Put 
\begin{align}\label{HG}\widehat G=\dG\times\prod_{c,L}\GL(W_c(L)).\end{align}
The incidence complexes \eqref{XXK} are $\widehat G$-equivariant
complexes on the oriented representation space $\dN$ of
$\widehat{\underline H}$.
They are the Lusztig flag complexes for $\widehat{\underline H}$,
as follows from the flag description below. Their simple perverse
summands belong to the category realizing the canonical basis
\cite[\S\S2-6]{Lus91}.
Let $B_{\widehat{\underline H}}(\infty)$ be the crystal of the
negative half of the quantum group associated with the generalized Cartan matrix
$C^{\widehat{\underline H}}$.
It parametrizes both the Lusztig simple perverse sheaves on the representation
varieties of $\widehat{\underline H}$ and the irreducible components
$\mathfrak Z_b$ of the nilpotent $\Pi(\widehat{\underline H})$-representation
varieties \cite[Thms.~5.3.2, 6.1.1]{KS97}.

Choose a finite interval 
\begin{align}\label{JR}J\subset\bbR\end{align} containing every $P$ with $v_c(P)\ne0$
and every $L$ with $w_c(L)\ne0$, for all $c$. Enlarge $J$ at its upper
end so that
$K\in J$ whenever $U_c(K)\ne0$
in \eqref{KS-exponents}.
List every pair $(c,P)$ with $P\in J\cap(r_c+p_c\bbZ)$,
including those with $v_c(P)=0$, and every leaf $r_{c,L}$,
in decreasing order of heights $P$ and $L+\tfrac12$. Forgetting the positions, the corresponding sequence of the vertices  yields a tuple 
of elements in the set $\widehat{\underline I}^{N}$ from \eqref{HI}
\begin{align}\label{III}\hat{\text{\normalfont\bfseries\i}}=(\hat{\underline{\imath}}_1,\ldots,\hat{\underline{\imath}}_N)\in\widehat{\underline I}^{N}.\end{align}
Equal height occurrences are nonadjacent, so their order can be chosen arbitrary.
For a type $\eta$ such that $v_c(\eta,P)=0$ for all $c$
and $P\notin J$, and for a $\bbZ$-flag $F\in\Fl_\eta$, set $E^0=E$.
At the $p$-th term of the list of pairs $(c,P)$ above defining \eqref{III},
define $E^p$ from $E^{p-1}$ by replacing its component
$F_c^{\leqslant P}$ by $F_c^{<P}$ at $(c,P)$, or its
component $W_c(L)$ by $0$ at $r_{c,L}$, leaving all
other components unchanged.
Since all nonzero quotients of $F$ and all framing
vertices occur in the list, we obtain a descending flag
\begin{align}\label{EF}
 E^\bullet(F)=(E=E^0\supseteq E^1\supseteq
 \cdots\supseteq E^N=0).
\end{align}
The quotient $E^{p-1}/E^p$ is zero away from $\hat{\underline{\imath}}_p$ and
has dimension $v_c(\eta,P)$ at $(c,P)$ and $w_c(L)$
at $r_{c,L}$.
The map
\begin{align}\label{KS-Lusztig-incidence}
 (F,x)\longmapsto(E^\bullet(F),x)
\end{align}
identifies the incidence variety $\scrX_\eta$ in \eqref{XXK}
with the Lusztig incidence variety of $\widehat{\underline H}$. 
Indeed, checking preservation of $E^\bullet(F)$ immediately before
each removal at the source of an
arrow suffices, since the source space is constant between such
removals and the target spaces decrease. For $h:c\to d$, immediately
before the step $(c,P)$ the source and target spaces are
$F_c^{\leqslant P}$ and $F_d^{<P}$, respectively, since adjacent
vertices $c,d$ satisfy $S_c\cap S_d=\emptyset$. For the arrow
$r_{c,L}\to c$, immediately before removal of the leaf they are
$W_c(L)$ and $F_c^{\leqslant L}$. Thus preservation of $E^\bullet(F)$
is exactly the condition $x\in\dN_F$. The steps at the leaves
are uniquely determined, so the map is a $\widehat G$-equivariant isomorphism
commuting with the projections to $\dN$.

A point $(F,\xi)$ of $\calC_\eta$, viewed as a representation of
$\Pi(\widehat{\underline H})$ as above, preserves the descending flag
$E^\bullet(F)$ for the doubled quiver
and is therefore a nilpotent representation of $\Pi(\widehat{\underline H})$.

For a representation $\xi$ on $E$ and $\hat{\underline{\imath}}\in\widehat{\underline I}$,
define the subrepresentation $K_{\hat{\underline{\imath}}}(\xi)$ by
\begin{align}\label{KS-top-kernel}
 K_{\hat{\underline{\imath}}}(\xi)_{\hat{\underline{\jmath}}}=E_{\hat{\underline{\jmath}}},\quad
 K_{\hat{\underline{\imath}}}(\xi)_{\hat{\underline{\imath}}}=\sum_{h:t(h)=\hat{\underline{\imath}}}\operatorname{Im}\xi_h,\quad
  \forall\, \hat{\underline{\jmath}}\in\widehat{\underline I}\setminus\{\hat{\underline{\imath}}\}.
\end{align}
Then $E/K_{\hat{\underline{\imath}}}(\xi)$ is its largest quotient supported at $\hat{\underline{\imath}}$.
In the following, a \emph{maximal removal} means a removal of this whole quotient.
The criterion of \cite[Lem.~3.9]{VV26b} is
\begin{align}\label{KS-maximal}
 F_\xi=F\quad\Longleftrightarrow\quad
 K_{\hat{\underline{\imath}}_p}(\xi|_{E^{p-1}(F)})=E^{p}(F)
 \quad\forall\,1\leqslant p\leqslant N.
\end{align}
It is first proved for $F_\gamma$ and applies to arbitrary
$F\in\Fl_\gamma$ by $\dG$-equivariance.
For a component label $b$, the integer $\varepsilon_{\hat{\underline{\imath}}}(b)$ is the generic
dimension of this quotient. The maximal removal realizes geometrically the crystal element
$\tilde e_{\hat{\underline{\imath}}}^{\varepsilon_{\hat{\underline{\imath}}}(b)}b$, and the label of the zero representation
is $u_\infty$, see \cite[\S5.2]{KS97}.

\smallskip\subsubsection{The irreducible component of a simple}\label{sec:KS-component-step}
We need some more notation. Let
$$\{\mathfrak Z_b\,;\,b\in B_{\widehat{\underline H}}(\infty)\}$$ 
be the set of  irreducible components of the variety of
nilpotent representations of $\Pi(\widehat{\underline H})$.
For $L(\rho,\gamma)\in{}^0\!B(\rho)$, let $\mathcal P_\gamma$ be the simple
perverse summand (up to shift) of the complex $\mathscr K_\gamma$ in \eqref{XXK} corresponding to the simple representation
$\scrL(\rho,\gamma)$ of ${}^0\bfR^\rho$.
Let $b_\gamma\in B_{\widehat{\underline H}}(\infty)$ be the label of the complex $\mathcal P_\gamma$, viewed
as a Lusztig sheaf for $\widehat{\underline H}$ under the identification \eqref{KS-Lusztig-incidence}.
For $b\in B_{\widehat{\underline H}}(\infty)$, we call \emph{string parameter}
of $b$ along $\hat{\text{\normalfont\bfseries\i}}$ in \eqref{III} the tuple of the integers
$\bfa=(a_1,\ldots,a_N)$ defined recursively by
\[
 b_0=b,\quad a_p=\varepsilon_{\hat{\underline{\imath}}_p}(b_{p-1}),\quad
 b_p=\tilde e_{\hat{\underline{\imath}}_p}^{\,a_p}b_{p-1}
,\quad\forall\,1\leqslant p\leqslant N
\]
The goal of the following lemma is to identify the irreducible component
attached to $\mathcal P_\gamma$ by Kashiwara-Saito with the
closure of the stable cotangent incidence locus.
Together with \eqref{KS-maximal}, this identification allows us
to compute the string parameters of $b_\gamma$ from the
successive quotient dimensions of $E^\bullet(F)$.

\begin{Lemma}\label{lem:KS-component}
Let $L(\rho,\gamma)\in{}^0\!B(\rho)$.
Then, we have
\[
 \mathfrak Z_{b_\gamma}=\overline{Z_\gamma^{\rm st}}.
\]
In particular,  the
string parameters of $b_\gamma$ along $\hat{\text{\normalfont\bfseries\i}}$
are the dimensions of the removed spaces in \eqref{KS-maximal}.
Further, we have $b_N=u_\infty$.
\end{Lemma}

\begin{proof}
We spell out the component identification implicit in the proof of
\cite[Prop.~7.12(a)]{VV26b}. Work with
$\scrL(\rho,\gamma)$ under \eqref{Theta*}. Decompose
$\mathscr K_\gamma=\bigoplus_j\mathcal P_j[s_j]$ into shifts of
$\widehat G$-equivariant Lusztig simple perverse sheaves and restrict
equivariance to $\dG$. The corresponding projectors $p_j$ are
orthogonal idempotents in the corner algebra
$e_{\rho,\gamma}\,{}^0\bfR_\mu^\rho\,e_{\rho,\gamma}$
with sum $e_{\rho,\gamma}$, see \eqref{ERRE}. By \eqref{scrL-weights}, we have
\[
 \bigoplus_j p_j\scrL(\rho,\gamma)
 =e_{\rho,\gamma}\scrL(\rho,\gamma)\cong\bbC.
\]
Let $\mathcal P_\gamma[s]$ be the unique summand in this
decomposition whose projector $p$ satisfies
\begin{align}\label{PP}
 p\scrL(\rho,\gamma)=e_{\rho,\gamma}\scrL(\rho,\gamma).
\end{align}
This condition selects the projective summand of ${}^0\bfR_\mu^\rho\,e_{\rho,\gamma}$
corresponding to the simple module \(\scrL(\rho,\gamma)\).
Indeed, the decomposition of \(\mathscr K_\gamma\) gives a decomposition of the projective \({}^0\bfR_\mu^\rho\)-module
\[
{}^0\bfR_\mu^\rho e_{\rho,\gamma}=\bigoplus_j {}^0\bfR_\mu^\rho p_j.
\]
Hence, we have
\[
\Hom_{{}^0\bfR_\mu^\rho}({}^0\bfR_\mu^\rho e_{\rho,\gamma},\scrL(\rho,\gamma))
\cong\mathbb C
,\quad
\Hom_{{}^0\bfR_\mu^\rho}({}^0\bfR_\mu^\rho p_j,\scrL(\rho,\gamma))
\cong p_j\scrL(\rho,\gamma).
\]
Thus \({}^0\bfR_\mu^\rho p\) is the unique summand which surjects onto \(\scrL(\rho,\gamma)\).
The corresponding Lusztig sheaf \(\mathcal P_\gamma\) is therefore the sheaf labelling the simple module \(\scrL(\rho,\gamma)\) in the 
geometric realization of the quiver Hecke algebra.
By \cite[Thm.~6.2.2]{KS97} we have
\begin{align}\label{KS-SS}
 \mathfrak Z_{b_\gamma}
 \subseteq\operatorname{SS}(\mathcal P_\gamma)
 \subseteq\operatorname{SS}(\mathscr K_\gamma)
 \subseteq Z_\gamma.
\end{align}
Choose a generic point $\xi\in\mathfrak Z_{b_\gamma}$
for the successive maximal removals
\cite[Lem.~5.2.3, Prop.~5.2.4, Thm.~5.3.2]{KS97}.
By \eqref{KS-SS}, there is $F\in\Fl_\gamma$ with
$(F,\xi)\in\calC_\gamma$. Let $E^\bullet=E^\bullet(F)$ be its descending flag as in \eqref{EF}. 
We define the descending flag $U^\bullet$ by setting
\begin{align}\label{UU}
 U^{0}=E,\quad
 U^{p}=K_{\hat{\underline{\imath}}_p}\bigl(\xi|_{U^{p-1}}\bigr).
\end{align}
An induction gives $U^{p}\subseteq E^{p}$: all incoming images
from $E^{p-1}$ lie in $E^{p}_{\hat{\underline{\imath}}_p}$, since the quotient is
supported at $\hat{\underline{\imath}}_p$. Thus $U^{N}=0$. 
The dimensions of the quotients $U^{p-1}/U^p$ at the steps $(c,P)$
define a coweight $\eta\in{}^0\!\Lambda_\dalpha^+$: their sum at each vertex $c$ is
$\dim\dV_c$, since $U^{0}=E$ and $U^{N}=0$.
At the leaf $r_{c,L}$ the quotient has dimension $w_c(L)$,
since this vertex occurs only once and $U^N=0$.
Immediately before the step $(c,P)$, the inclusion $U^{p-1}\subseteq E^{p-1}$ gives
\[
 \sum_{Q\leqslant P}v_c(\eta,Q)\leqslant
 \sum_{Q\leqslant P}v_c(\gamma,Q).
\]
Since the total dimensions at $c$ agree, the positions of $\eta$, listed
in increasing order with multiplicities, are termwise at least those of $\gamma$.
By \eqref{KS-centres}, the differences are nonnegative multiples of $2d_i$
for $c=(i,r_c)$.
As $P=2d_i\gamma_{i,t}+d_i$, we get
$\|\eta_i\|-\|\gamma_i\|\in\bbN$ for all $i$, with at least one
strictly positive difference if $\eta\ne\gamma$. Thus \eqref{lambda-gamma} gives
\begin{align}\label{LELG}
 \eta\ne\gamma\ \Longrightarrow\ 
 \blambda_\eta-\blambda_\gamma\in\bcfQ_+\setminus\{0\}.
\end{align}

Put $a_p=\dim(U^{p-1}/U^p)$ and $b_0=b_\gamma$.
By \cite[\S5.2]{KS97}, we have
$a_p=\varepsilon_{\hat{\underline{\imath}}_p}(b_{p-1})$ and
$b_p=\tilde e_{\hat{\underline{\imath}}_p}^{a_p}b_{p-1}$.
Since $U^N=0$, we have $b_N=u_\infty$.
Let $\mathcal P_p$ be the Lusztig sheaf labelled by $b_p\in B_{\widehat{\underline H}}(\infty)$
and $\mathbf 1_{\hat{\underline{\imath}},a}$ the constant sheaf on the
representation space of dimension $a\delta_{\hat{\underline{\imath}}}$, where $\delta_{\hat{\underline{\imath}}}$
is the delta function at $\hat{\underline{\imath}}$.
Write $\star$ for the induction product with the first factor
corresponding to the quotient.
By \cite[Lem.~6.4(b) and \S5]{Lus91}, the sheaf
$\mathcal P_{p-1}$ is a summand of
$\mathbf 1_{\hat{\underline{\imath}}_p,a_p}\star\mathcal P_p$, up to shift.
Since $b_0=b_\gamma$, the sheaf $\mathcal P_\gamma$ is a summand
of the induction product
\begin{align}\label{11K}
 \mathbf 1_{\hat{\underline{\imath}}_1,a_1}\star\cdots\star\mathbf 1_{\hat{\underline{\imath}}_N,a_N}
 \cong\mathscr K_\eta,
\end{align}
up to shift. The isomorphism \eqref{11K} follows from
\eqref{KS-Lusztig-incidence} and the definition
of Lusztig induction.
 Both complexes are on the same oriented representation
space $\dN$. Restricting equivariance from $\widehat G$ to $\dG$
gives the required summand in the category realizing the integral
quiver Hecke algebra ${}^0\bfR^\rho$.
The preceding argument shows that \(\mathcal P_\gamma\) occurs, up to shift, 
as a direct summand of both \(\mathscr K_\gamma\) and \(\mathscr K_\eta\).
Hence, we have maps
\[
i_\gamma:\mathcal P_\gamma[s]\longrightarrow\mathscr K_\gamma,
\quad
p_\gamma:\mathscr K_\gamma\longrightarrow\mathcal P_\gamma[s],
\]
such that
$p_\gamma i_\gamma=1$ and $i_\gamma p_\gamma=p,$
where $p$ is the projector in \eqref{PP}.
Similarly,  we have maps
\[
i_\eta:\mathcal P_\gamma[t]\longrightarrow\mathscr K_\eta,
\quad
p_\eta:\mathscr K_\eta\longrightarrow\mathcal P_\gamma[t],
\]
such that \(p_\eta i_\eta=1\).
To account precisely for the shifts, we write
\[
 a=i_\eta[s-t]\circ p_\gamma\in
 e_{\rho,\eta}\,{}^0\bfR_\mu^\rho e_{\rho,\gamma},\quad
 b=i_\gamma[t-s]\circ p_\eta\in
 e_{\rho,\gamma}\,{}^0\bfR_\mu^\rho e_{\rho,\eta}.
\]
Since $p_\eta i_\eta=1$, we have $ba=i_\gamma p_\gamma=p$.
Thus $p\scrL(\rho,\gamma)\ne0$ implies
\begin{align}\label{ALRG}
 0\ne a\scrL(\rho,\gamma)
 \subseteq e_{\rho,\eta}\scrL(\rho,\gamma).
\end{align}
By \eqref{scrL-weights}, \eqref{LELG} and \eqref{ALRG}, we have $\eta=\gamma$.
Thus the successive quotients of $U^\bullet$ and $E^\bullet$
have the same dimensions. Since $U^p\subseteq E^p$, we get
$U^p=E^p$ for all $p$. By \eqref{KS-maximal} and \eqref{UU} we conclude that $F=F_\xi$, hence
$\xi\in Z_\gamma^{\rm st}$ by \eqref{KS-stable-def}, since $(F,\xi)\in\calC_\gamma$. 
Hence $Z_\gamma^{\rm st}$ contains an open subset of $\mathfrak Z_{b_\gamma}$.
Since $\mathfrak Z_{b_\gamma}$ and 
$\overline{Z_\gamma^{\rm st}}$ are irreducible Lagrangian
varieties of dimension $\dim\dN$, by
\cite[Lemmas~3.7, 3.9]{VV26b}, and therefore are equal.
The assertion about string parameters follows from
\eqref{KS-top-kernel}-\eqref{KS-maximal}.
\end{proof}

\smallskip\subsubsection{Comparison of the Kashiwara-Saito and monomial crystals}\label{sec:KS-signature}
Let $L(\rho,\gamma)\in{}^0\!B(\rho)$ and let $b_\gamma\in B_{\widehat{\underline H}}(\infty)$ be the label
of Lemma~\ref{lem:KS-component}.
By that lemma, we have $Z_\gamma^{\rm st}\ne\emptyset$ and the string
parameters $\mathbf a=(a_1,\ldots,a_N)$ of $b_\gamma$ along $\hat{\text{\normalfont\bfseries\i}}$
in \eqref{III} are given by
\begin{align}\label{SP1}
 a_p=\begin{cases}
 v_c(P)&\text{at the step }(c,P),\\
 w_c(L)&\text{at the leaf }r_{c,L}.
 \end{cases}
\end{align}
By \eqref{z-a}, the monomial associated with these string parameters is
\begin{align}\label{SP2}
 \bfz_{\rho,\gamma}=\bfz_\rho
 \prod_{\dii=(i,r)\in\dI}\prod_{P\in r_c+p_c\bbZ}
 \bfa_{\dii,P-d_i}^{-v_c(P)},\quad c=\theta(\dii).
\end{align}
Let $*$ be the Kashiwara involution on
$B_{\widehat{\underline H}}(\infty)$ induced by the
anti-automorphism of the negative half fixing the
Chevalley generators \cite[\S3.2]{KS97}.
For $\hat{\underline{\imath}}\in\widehat{\underline I}$, set
\begin{align}\label{EEFF}
 \tilde e_{\hat{\underline{\imath}}}^*=*\tilde e_{\hat{\underline{\imath}}}*,\quad
 \tilde f_{\hat{\underline{\imath}}}^*=*\tilde f_{\hat{\underline{\imath}}}*.
\end{align}

For $\hat{\underline{\imath}}\in\widehat{\underline I}$, we consider the elementary crystal
$$B_{\hat{\underline{\imath}}}=\{b_{\hat{\underline{\imath}}}(t):t\in\bbZ\}$$ of \cite[Ex.~3.1.1]{KS97} which is given by
\[
 \operatorname{wt}(b_{\hat{\underline{\imath}}}(t))=t\alpha_{\hat{\underline{\imath}}},\quad
 \varepsilon_{\hat{\underline{\imath}}}(b_{\hat{\underline{\imath}}}(t))=-t,\quad \varphi_{\hat{\underline{\imath}}}(b_{\hat{\underline{\imath}}}(t))=t,
\quad\tilde e_{\hat{\underline{\imath}}} b_{\hat{\underline{\imath}}}(t)=b_{\hat{\underline{\imath}}}(t+1),\quad
 \tilde f_{\hat{\underline{\imath}}} b_{\hat{\underline{\imath}}}(t)=b_{\hat{\underline{\imath}}}(t-1).
\]
For $\hat{\underline{\jmath}}\ne\hat{\underline{\imath}}$, we have 
$$\varepsilon_{\hat{\underline{\jmath}}}(b_{\hat{\underline{\imath}}}(t))=\varphi_{\hat{\underline{\jmath}}}(b_{\hat{\underline{\imath}}}(t))=-\infty
,\quad
\tilde e_{\hat{\underline{\jmath}}} b_{\hat{\underline{\imath}}}(t)=\tilde f_{\hat{\underline{\jmath}}} b_{\hat{\underline{\imath}}}(t)=0.$$
Here $\alpha_{\hat{\underline{\imath}}}$ is the simple root at $\hat{\underline{\imath}}$ of $\widehat{\underline H}$.
Iterating the strict embeddings of \cite[Thm.~3.2.2]{KS97} gives
\begin{align}\label{KS-string}
\begin{split}
 \Psi_{\hat{\text{\normalfont\bfseries\i}}}:B_{\widehat{\underline H}}(\infty)
 \hookrightarrow B_{\widehat{\underline H}}(\infty)
 \otimes B_{\hat{\underline{\imath}}_N}\otimes\cdots\otimes B_{\hat{\underline{\imath}}_1},\quad
 \Psi_{\hat{\text{\normalfont\bfseries\i}}}(b_\gamma^*)=u_\infty\otimes b_{\hat{\underline{\imath}}_N}(-a_N)\otimes\cdots\otimes b_{\hat{\underline{\imath}}_1}(-a_1).
\end{split}
\end{align}
By the tensor product rule \cite[\S3.1]{KS97}, we have
\[
 \varepsilon_c(x\otimes y)=\max\bigl(\varepsilon_c(x),
 \varepsilon_c(y)-\langle h_c,\operatorname{wt}(x)\rangle\bigr),
\]
where $h_c$ is the simple coroot at $c$.
Iterating the tensor product rule expresses $\varepsilon_c$
of the tensor in \eqref{KS-string} as a maximum, with one term
for each tensor factor. For $\hat{\underline{\imath}}_p=c$ a vertex of $\underline H$,
the term associated with $b_{\hat{\underline{\imath}}_p}(-a_p)$ is
\begin{align}\label{KS-score}
 \sigma_p
 =\varepsilon_c(b_c(-a_p))-
 \sum_{q>p}\langle h_c,\operatorname{wt}(b_{\hat{\underline{\imath}}_q}(-a_q))\rangle
 =a_p+\sum_{q>p}C^{\widehat{\underline H}}_{c,\hat{\underline{\imath}}_q}a_q.
\end{align}
The factors with $\hat{\underline{\imath}}_p\ne c$ contribute $-\infty$ and $u_\infty$
contributes zero. Since the embedding \eqref{KS-string} is strict, we have
\[
 \varepsilon_c(b_\gamma^*)=\max(0,\max_{\hat{\underline{\imath}}_p=c}\sigma_p),
\]
where $\varepsilon_c$ is the crystal function on
$B_{\widehat{\underline H}}(\infty)$, i.e., we have
$$\varepsilon_c(b_\gamma^*)=\max\{k\geqslant0:\tilde e_c^k b_\gamma^*\ne0\}.$$
If $\varepsilon_c(b_\gamma^*)>0$, the tensor product rule for $\tilde e_c$
selects the leftmost factor attaining the maximum, i.e., the largest
index $p$, hence the smallest centred position $P$.
It replaces $a_p$ by $a_p-1$. Strictness of \eqref{KS-string}
ensures $a_p>0$, since all elementary coordinates in its image
are nonpositive.

Let $(c,P)$ be the $p$-th term of the ordered list defining \eqref{III},
with $P\in J\cap S_c$, and put $\sigma_c(P)=\sigma_p$.
If the $q$-th term is $(d,Q)$, then $\hat{\underline{\imath}}_q=d$ and $a_q=v_d(Q)$.
If it is the leaf $r_{d,L}$, then $\hat{\underline{\imath}}_q=r_{d,L}$ and $a_q=w_d(L)$.
Since the list is ordered by decreasing heights and vertices at equal
heights are nonadjacent, the terms with $q>p$ and nonzero Cartan
coefficient in \eqref{KS-score} correspond to pairs $(d,Q)$ with
$d=c$ or $d\sim c$ and $Q<P$, and to leaves $r_{c,L}$ with $L<P$.
Hence we obtain the following formula, which extends $\sigma_c(P)$ to
all $P\in S_c$:
\begin{align}\label{KS-geometric-score}
 \sigma_c(P)=v_c(P)+2\sum_{\substack{Q\in S_c\\Q<P}}v_c(Q)
 -\sum_{d\sim c}\sum_{\substack{Q\in S_d\\Q<P}}v_d(Q)
 -\sum_{\substack{L\in S_c\\L<P}}w_c(L).
\end{align}
Write $\bfz_{\rho,\gamma}=\bfz^u$. For $c=\theta(\dii)$ with
$\dii=(i,r)$ and $K\in S_c$, set
\[
 U_c(K)=u_{\dii,K-d_i}=u_{i,K-d_i}.
\]
Thus $K-d_i$ is the spectral index in $J_\dii$ of \eqref{crystal0}.
For $P\in S_c$, the monomial formula \eqref{aik}-\eqref{z-a} gives
\begin{align}\label{KS-exponents}
 U_c(P+p_c)=w_c(P)-v_c(P)-v_c(P+p_c)
       +\sum_{d\sim c}\sum_{\substack{Q\in S_d\\P<Q<P+p_c}}v_d(Q).
\end{align}
Indeed, the framing at $P$ contributes $w_c(P)$, while the two
factors at the same vertex in each $\bfa_{i,k}^{-1}$ give the two
negative terms. For the last term, an entry $\gamma_{j,t}$ of
centred position $Q$ contributes $+1$ at the positions
\[
 K=Q+b_{ji}+2d_jn+d_i-d_j,
 \quad 1\leqslant n\leqslant |\bfc_{ji}|,
\]
for each $i$ with $\bfc_{ji}<0$.
By the unfolding rule of \S\ref{sec:NSCD} and \eqref{KS-centres},
if $\bfc_{ji}<0$ and 
$$Q\in S_d=r_d+2d_j\bbZ
,\quad
K\in S_c=r_c+2d_i\bbZ,$$
 where $d=(j,r_d)$ and $c=(i,r_c)$, then
\[
 c\sim d\iff K-Q\equiv b_{ji}+d_i-d_j\pmod{2d_{ij}}.
\]
Put $D=\max(d_i,d_j)$. In finite type,
the possible values of $K-Q$ are $D$ if
$d_j=d_i$, $1$ if $d_j>d_i$, and $1,3,\ldots,2D-1$
if $d_j<d_i$. For each vertex $c$ of type $i$ adjacent to $d$,
these give exactly one $K\in S_c$ with $0<K-Q<p_c$, namely
\[
 K=r_c+p_c\left(\left\lfloor\frac{Q-r_c}{p_c}\right\rfloor+1\right).
\]
For $P\in S_c$ and $Q\in S_d$ with $d\sim c$, this index equals $P+p_c$
if and only if $P<Q<P+p_c$, since $S_c\cap S_d=\emptyset$.
This proves \eqref{KS-exponents}.

Summing \eqref{KS-exponents} for the terms $U_c(K)$ with
$K\in S_c$ and $K\leqslant P$ counts each occurrence at $(d,Q)$ with
$d\sim c$, $Q\in S_d$ and $Q<P$ once. 
Since $P\in S_c=J_\dii+d_i$ by \eqref{KS-centres},
the pair $(\dii,P-d_i)\in\dI^\bullet$ is even, hence 
\(\varepsilon_{\underline i,P-d_i}\) is well-defined by the definition in \S\ref{sec:MC} and we have
\begin{align}\label{KS-prefix}
\begin{split}
\varepsilon_{\dii,P-d_i}(\bfz_{\rho,\gamma})=
 -\sum_{\substack{K\in S_c\\K\leqslant P}}U_c(K)
 =v_c(P)+2\sum_{\substack{Q\in S_c\\Q<P}}v_c(Q)
   -\sum_{d\sim c}\sum_{\substack{Q\in S_d\\Q<P}}v_d(Q)
   -\sum_{\substack{L\in S_c\\L<P}}w_c(L)
 =\sigma_c(P).
\end{split}
\end{align}
The first equality follows from \eqref{crystal0} by the change
of variables $k=K-d_i$, the second from summing
\eqref{KS-exponents}, and the third from
\eqref{KS-geometric-score}.

\begin{Lemma}\label{lem:KS-monomial-comparison}
\hfill
\begin{enumerate}[label=$\mathrm{(\alph*)}$,leftmargin=8mm,itemsep=1mm]
\item
For $\dii=(i,r)\in\dI$ and $c=\theta(\dii)$, we have
$ \varepsilon_c(b_\gamma^*)=\varepsilon_\dii(\bfz_{\rho,\gamma}).$

\item
If $\tilde e_c^*b_\gamma=0$ then $\tilde e_\dii(\bfz_{\rho,\gamma})=0$.
Otherwise 
let $\gamma'$ be obtained from
$\gamma$ by deleting one occurrence of $m_\dii(\bfz_{\rho,\gamma})/(2d_i)$ from $\gamma_i$.
The string parameters of $\tilde e_c^*b_\gamma$ along \eqref{III}
are $v_d(\gamma',Q)$ at $(d,Q)$ and $w_d(L)$ at $r_{d,L}$, and
$\bfz_{\rho,\gamma'}=\tilde e_\dii(\bfz_{\rho,\gamma}).$
\end{enumerate}
\end{Lemma}

\begin{proof}
(a) By \eqref{JR}, we have $U_c(K)=0$ for $K\in S_c\setminus J$.
Thus the sum in \eqref{KS-prefix} is zero for $P<\inf J$
and can change, as $P$ increases in $S_c$, only at positions in $J\cap S_c$.
Since $S_c=J_\dii+d_i$ by \eqref{KS-centres}, the formulas
\eqref{crystal0} and \eqref{KS-prefix} give
\[
 \varepsilon_\dii(\bfz_{\rho,\gamma})
 =\max_{P\in S_c}\sigma_c(P)
 =\max\bigl(\{0\}\cup\{\sigma_c(P):P\in J\cap S_c\}\bigr).
\]
The last expression is $\varepsilon_c(b_\gamma^*)$ by the maximum formula
following \eqref{KS-score}.

(b) By (a), if $\tilde e_c^*b_\gamma=0$, then
$\tilde e_\dii(\bfz_{\rho,\gamma})=0$.
Otherwise, put $m=m_\dii(\bfz_{\rho,\gamma})$.
By \eqref{KS-prefix}, the smallest maximizing position
is $P=m+d_i$. The tensor product rule and strictness
of \eqref{KS-string} imply that the string parameters
of $\tilde e_c^*b_\gamma$ are obtained by decreasing
$v_c(P)$ by one and leaving all others unchanged.
In particular, $v_c(P)>0$, so $m/(2d_i)$ occurs in
$\gamma_i$. Deleting this entry gives the type
$\gamma'$ with the required string parameters.
By \eqref{z-a} and \eqref{crystal2}, we get
\[
 \bfz_{\rho,\gamma'}=\bfz_{\rho,\gamma}\bfa_{\dii,m}
 =\tilde e_\dii(\bfz_{\rho,\gamma}).
\]
\end{proof}

\smallskip\subsubsection{Comparison of the Kashiwara-Saito and the \(\widehat{\underline H}\)-categorical crystals}
\label{sec:KS-proof-main}
By categorical crystal we mean the crystal of the $\underline{\mathfrak g}$-module
${}^0\!D(\rho)$ with underlying set the set of isomorphism classes of simple modules considered in \S\ref{sec:crystal}. 
The crystal operators, given by taking heads as in \eqref{EFBB},
are transported by \eqref{Theta*}.
Our goal  is to compare the categorical operator $\widetilde\calE_\dii$ in \S\ref{sec:crystal},
which categorify ${}^0\!B(\rho)$,
with the Kashiwara-Saito operator $\tilde e_c^*$ on
$B_{\widehat{\underline H}}(\infty)$ defined in \S\ref{sec:KS-signature}, and to show that
$\gamma'$ in the proof of Lemma~\ref{lem:KS-monomial-comparison} labels a simple
object with $b_{\gamma'}=\tilde e_c^*b_\gamma$.
For this, for $\nu\in\bbN\dI$ let  $\widehat R_\nu$ be the quiver
Hecke algebra of type $\widehat{\underline H}$ with dimensions $\nu_\djj$
at $\theta(\djj)$ and $w_d(L)$ at $r_{d,L}$.
We will see in \eqref{RNRR} that an idempotent subalgebra of
$\widehat R_\nu$ specializes to ${}^0\R^\rho_\nu$, which is Morita
equivalent to the summand of ${}^0\bfR^\rho$ of dimension $\nu$
by \eqref{T-T}.

For a Lusztig simple perverse sheaf $\mathcal P$ in dimension
$\nu\in\bbN\dI$, let $M_{\mathcal P}$ be its simple
$\widehat R_\nu$-module of multiplicities in the sum of all incidence
complexes \cite{VV11}.
For a complete flag type $\dd$ of dimension $\nu$ as in \eqref{DVK}
and $\pi_\dd$ as in \eqref{PD}, put
$$\mathscr K_\dd=R(\pi_\dd)_*\bbC_{\X_\dd^\rho}[2\dim\X_\dd^\rho]$$
For $\dd=(\dvv,\kappa)$, insert in the word
$(\theta(\dvv_1),\ldots,\theta(\dvv_n))$, after its first
$\kappa_s$ entries, the blocks $r_{c,L}^{\,w_c(L)}$ with
$$c=\theta(\dii),\quad \dii=(i,r),\quad L-d_i-s_i=l_s.$$
Insert the blocks in increasing order of $s$, with a fixed order
within each $s$, and reverse the resulting word to obtain the word $\mathbf j(\dd)$
in  \(\widehat{\underline I}^{\,n+\dim\dW}\), where \(n=|\nu|\).
Thus \(e(\mathbf j(\dd))\) is an idempotent of \(\widehat R_\nu\).
For each framing vertex \(r_{c,L}\), the word \(\mathbf j(\dd)\) contains a block of \(m=w_c(L)\) consecutive copies of \(r_{c,L}\).
Refining \(W_c(L)\) into a complete flag introduces a flag variety of dimension \(m(m-1)/2\). 
Let the idempotent \(e_m\) selects the summand corresponding to the constant cohomology 
class of this flag variety, up to the normalization shift. We consider the idempotent
$$
\widehat{\e}_{\rho,\dd}
=\prod_{c,L}e_{w_c(L)}
\in e(\mathbf j(\dd))\widehat R_\nu e(\mathbf j(\dd)),$$ 
Refining the leaf quotients into complete flags gives the Lusztig incidence variety of $\mathbf j(\dd)$. 
The idempotent  $\widehat{\e}_{\rho,\dd}$ select the unrefined complex $\mathscr K_\dd$, up to shift.
The idempotents for distinct complete flag types are orthogonal.
For $\nu\in\bbN\dI$ and the map $\pi$ in \eqref{pi}, the sum
\[
 {}^0\widehat{\e}_\rho=\sum_{\dd\in\pi({}^0\scrP(\nu))}
 \widehat{\e}_{\rho,\dd}\in\widehat R_\nu
\]
is an idempotent.
Now, fix
$$\dalpha\in\bbN\dI,\quad
\dbeta=\dalpha+\delta_\dii,\quad
c=\theta(\dii).$$
For a $\widehat R_\dbeta$-module $M$, define the
$\widehat R_\dalpha$-module 
\begin{align}\label{RES}\Res_c^*M=\bigoplus_{\mathbf j}e(\mathbf j,c)M\end{align}
with $\widehat R_\dalpha$ acting on the initial word $\mathbf j$.
Since $\mathbf j((\dii,\dd))=(\mathbf j(\dd),c)$ and the leaf
projectors act on the initial word, for $\dd$ of dimension $\dalpha$ we have
\begin{align}\label{KS-corner-action}
 \widehat{\e}_{\rho,\dd}\Res_c^*M=\widehat{\e}_{\rho,(\dii,\dd)}M.
\end{align}
Recall the group $\widehat G$ in \eqref{HG}.
The geometric realization of $\widehat R_\nu$ in \cite{VV11} and the
definition of the projectors $\widehat{\e}_{\rho,\dd}$ imply that, up to
grading shifts, we have
\[
 \widehat{\e}_{\rho,\dd}\widehat R_\nu\widehat{\e}_{\rho,\dd'}
 \cong H_\bullet^{\widehat G}
 (\X_\dd^\rho\times_\dN\X_{\dd'}^\rho,\bbC).
\]
The same fibre product with $\dG$-equivariance gives the corner
$\e_{\rho,\dd}\R^\rho\e_{\rho,\dd'}$ of the algebra $\R^\rho$ in \eqref{ERE}.
Put 
$$K={\prod_{c,L}\GL(W_c(L))}$$ and let
$H^\bullet_K\to\bbC$ be the graded augmentation. The relative position strata of the convolution spaces are
vector bundles over the orbits of pairs of complete flags with $\dG$-stabilizers
intersections of parabolics. The framing group acts trivially on
these orbits. By the equivariant Thom isomorphism, the strata have
even $\widehat G$-equivariant homology, free over $H^\bullet_K$.
Thus the  restriction of equivariance
from $\widehat G$ to $\dG$ induces an algebra isomorphism
\begin{align}\label{RNRRD}
 (\widehat{\e}_{\rho,\dd}\widehat R_\nu\widehat{\e}_{\rho,\dd'})\otimes_{H^\bullet_K}\bbC
 \cong\e_{\rho,\dd}\R^\rho\e_{\rho,\dd'}
\end{align}
for all complete flag types $\dd,\dd'$ of dimension $\nu$.
These isomorphisms respect convolution and send the diagonal projectors
$\widehat{\e}_{\rho,\dd}$ to $\e_{\rho,\dd}$. Summing over
$\dd,\dd'\in\pi({}^0\scrP(\nu))$ gives the isomorphism
\begin{align}\label{RNRR}
 ({}^0\widehat{\e}_\rho\widehat R_\nu{}^0\widehat{\e}_\rho)
 \otimes_{H^\bullet_K}\bbC\cong{}^0\R^\rho_\nu.
\end{align}
Let $E_\dii$ denote the restriction functor on ${}^0\T^\rho\-\nilp$
of Proposition~\ref{prop:EF} and its proof, which is transported to $\calE_\dii$
under the second Morita equivalence in \eqref{T-T}, as in
\eqref{crystal-transport}.

\begin{Lemma}\label{lem:KS-categorical}
\hfill
\begin{enumerate}[label=$\mathrm{(\alph*)}$,leftmargin=8mm,itemsep=1mm]
\item
Let $\mathcal P$ be in dimension $\dbeta$.
Assume that the ${}^0\R^\rho_\dbeta$-action on ${}^0\widehat{\e}_\rho M_{\mathcal P}$ via \eqref{RNRR}
factors through ${}^0\T^\rho_\dbeta$.
Then the action on ${}^0\widehat{\e}_\rho\Res_c^*M_{\mathcal P}$
factors through ${}^0\T^\rho_\dalpha$ and we have an isomorphism of
${}^0\T^\rho_\dalpha$-modules
\[
 {}^0\widehat{\e}_\rho\Res_c^*M_{\mathcal P}
 \cong E_\dii({}^0\widehat{\e}_\rho M_{\mathcal P}).
\]
\item
For $b$ labelling $\mathcal P$, we have $\Res_c^*M_{\mathcal P}=0$ if and only if
$\tilde e_c^*b=0$. Otherwise, its simple head has label $\tilde e_c^*b$.
\end{enumerate}
\end{Lemma}

\begin{proof}
(a) The positive degree part of $H^\bullet_K$ annihilates the finite dimensional
graded simple $M_{\mathcal P}$, hence also its restriction.
Thus ${}^0\widehat{\e}_\rho M_{\mathcal P}$ is a ${}^0\R^\rho_\dbeta$-module
and ${}^0\widehat{\e}_\rho\Res_c^*M_{\mathcal P}$ is a ${}^0\R^\rho_\dalpha$-module
by \eqref{RNRR}. Summing \eqref{KS-corner-action} identifies
${}^0\widehat{\e}_\rho\Res_c^*M_{\mathcal P}$ with
$f_{\dii,\dalpha}({}^0\widehat{\e}_\rho M_{\mathcal P})$ as vector spaces.
By \eqref{XX}, choosing an invariant first line and a complete flag in the
quotient gives, up to shift, the isomorphism
\begin{align}\label{KS-first-line}
 \mathscr K_{(\dii,\dd)}\cong\mathscr K_\dd\star\mathbf 1_{c,1}.
\end{align}
The idempotents, Chern classes and crossings of the complete flag in the quotient
identify the action on this space with restriction of scalars along
$\phi_{\dii,\dalpha}$ before the cyclotomic quotient.
Since $\phi_{\dii,\dalpha}$ descends to \eqref{crystal-embedding},
the hypothesis implies that this action factors through
${}^0\T^\rho_\dalpha$. This gives the asserted isomorphism, since
$E_\dii$ is restriction along \eqref{crystal-embedding} on the
subspace given by $f_{\dii,\dalpha}$.

(b) By \cite[\S2.5.1]{LV11} and self-duality, nonzero ordinary restriction
of a simple has simple head. The right factor of \eqref{KS-first-line}
is the subrepresentation, so the operator on labels (including zero)
is $\tilde e_c^*=*\tilde e_c*$ by \cite{VV11,KS97}.
\end{proof}

\smallskip\subsubsection
{Proof of Theorem $\ref{thm:Main3}(a)$}
The proof of the theorem uses the comparison of different types of crystal operators.
Lemma \ref{lem:KS-monomial-comparison} compares the  Kashiwara-Saito operators 
$\tilde e_c^*$ on $B_{\widehat{\underline H}}(\infty)$ in \eqref{EEFF}  with the monomial crystal operators $\tilde e_{\underline i}$.
Lemma~\ref{lem:KS-categorical}(b) identifies the Kashiwara-Saito operators
$\tilde e_c^*$ with the crystal operators $\operatorname{hd}\circ\Res_c^*$ on simple
modules over the quiver Hecke algebra $\widehat R$ of
$\widehat{\underline H}$.
It remains to prove, using
Lemma~\ref{lem:KS-categorical}(a) and (b), that
$\widetilde\calE_\dii L(\rho,\gamma)=L(\rho,\gamma')$
if $\tilde e_c^*b_\gamma\ne0$, with $\gamma'$ as in
Lemma~\ref{lem:KS-monomial-comparison}(b),
and that $\calE_\dii L(\rho,\gamma)=0$ otherwise.
Note that Lemma~\ref{lem:KS-categorical}(a)
compares the restriction functors before taking their heads, and that taking the head may not commute  with idempotent truncation.

If $W=0$, the category equivalence \eqref{Theta*} gives only the dimension zero
simple and the claim is theorem is obvious.
Hence, we may assume $W\ne0$.
Fix $L(\rho,\gamma)$ and $\dii=(i,r)\in\dI$.
Put $c=\theta(\dii)$ and $\dbeta=\dim_\dI\dV_\gamma$. 
Let $b_\gamma\in B_{\widehat{\underline H}}(\infty)$ be as in
Lemma~\ref{lem:KS-component}, and put 
$$b'=\tilde e_c^*b_\gamma.$$
If $b'=0$, we must prove that $\calE_\dii L(\rho,\gamma)=0$.
If $b'\ne0$, let $\mathcal P'$ be the Lusztig sheaf labelled by $b'$
and let $\gamma'$ be obtained from $\gamma$ by deleting one occurrence
of $m_\dii(\bfz_{\rho,\gamma})/(2d_i)$ from $\gamma_i$ as in Lemma~\ref{lem:KS-monomial-comparison}(b).
We must prove that ${}^0\widehat{\e}_\rho M_{\mathcal P'}$ is nonzero,
that its action factors through ${}^0\T^\rho$, and that it corresponds
to $\scrL(\rho,\gamma')$ under the Morita equivalence \eqref{T-T}.

Let $\kappa\in\bbN\dI$ and let $\mathcal P$ be a Lusztig simple perverse sheaf
in dimension $\kappa$. For an even type $\nu$ of dimension $\kappa$, put
$\dd=\pi(\dv_\nu)$ for the map $\pi$ in \eqref{pi}.
By \eqref{FB}, the incidence complex $\mathscr K_\nu$
of \eqref{XXK} is a direct summand, up to shift, of $\mathscr K_\dd$.
By definition, the vector space $\widehat{\e}_{\rho,\dd}M_{\mathcal P}$ is the multiplicity
space of the simple perverse sheaf $\mathcal P$ in $\mathscr K_\dd$,
counting all shifts. Thus, if $\mathcal P$ occurs in $\mathscr K_\nu$
up to shift, then it occurs also in $\mathscr K_\dd$, hence
$\widehat{\e}_{\rho,\dd}M_{\mathcal P}\neq0$ and ${}^0\widehat{\e}_\rho M_{\mathcal P}\ne0$.
In this case, under \eqref{RNRR} (the positive-degree part of $H^\bullet_K$
annihilates $M_{\mathcal P}$) and the first equivalence in \eqref{T-T}, the simple
${}^0\widehat{\e}_\rho\widehat R_\kappa{}^0\widehat{\e}_\rho$-module ${}^0\widehat{\e}_\rho M_{\mathcal P}$
corresponds to the simple ${}^0\bfR^\rho$-module $S_{\mathcal P}$ given by
the multiplicity space of $\mathcal P$ in the family $(\mathscr K_\nu)_\nu$ of this dimension.
In particular, for every even type $\nu$ of dimension $\kappa$, we have
\begin{align}\label{KS-multiplicity}
 e_{\rho,\nu}S_{\mathcal P}\ne0
 \quad\Longleftrightarrow\quad
 \mathcal P\text{ occurs in }\mathscr K_\nu\text{ up to shift}.
\end{align}
Since
$e_{\rho,\gamma}\mathscr L(\rho,\gamma)\cong\mathbb C$,
by its definition before Lemma~\ref{lem:KS-component}, the sheaf
$\mathcal P_\gamma$ is a summand of $\mathscr K_\gamma$ up to shift.
Hence ${}^0\widehat{\e}_\rho M_{\mathcal P_\gamma}\ne0$
by the preceding argument with $\mathcal P=\mathcal P_\gamma$ and $\nu=\gamma$.
By the same definition, we have
$$S_{\mathcal P_\gamma}\cong\scrL(\rho,\gamma).$$ Hence the ${}^0\R^\rho_\dbeta$-action on
${}^0\widehat{\e}_\rho M_{\mathcal P_\gamma}$ factors through ${}^0\T^\rho_\dbeta$.
Therefore, if $\dbeta_\dii>0$ then Lemma~\ref{lem:KS-categorical}(a) applies
with $\dalpha=\dbeta-\delta_\dii$.

First, assume that $b'=0$.
If $\dbeta_\dii=0$, the functor $\calE_\dii$ gives zero on
$L(\rho,\gamma)$ because $\dbeta-\delta_\dii$ has a negative entry.
If $\dbeta_\dii>0$, Lemma~\ref{lem:KS-categorical}(b) gives
$\Res_c^*M_{\mathcal P_\gamma}=0$, hence $\calE_\dii L(\rho,\gamma)=0$
by Lemma~\ref{lem:KS-categorical}(a).
In both cases $\widetilde\calE_\dii L(\rho,\gamma)=0$ and
$\tilde e_\dii\chi_\rho(L(\rho,\gamma))=0$ by
Lemma~\ref{lem:KS-monomial-comparison}.

Now, assume that $b'\ne0$.
Then $\dbeta_\dii>0$, since the dimension vector at $c$ decreases by one.
By Lemma~\ref{lem:KS-categorical}(b), the $\widehat R_\dalpha$-module $M_{\mathcal P'}$ is the simple head of
$\Res_c^*M_{\mathcal P_\gamma}$.
By Lemma~\ref{lem:KS-monomial-comparison}(b), the string parameters
of $b'$ along \eqref{III} are $v_d(\gamma',Q)$ at $(d,Q)$ and $w_d(L)$ at $r_{d,L}$. 
For a generic point $\xi=(x,y)$ in $\mathfrak Z_{b'}$ on the graded space $E$
of type $\gamma'$, we set
\[
 U^0=E,\quad U^p=K_{\hat{\underline{\imath}}_p}(\xi|_{U^{p-1}}),\quad 1\leqslant p\leqslant N.
\]
By the string parameter computation, we have $U^N=0$ and the quotient dimensions
are $v_d(\gamma',Q)$ at $(d,Q)$ and $w_d(L)$ at $r_{d,L}$.
At the step $p$ corresponding to $(d,Q)$, we set
\[
 F_d^{\leqslant Q}=U_d^{p-1},\quad F_d^{<Q}=U_d^p.
\]
The decreasing order of heights and the prescribed quotient dimensions
give the $\bbZ$-flag
$F\in\Fl_{\gamma'}$ such that $E^\bullet(F)=U^\bullet$.
Since each $U^p$ is a subrepresentation, 
by \S\ref{sec:KS-removals} we have $x\in\dN_F$ and $y\in\dN_F^\perp$. 
The preprojective relations give $\mu(x,y)=0$.
Thus $(F,\xi)\in\calC_{\gamma'}$, and \eqref{KS-maximal} gives
$F_\xi=F$, i.e., we have $\xi\in Z_{\gamma'}^{\rm st}$.
By genericity, we deduce that $\mathfrak Z_{b'}\subseteq\overline{Z_{\gamma'}^{\rm st}}$.
By \cite[Lem.~3.9]{VV26b} and \S\ref{sec:KS-removals}, the latter
is an irreducible closed subvariety of the nilpotent representation
variety. Since $\mathfrak Z_{b'}$ is an irreducible component, we get
$$\mathfrak Z_{b'}=\overline{Z_{\gamma'}^{\rm st}}.$$
By iterated Lusztig induction, as in the proof of
Lemma~\ref{lem:KS-component}, the sheaf $\mathcal P'$ is a direct summand of $\mathscr K_{\gamma'}$ up to shift.
Since $\gamma'$ is even, because $\gamma$ is even, we have ${}^0\widehat{\e}_\rho M_{\mathcal P'}\ne0$.

By Lemma~\ref{lem:KS-categorical}(a), the module
${}^0\widehat{\e}_\rho\Res_c^*M_{\mathcal P_\gamma}$ factors through
${}^0\T^\rho$. Since multiplication by an idempotent is exact,
the module ${}^0\widehat{\e}_\rho M_{\mathcal P'}$ is a simple quotient
of ${}^0\widehat{\e}_\rho\Res_c^*M_{\mathcal P_\gamma}$, and its action also factors through ${}^0\T^\rho$.

We identify the highest type of the corresponding simple
${}^0\bfT^\rho$-module $S_{\mathcal P'}$ under \eqref{T-T}.
By \eqref{KS-multiplicity}, we have $e_{\rho,\gamma'}S_{\mathcal P'}\ne0$.
If $e_{\rho,\nu}S_{\mathcal P'}\ne0$, then
\[
 Z_{\gamma'}^{\rm st}\subseteq\mathfrak Z_{b'}
 \subseteq\operatorname{SS}(\mathcal P')\subseteq Z_\nu.
\]
By  \eqref{ZEN}, we have
$\nu\leqslant\gamma'$. By the definition of this order in
\S\ref{sec:KS-dictionary} and \eqref{lambda-gamma}, we get
\[
 \blambda_{\gamma'}-\blambda_\nu\in\bcfQ_+,
\]
with equality only if $\nu=\gamma'$.
By \eqref{L-D}, we have $S_{\mathcal P'}\cong\scrL(\rho,\eta)$ for some $\eta$.
Since $e_{\rho,\eta}S_{\mathcal P'}\ne0$, the preceding argument gives
$\eta\leqslant\gamma'$. Since $e_{\rho,\gamma'}S_{\mathcal P'}\ne0$,
\eqref{scrL-weights} gives
$\blambda_\eta-\blambda_{\gamma'}\in\bcfQ_+$.
Hence $\blambda_\eta=\blambda_{\gamma'}$ and $\eta=\gamma'$.
Thus, we have proved the isomorphism
\begin{align}\label{SL}S_{\mathcal P'}\cong\scrL(\rho,\gamma').\end{align}
Since $\Res_c^*M_{\mathcal P_\gamma}$ has simple head
$M_{\mathcal P'}$ by Lemma~\ref{lem:KS-categorical}(b)
and ${}^0\widehat{\e}_\rho M_{\mathcal P'}\ne0$,
the head property following Proposition~\ref{prop:EF} gives
\[
 \operatorname{hd}({}^0\widehat{\e}_\rho
 \Res_c^*M_{\mathcal P_\gamma})
 \cong {}^0\widehat{\e}_\rho M_{\mathcal P'}.
\]
The second Morita equivalence in \eqref{T-T} preserves simple heads. By Lemma~\ref{lem:KS-categorical}(a) and the isomorphism
\eqref{SL}, we get
$$\widetilde\calE_\dii L(\rho,\gamma)=L(\rho,\gamma').$$
By Lemma~\ref{lem:KS-monomial-comparison}, we have
$\bfz_{\rho,\gamma'}=\tilde e_\dii\chi_\rho(L(\rho,\gamma))$.
By Lemma~\ref{lem:KS-component}, we have
$\mathfrak Z_{b_{\gamma'}}=\overline{Z_{\gamma'}^{\rm st}}=\mathfrak Z_{b'}$,
hence $b_{\gamma'}=b'$.

The two cases above, i.e., $b'=0$ or $b'\neq 0$, give for every $L(\rho,\gamma)$ and $\dii\in\dI$,
\begin{align}\label{KS-cat-e}
 \chi_\rho(\widetilde\calE_\dii L(\rho,\gamma))
 =\tilde e_\dii\chi_\rho(L(\rho,\gamma)).
\end{align}
Iterating the comparison of raising operators, using normality
in \S\ref{sec:crystal} and Lemma~\ref{lem:KS-monomial-comparison}(a), gives
\[
 \varepsilon_\dii(L(\rho,\gamma))=\varepsilon_c(b_\gamma^*)
 =\varepsilon_\dii(\chi_\rho(L(\rho,\gamma))).
\]

Next, we check the compatibility of $\chi_\rho$ with the lowering operators.
By \eqref{aik}-\eqref{z-a}, we have
\[
 \operatorname{wt}\chi_\rho(L(\rho,\gamma))
 =\dlambda-\dC\dbeta=\operatorname{wt}L(\rho,\gamma).
\]
Since $\varphi_\dii=\varepsilon_\dii+\langle h_\dii,\operatorname{wt}\rangle$
in both crystals, $\chi_\rho$ preserves $\varphi_\dii$.
By normality of ${}^0\!B(\rho)$ and by \eqref{crystal2},
for $L=L(\rho,\gamma)$ we have
\[
 \widetilde\calF_\dii L=0\quad\Longleftrightarrow\quad
 \varphi_\dii(L)=0\quad\Longleftrightarrow\quad
 \tilde f_\dii\chi_\rho(L)=0.
\]
If $L'=\widetilde\calF_\dii L\ne0$, then \eqref{KS-cat-e} gives
$\tilde e_\dii\chi_\rho(L')=\chi_\rho(L)$.
Hence $\chi_\rho(L')=\tilde f_\dii\chi_\rho(L)$.
To prove injectivity, suppose $\bfz_{\rho,\gamma}=\bfz_{\rho,\eta}$
with $\gamma\ne\eta$. Choose the largest position $P$ such that
$v_c(\gamma,P)\ne v_c(\eta,P)$ for some $c$. Subtracting
\eqref{KS-exponents} at $P$ for the two types gives
$0=-v_c(\gamma,P)+v_c(\eta,P)$, a contradiction, since all terms
at larger positions agree. Thus $\chi_\rho$ is a strict embedding
of crystals.

Finally, we check the inclusion $\mathscr F(\bfz_\rho)\subseteq\calM(\bfz_\rho)$.
The simple module with $V=0$ maps to $\bfz_\rho$ by $\chi_\rho$. It is highest
weight by Proposition~\ref{prop:hw}(a).
Since the source is a normal finite-type crystal, the component of
this simple is generated by lowering operators.
By strictness, the map $\chi_\rho$ identifies it with $\mathscr F(\bfz_\rho)$,
the connected component of $\calM$ containing $\bfz_\rho$.

\medskip\subsection{Proof of Theorem \ref{thm:Main3}(b)}
\label{sec:proof-TB}
For an even framing $\rho$ and a nonzero gauge dimension vector with
type $\gamma$, we set
\begin{align}\label{RR}
 R_\rho=\min_{j\in I,\,1\leqslant s\leqslant l_j}d_j\rho_{j,s},
 \quad
 R_\gamma=\min_{i\in I,\,1\leqslant r\leqslant a_i}d_i\gamma_{i,r}.
\end{align}
The minimum of an empty set is $+\infty$.

\begin{Lemma}\label{lem:R<G}
If $\bfz_{\rho,\gamma}$ is highest weight and $\dalpha\neq0$, then
$R_\gamma>R_\rho$. In particular, a highest weight monomial
$\bfa_\gamma^{-1}$ with zero framing has $\dalpha=0$.
\end{Lemma}

\begin{proof}
Suppose $R_\gamma\leqslant R_\rho$ and put $t=2R_\gamma$.
The negative factors of $\bfa_\gamma^{-1}$ occur at the indices
$2d_i\gamma_{i,r}$ and $2d_i\gamma_{i,r}+2d_i$, hence at indices
at least $t$. The framing factors have indices at least $t+2d_i$
in colour $i$. The positive neighbour factors contributed at vertex
$i$ by a gauge occurrence at vertex $j$ have indices
\[
 2d_j\gamma_{j,r}+d_j(\bfc_{ji}+2n),
 \quad 1\leqslant n\leqslant-\bfc_{ji}.
\]
Here the vertex at spectral index $k$ is $\dii=(i,r)\in\dI$
with $k\equiv_{2d_i}r$.

If $\bfC\neq G_2$, every neighbour shift $d_j(\bfc_{ji}+2n)$ is
nonnegative. Thus all exponents at indices below $t$ vanish.
Choose a vertex carrying a gauge occurrence at $t$. Its negative
exponent can be compensated at $t$ only across a double edge, from
its short endpoint $j$ to its long endpoint $i$, with a gauge
occurrence at $j$ also at $t$. At the short endpoint no neighbour
shift is zero, so its exponent at $t$ is negative. Consequently
some vertex $\dii=(i,r)\in\dI$ with $t\equiv_{2d_i}r$ has
\[
 u_{\dii,t}<0,\quad u_{\dii,k}=0\quad(k<t),
 \quad \sum_{k\leqslant t}u_{\dii,k}<0.
\]
This contradicts $\varepsilon_\dii(\bfz_{\rho,\gamma})=0$.

For $G_2$, label the vertices by $d_1=3$, $d_2=1$.
The neighbour shifts from vertex $1$ to vertex $2$ are $3$, and
those from vertex $2$ to vertex $1$ are $-1,1,3$.
If vertex $2$ has a gauge occurrence at $t$, its exponent at $t$
is negative, and every earlier exponent of that colour vanishes:
neighbour factors at vertex $2$ start at $t+3$ and framing factors
at $t+2$. Otherwise vertex $1$ has a gauge occurrence at $t$.
If vertex $2$ has no gauge occurrence at $t+1$, the exponent at
vertex $1$, index $t$, is negative; its earlier exponents vanish
since the first possible neighbour index is at least $t+1$.
If vertex $2$ does have a gauge occurrence at $t+1$, use vertex
$2$ at $t+1$ instead. Its exponent is negative and all earlier
exponents of its colour vanish, because it has no gauge occurrence
at $t$, while its framing and neighbour factors begin at $t+2$
and $t+3$. Each case gives a negative partial sum, again a
contradiction. The same argument applies when the framing is empty,
with all framing factors omitted.
\end{proof}

Choose an occurrence $(j,s)$ realizing $R_\rho$ and delete it from
$\rho$ to obtain $\rho'$. Thus
\begin{align}\label{j-R}
 d_j\rho_{j,s}=R_\rho,
 \quad k=2d_j(\rho_{j,s}+1),
 \quad \bfz_\rho=\bfz_{j,k}\bfz_{\rho'}.
\end{align}

\begin{Lemma}\label{lem:morphism-T}
If $\bfz_{\rho,\gamma}\in\calM(\bfz_\rho)$ is highest weight,
then $\bfz_{\rho',\gamma}\in\calM(\bfz_{\rho'})$.
\end{Lemma}

\begin{proof}
There is nothing to prove when $\dalpha=0$. Otherwise
Lemma \ref{lem:R<G} gives $R_\gamma>R_\rho$.
By the finite type
stable-locus criterion of \cite[Thm.~10.2(d)]{VV26b}, choose
\[
 \xi=(A,B,A^*,B^*)\in Z_\gamma^{\rm st}(\rho)
\]
with stable $\bbZ$-flag $F=F_\xi$ of type $\gamma$.
Let $W_0\subset W_j$ be the one dimensional framing summand
corresponding to the occurrence deleted in \eqref{j-R}, and write
$W=W'\oplus W_0$. Its centred position is
$L=2d_j\rho_{j,s}+d_j$. Let $c=(j,r_c)\in\dI^{\rm cen}$ be the
vertex with $L\equiv_{2d_j}r_c$. Since $v_c(P)=0$ for $P\leqslant L$,
we have
\[
 A(W_0)\subseteq F_c^{\leqslant L}=0.
\]
Set $A'=A|_{W'}$ and $A'^*=\operatorname{pr}_{W'}A^*$.
The point $\xi'=(A',B,A'^*,B^*)$ satisfies the incidence
and annihilator conditions of \eqref{KS-cotangent-def} for $\rho'$:
restriction of $A$ and projection of $A^*$ preserve the inequalities
in \eqref{DNF} and \eqref{DNFP}. Moreover, writing $A_0=A|_{W_0}=0$ and
$A_0^*=\operatorname{pr}_{W_0}A^*$ gives
\[
 AA^*=A'A'^*+A_0A_0^*=A'A'^*,
\]
so the gauge moment-map equation is unchanged.

The minimal family $F_\xi$ is generated by the images of $A$
and the operators $B,B^*$, as defined in
\S\ref{sec:KS-incidence}; it does not involve $A^*$.
Since $A(W_0)=0$, deleting $W_0$ leaves this family unchanged.
Consequently, we have
$$F_{\xi'}=F_\xi=F,\quad \xi'\in Z_\gamma^{\rm st}(\rho').$$
Applying \cite[Thm.~10.2(d)]{VV26b} to the smaller framing gives
$L(\rho',\gamma)\in\scrO^{\rho'}$, which proves the claim.
The argument uses the same colour position comparison, so it also
applies with the $G_2$ shift of \eqref{SI}.
\end{proof}

\begin{Lemma}\label{lem:framing-addition-ordered}
If $\bfz_\rho=\bfz_{j,k}\bfz_{\rho'}$, then
\[
 \bfz_{j,k}\calM(\bfz_{\rho'})\subseteq\calM(\bfz_\rho).
\]
\end{Lemma}
\begin{proof}
For a monomial $\bfz_{\rho',\gamma}$ in the image, the stable locus
criterion of \cite[Thm.~10.2(d)]{VV26b} provides
$$\xi'=(A',B,A'^*,B^*)\in Z_\gamma^{\rm st}(\rho').$$
Add the one dimensional framing line $W_0$ with both zero maps
$$W_0\to\dV,\quad \dV\to W_0.$$ The same $\bbZ$-flag satisfies
all incidence and annihilator conditions, and the moment map is
unchanged. Since the minimal family $F_\xi$ depends on $A,B,B^*$
and not on $A^*$, we have $F_\xi=F_{\xi'}$.
Hence $\xi\in Z_\gamma^{\rm st}(\rho)$, and the same criterion
puts $\bfz_{\rho,\gamma}=\bfz_{j,k}\bfz_{\rho',\gamma}$ in the
image.
\end{proof}

\begin{proof}[Proof of Theorem~$\ref{thm:Main3}(b)$]
For zero framing, the cyclotomic condition kills every nonzero gauge
dimension vector, and the rank zero algebra is $\bbC$. Thus
$\calM(1)=\{1\}=B_0$. Let $\rho^{(a)}$ consist of the first $a$
framing factors, and assume $B_{a-1}=\calM(\bfz_{\rho^{(a-1)}})$.
Lemma~\ref{lem:framing-addition-ordered} and part (a) give
$B_a\subseteq\calM(\bfz_{\rho^{(a)}})$.
Conversely, let $m\in\calM(\bfz_{\rho^{(a)}})$. By part (a) of the Theorem and
Proposition~\ref{prop:Parity}, the monomial $m$ belongs to a finite type highest
weight component, so $m\in\mathscr F(h)$ for some highest weight
monomial $h\in\calM(\bfz_{\rho^{(a)}})$. The ordering of the framing factors implies that
$k_a-2d_{i_a}=2R_{\rho^{(a)}}$. Thus the last framing factor satisfies
\eqref{j-R}, and Lemma~\ref{lem:morphism-T} gives
\[
 h\bfz_{i_a,k_a}^{-1}\in\calM(\bfz_{\rho^{(a-1)}})=B_{a-1}.
\]
Hence $m\in B_a$. This proves $B_a=\calM(\bfz_{\rho^{(a)}})$,
which is finite by Proposition~\ref{prop:Parity}.
\end{proof}

\medskip\subsection{Geometric realization of the monomial crystal}
\label{sec:geometric-crystal}
Fix $\rho\in{}^0\!\Lambda_\lambda$ and an unfolded dimension vector
$\dalpha$. Recall from \eqref{KS-centres} that at the vertex
$c=\theta(\dii)$ with $\dii=(i,r)\in\dI$, the centred positions are
\[
  S_c=r_c+p_c\bbZ,\quad r_c\equiv_{2d_i}r+d_i
  ,\quad
  p_c=2d_i
 \quad 1\leqslant r_c\leqslant 2d_i.
\]
The framing is graded by $\rho$ as in \eqref{dbfVW} and \S\ref{sec:KS-dictionary}, i.e., we have
\[
\dW_c=\bigoplus_{L\in S_c}W_c(L)
,\quad
\dim W_c(L)=\#\{s\,;\,2d_i\rho_{i,s}+d_i=L\}.
\]
In particular, we have  $\dlambda=\dim_{\dI}\dW$. Let 
$$\frakM(\dalpha,\dlambda)=\mu^{-1}(0)^{\rm st}/\dG$$
be the Nakajima variety of $\dQ$, where $\mu$ is the moment map on
$T^*\dN$ and ${\rm st}$ means that $\dV$ is generated by $A(\dW)$
under the doubled arrows. Define
$$\frakL_\rho(\dalpha)\subseteq\frakM(\dalpha,\dlambda)$$ as the locus
of classes of tuples
$$\xi=(x,y)=(A,B,A^*,B^*)$$ such that there is a $\bbZ$-flag
$F$ of $\dV$ with jumps at $c$ in $S_c$,
such that 
$$x\in\dN_F,\quad y\in\dN_F^\perp,$$
where $\dN_F$ and its annihilator $\dN_F^\perp$ are defined in
\eqref{DNF} and \eqref{DNFP}. 
While the ambient quiver variety depends only on
$\dalpha,\dlambda$ and the unfolded quiver, the subvariety
$\frakL_\rho(\dalpha)$ depends also on the framing filtration
$\dW_c^{\leqslant P}=\bigoplus_{L\leqslant P}W_c(L)$ which is
determined by $\rho$ and on the sets $S_c=r_c+2d_i\bbZ$
determined by the original Cartan datum.

\begin{Proposition}\label{prop:geometric-crystal}
The set $\frakL_\rho(\dalpha)$ is a closed Lagrangian subvariety for the reduced structure. 
Its irreducible components are the
closures of the nonempty $Z_\gamma^{\rm st}/\dG$, for even types
$\gamma$ with unfolded dimension vector $\dalpha$.
Moreover, the map
\begin{align}\label{geometric-crystal}
 \bigsqcup_{\dalpha\in\bbN\dI}\Irr\bigl(\frakL_\rho(\dalpha)\bigr)
 \longrightarrow\calM(\bfz_\rho),\quad
 \overline{Z_\gamma^{\rm st}/\dG}\longmapsto\bfz_{\rho,\gamma}
\end{align}
is an isomorphism of crystals for the starred Kashiwara-Saito
operators $\tilde e_c^*,\tilde f_c^*$ at the vertices $c=\theta(\dii)$ of the
extended graph of \S\ref{sec:KS-removals}, with operators leaving this set
replaced by zero.
\end{Proposition}

\begin{proof}
Put $n=\dim\dV$. For $n=0$ the variety is a point.
If $\dW=0$ and $n>0$, it is empty. Assume
$n>0$ and $\dW\ne0$. For a path
$$q:c=c_0\to c_1\to\cdots\to c_m=d$$ in the doubled quiver,
let $B_q$ be the composition of its arrow maps and $\ell(q)=m$.
For $L\in S_c$ define
\[
 P_0=L,\quad
 P_j=r_{c_j}+p_{c_j}\left\lfloor
 \frac{P_{j-1}-r_{c_j}-1}{p_{c_j}}\right\rfloor
 ,\quad
 P_q(L)=P_m
 ,\quad 1\leqslant j\leqslant m.
\]
Thus $P_j$ is the largest element of $S_{c_j}$ strictly less than
$P_{j-1}$, and $P_q(L)=L$ if $m=0$. We claim that $\frakL_\rho(\dalpha)$ is
cut out in the Nakajima variety by
\begin{align}\label{geometric-paths}
\begin{split}
 B_q&=0\quad \ell(q)=n,\\
 A^*_{d,R}B_q A_{c,L}&=0\quad
 q:c\to d,\ \ell(q)<n,\ R\geqslant P_q(L),
\end{split}
\end{align}
where $A_{c,L}$ is the restriction to $W_c(L)$ and $A^*_{d,R}$ the
projection to $W_d(R)$, with $L,R$ in the framing support.
Indeed, the doubled arrows strictly lower the $\bbZ$-flag, since adjacent
vertices $c,d$ satisfy $S_c\cap S_d=\emptyset$. There are at most $n$
nonzero successive quotients of the $\bbZ$-flag
$(\bigoplus_c F_c^{\leqslant P})_{P\in\bbZ}$. Thus the first
condition holds, and $B_q A_{c,L}(W_c(L))\subseteq F_d^{\leqslant P_q(L)}$
gives the second by the annihilator condition.
Conversely, under \eqref{geometric-paths}, set
\[
 F_{\xi,d}^{\leqslant P}=
 \sum_{\substack{c,L,\ q:c\to d\\
                  \ell(q)<n,\ P_q(L)\leqslant P}}
 B_q A_{c,L}(W_c(L)).
\]
By the first equation in \eqref{geometric-paths}, all longer paths
act by zero, so this is the smallest family satisfying the incoming
framing and doubled arrow conditions in \S\ref{sec:KS-incidence}.
It is bounded below and exhaustive by generation. The second equation in
\eqref{geometric-paths} gives $A_d^*(F_{\xi,d}^{\leqslant P})\subseteq \dW_d^{<P}$. 
Thus $F_\xi$ is a $\bbZ$-flag with jumps at $d$ in $S_d$,
satisfying $x\in\dN_{F_\xi}$ and $y\in\dN_{F_\xi}^\perp$.
Hence $[\xi]\in\frakL_\rho(\dalpha)$.

For each type $\gamma$, the condition that $F_\xi$ has
type $\gamma$ prescribes the dimensions of the spaces
$F_{\xi,d}^{\leqslant P}$, hence the ranks of the bundle
morphisms in the preceding formula.
Thus the locus where $F_\xi$ has type $\gamma$ is locally closed.
Only finitely many types
occur, since all $P_q(L)$ in the sum belong to a finite set. By
\eqref{KS-stable-def} these loci are exactly the $Z_\gamma^{\rm st}/\dG$.
By the properties following \eqref{KS-stable-def} and freeness of
the stability condition, each nonempty such locus is smooth irreducible
of dimension $\dim\dN-\dim\dG$. It is isotropic by symplectic
reduction and has half the dimension of $\frakM(\dalpha,\dlambda)$. Their closures
are distinct (the loci are disjoint and locally closed), have the same
dimension, and cover $\frakL_\rho(\dalpha)$. Thus they are its
irreducible components.

By \cite[Thm.~10.2(d)]{VV26b}, the set $Z_\gamma^{\rm st}$ is nonempty if and
only if $L(\rho,\gamma)\in\Irr(\scrO^\rho)$. Lemma~\ref{lem:KS-component}
identifies $\overline{Z_\gamma^{\rm st}}$ in $T^*\dN$ with the component
$\mathfrak Z_{b_\gamma}$ for the extended graph. Hence
\eqref{geometric-crystal} is bijective by Theorem~\ref{thm:Main3}(a).
By Lemma~\ref{lem:KS-monomial-comparison} and the proof of that theorem,
$\tilde e_c^*b_\gamma=0$ if and only if $\tilde e_\dii\bfz_{\rho,\gamma}=0$.
Otherwise, we have $\tilde e_c^*b_\gamma=b_{\gamma'}$ with
$\bfz_{\rho,\gamma'}=\tilde e_\dii\bfz_{\rho,\gamma}$.
The partial inverses on this subset give the lowering operators. The weight agrees by
\eqref{aik}-\eqref{z-a}. The functions $\varepsilon_\dii,\varphi_\dii$
are then the string lengths. This proves the proposition.
\end{proof}

\begin{Remark}\label{rmk:geometric-attracting}
\hfill
\begin{enumerate}[label=$\mathrm{(\alph*)}$,leftmargin=8mm,itemsep=1mm]
\item
Let $\pi:\frakM(\dalpha,\dlambda)\to\frakM_0(\dalpha,\dlambda)$
be the projective morphism to the affine quotient
$\frakM_0(\dalpha,\dlambda)=\mu^{-1}(0)/\!/\dG$.
The framing decomposition $\dW=\bigoplus_L W(L)$, where
$W(L)=\bigoplus_c W_c(L)$, defines a one-parameter subgroup $g_\rho(t)$
of $\prod_c\GL(\dW_c)$ acting on $W(L)$ by $t^{-L}$.
The associated tensor product variety of Nakajima is
\[
 \widetilde{\frakZ}_\rho(\dalpha)=
 \{z\in\frakM(\dalpha,\dlambda)\,;\,
       \lim_{t\to0}g_\rho(t)\pi(z)=0\},
\]
see \cite{N01t}.
The variety $\frakL_\rho(\dalpha)$ is a union of irreducible components
of $\widetilde{\frakZ}_\rho(\dalpha)$. These are exactly the components
on which the following equations hold
\begin{align}\label{geometric-extra-paths}
 A^*_{d,R}B_q A_{c,L}=0\quad
\forall\,q:c\to d\,,\,\ell(q)<n\,,\,P_q(L)\leqslant R<L.
\end{align}
\item
If the Cartan matrix $\bfC$ is symmetric, $d_i=1$ for all $i$.
Then $P_q(L)=L-\ell(q)$, and $\frakL_\rho(\dalpha)$ is the attracting
set for the action $\tau_\rho(t)$ on the Nakajima variety given by
\[
 (B_h,B_h^*,A_{c,L},A^*_{c,R})\longmapsto
 (t^{-1}B_h,t^{-1}B_h^*,t^L A_{c,L},t^{-R-2}A^*_{c,R}),
\]
i.e., we have
\[
 \frakL_\rho(\dalpha)=\{z\in\frakM(\dalpha,\dlambda)\,;\,
 \lim_{t\to0}\tau_\rho(t)z\ \text{exists}\}.
\]
This recovers the attracting set description of
\cite[\S7.3-7.4]{KTWWY19a}.
\end{enumerate}
\end{Remark}

\bigskip\section{Change of truncation}\label{app:truncation}

Fix dimension vectors  $\alpha$, $\lambda$, $\mu$ as in \eqref{lam1} and let
$\balpha$, $\blambda$,  $\bmu$ be as in \eqref{blam}.
Fix dominant cocharacters $\rho\in{}^0\!\Lambda_\lambda^+$ and 
$\gamma\in{}^0\!\Lambda_{\alpha}^+$.
We use the character theorem of \cite[Thm.~2.5]{VV26b}. 
Its proof  is independent of the change
of truncation proved below and of Theorem~\ref{thm:Main3}.

\begin{Lemma}[{\cite[Thm.~2.5]{VV26b}}]\label{Lem:dim1}
Let $\rho\in{}^0\!\Lambda_\lambda^+$ and $\gamma\in{}^0\!\Lambda_\alpha^+$.
Assume that the $\ell$-weight $Z_{\rho,\gamma}$ is $\ell$-dominant, i.e., 
each $Z_{\rho,\gamma,i}(u)$ is a polynomial in $u^{-1}$.
\hfill
\begin{enumerate}[label=$\mathrm{(\alph*)}$,leftmargin=8mm,itemsep=1mm]
\item
There is a unique algebra homomorphism $\varepsilon:\calA_\mu^\rho\to\bbC$ such that
$\varepsilon(\bfM^0(f))=f(\zeta^{2\gamma})$ for all $f\in R_G$, and
$\varepsilon(\bfM^\eta(f))=0$ for every non zero minuscule cocharacter $\eta$ of $G$ and every $f\in R_{\dot G_\eta}$.
\item
The pullback of the one dimensional $\calA_\mu^\rho$-module $\bbC_\varepsilon$ by the map $\Psi$ in \eqref{Psi1} is
isomorphic to $L(\rho,\gamma)$.
In particular $L(\rho,\gamma)$ is one dimensional and $L(\rho,\gamma)\in\Irr(\scrO_\mu^\rho)$.
\end{enumerate}
\qed
\end{Lemma}

Now, we fix dimension vectors $\alpha'$, $\lambda'$, $\mu'$ and coweights 
$\balpha'$,  $\blambda'$, $\bmu'$ as in \eqref{blam}
such that $\alpha=\alpha'+\alpha''$ for some dimension vector $\alpha''$.
Recall that  $\bmu=\blambda-\balpha$ and $\bmu'=\blambda'-\balpha'$.
Fix dominant cocharacters 
$$\rho\in{}^0\!\Lambda_\lambda^+
,\quad
\rho'\in{}^0\!\Lambda_{\lambda'}^+
,\quad 
\gamma''\in{}^0\!\Lambda_{\alpha''}^+.$$

\begin{Theorem}\label{thm:onto}
Assume $\overline Z_{\rho'}=\overline Z_{\rho,\gamma''}$.
Put $c''=Z_{\rho,\gamma''}(\infty)$, so that
$c''_j=\prod_i\zeta_i^{\bfc_{ij}\|\gamma_i''\|}$.
There is a surjective algebra homomorphism
$\varepsilon:\calA_\mu^\rho\to\calA_{\mu'}^{\rho'}$.
On Cartan algebras it is the specialization
\[
 f\longmapsto f\big|_{T'\times\{\zeta^{2\gamma''}\}}\in R_{G'}.
\]
Pullback embeds $\Irr(\scrO_{\mu'}^{\rho'})$ into
$\Irr(\scrO_\mu^\rho)$ and takes $L(Z)$ to $L(c''Z)$. 

\end{Theorem}

\begin{proof}
Fix $I$-graded vector spaces $V$, $V'$, $V''$  of dimension vectors $\alpha$, $\alpha'$ and $\alpha''$, such that
$V=V'\oplus V''$.
Fix also  $W$, $W'$ of dimension vectors $\lambda$ and $\lambda'$.
Let $D=G'\times G''$.
Let $N$, $N'$, $M',$ $M''$ be as in  \eqref{MMM}, \eqref{GGD}.
Set also
\begin{align}\label{NMMM}
M=\Hom_E(V',V'')\oplus\Hom_E(V'',V').
\end{align}
We have an isomorphism
$$N\cong M\oplus M'\oplus M''.$$
Since $Z_{\rho,\gamma''}=c''Z_{\rho'}$ is
$\ell$-dominant, Lemma \ref{Lem:dim1} yields a morphism 
\begin{align}\label{eps1}\varepsilon'':\calA_{G'',M''}^\rho\to\bbC\end{align}
such that for all  $f$ and all minuscule cocharacters $\eta$ of $G''$ (including $0$) we have
\begin{align}\label{epsilon2}
\varepsilon''(\bfM^{\eta}(f))=\delta_{\eta,0}\,f(\zeta^{2\gamma''}).
\end{align}
Since $\overline Z_{\rho'}=\overline Z_{\rho,\gamma''}$, we have
$\blambda'=\blambda-\balpha''$,
hence $\bmu=\bmu'$. From \eqref{blam} we deduce that $\lambda+\nu_1=\lambda'+\nu_2$ where
$\nu_1$ and $\nu_2$ are the dimension vectors given by
$$\nu_1=-\sum_{j\neq i}a''_j\,\bfc_{ji}\,\delta_i
,\quad
\nu_2=2\alpha''.$$
Fix $I$-graded vector spaces $U_1$ and $U_2$ of dimension $\nu_1$ and $\nu_2$ and fix an isomorphism
\begin{align}\label{WU}
W\oplus U_1\cong W'\oplus U_2.
\end{align} 
Let $\chi_1$ and $\chi_2$ be the coweights of the tori $T_{U_1}$ and $T_{U_2}$ given by the tuples
$(\chi_{1,i})$ and $(\chi_{2,i})$, with
\begin{align}\label{chi-chi}
\chi_{1,i}=\bigoplus_{j\neq i}\bigoplus_{n=1}^{|\bfc_{ji}|}\Big(\frac{d_j}{d_i}(\gamma''_j+n\cdot 1)+\frac{1}{2}\bfc_{ij}\cdot 1-1\Big)
,\quad
\chi_{2,i}=\gamma_i''\oplus(\gamma_i''-1)
\end{align}
under the isomorphisms
$$U_{1,i}= \bigoplus_{j\neq i}\bigoplus_{n=1}^{|\bfc_{ji}|}V_j'',\quad U_{2,i}=V_i''\oplus V_i''.$$
In \eqref{chi-chi}, the $1$ holds for the linear cocharacter given by the tuple $(1,1,\dots,1)$.
The group isomorphism 
$$T_{W\oplus U_1}\cong T_{W'\oplus U_2}$$ 
given by \eqref{WU} takes $\rho\oplus\chi_1$ to $\rho'\oplus\chi_2$. 
We define the $I$-graded vector spaces $\tilde X_1$ and $\tilde X_2$ to be
\begin{align}\label{auxiliary-matter}
\tilde X_1=\Hom_I(U_1,V')
,\quad
\tilde X_2=\Hom_I(U_2,V').
\end{align}
Then, the formula \eqref{WU} yields also an isomorphism
$$M'\oplus \tilde X_1\cong N'\oplus \tilde X_2$$
We abbreviate
\begin{align}\label{auxiliary-common-matter}
L=M'\oplus \tilde X_1\cong N'\oplus \tilde X_2.
\end{align}
We decompose $U_1$ in the following way
$$U_1\cong \overrightarrow U_1\oplus \overleftarrow U_1
,\quad
\overrightarrow U_{1,i}=\bigoplus_{i\to j\in E}(V''_j)^{\oplus|\bfc_{ji}|}
,\quad
\overleftarrow U_{1,i}=\bigoplus_{i\leftarrow j\in E}(V''_j)^{\oplus|\bfc_{ji}|}$$
We consider the partial dual $X_1$ and $X_2$ of the $I$-graded vector spaces $\tilde X_1$ and $\tilde X_2$ given by
\begin{align}\label{K-K'}
X_1&=\bigoplus_{i\in I}X_{1,i}=\Hom_I(\overrightarrow U_1,V')^\sharp\oplus\Hom_I(\overleftarrow U_1,V')
,\\
X_2&=\bigoplus_{i\in I}X_{2,i}=\Hom_I(V'',V')^\sharp\oplus\Hom_I(V'',V').
\end{align}
We abbreviate
\begin{align*}
z_1&=z_{D\,,\,M'\oplus M''\subset N}
&
z_2&=z_{G'\,,\,M'\subset M'\oplus X_1}
&
z_3&=z_{G'\,,\,N'\subset N'\oplus X_2}
&
\overline\phi_2&=(z_2)^*\circ\phi_2
\\
\iota_1&=\iota_{D\subset G\,,\,N}
&
\phi_2&=\phi_{G',L,M'\oplus X_1}
&
\phi_3&=\phi_{G',L,N'\oplus X_2}
&
\overline\phi_3&=(z_3)^*\circ\phi_3
\end{align*}
Before applying the morphism $\varepsilon''$ in \eqref{eps1}, we localize the character ring of $T'\times T''$
at the multiplicative set 
\[
S=\Big\langle 1-\zeta^m \frac{\cbfw'_{i,r}}{\cbfw''_{i,s}}\,,\,
1-\zeta^m \frac{\cbfw''_{i,s}}{\cbfw'_{i,r}}\,:\,i,r,s,\ m\in\bbZ\Big\rangle.
\]
Let $S'$ be the multiplicative set 
$$S'=\Big\langle 1-\zeta^m (\cbfw'_{i,r})^{\pm1}
\,,\,
1-\zeta^m \frac{\cbfw'_{i,r}}{\cbfw'_{i,t}}
\,:\,
r\ne t
\,,\,
m\in\bbZ\Big\rangle$$
The specialization $\cbfw''_{i,s}\mapsto\zeta_i^{2\gamma''_{i,s}}$ sends the generators of
$S$ to units in $(S')^{-1}R_{\dot T'}$.
Every weight of $X_1$ or $X_2$ involves one character
$(\cbfw'_{i,r})^{\pm1}$ of $T'$ and one character of $U_1$ or $V''$.
By \eqref{chi-chi}, after specialization, the latter becomes an
integral power of $\zeta$. Thus the corresponding Euler factors
are $1-\zeta^m(\cbfw'_{i,r})^{\pm1}$ and are invertible in $(S')^{-1}R_{\dot T'}$.
Recall that
\[
\begin{aligned}
\overline\phi_2=(z_2)^*\circ\phi_2:
\mathcal A_{G',L}\longrightarrow\mathcal A_{G',M'},\quad
\overline\phi_3=(z_3)^*\circ\phi_3:
\mathcal A_{G',L}\longrightarrow\mathcal A_{G',N'}.
\end{aligned}
\]
By \eqref{P2}, after localization at $S'$, the maps
$(z_2)^*$ and $(z_3)^*$ for the abelian Coulomb branches with gauge group $T'$ are invertible.
 Formula \eqref{P1}
and Lemma~\ref{lem:surjectivity} extend these inverses
to the $G'$-algebras. Since $\phi_2$ and $\phi_3$
are isomorphisms, so are also $\overline\phi_2$ and
$\overline\phi_3$ after localization.

We check the determinant cover in the Kunneth map
$\kappa$ of Proposition~\ref{prop:Kunneth}. On a vertex with both
blocks nonzero, the product cover has square roots
$$(\delta'_i)^2=\prod_r \cbfw'_{i,r}
,\quad
(\delta''_i)^2=\prod_s \cbfw''_{i,s}.$$ 
The diagonal $\mu_2$ in \S\ref{sec:K}
acts by $(\delta'_i,\delta''_i)\mapsto(-\delta'_i,-\delta''_i)$.
The invariant ring is the inverse image Levi cover, with
$\delta_i=\delta'_i\delta''_i$.
By \eqref{epsilon2}, the map $\varepsilon''$ sends $\cbfw''_{i,s}$ to
$\zeta_i^{2\gamma''_{i,s}}$. On the determinant cover we use
\[
\varepsilon''(\delta''_i)=\prod_s\upsilon^{2d_i\gamma''_{i,s}},
\quad \upsilon^2=\zeta.
\]
The square of $\varepsilon''(\delta''_i)$ is $\prod_s\zeta_i^{2\gamma''_{i,s}}$. 
Thus $\delta_i=\delta'_i\delta''_i$ is sent to
$\prod_s\upsilon^{2d_i\gamma''_{i,s}}\delta'_i$.
All inverted factors are $K$-trivial in the sense of \S\ref{sec:K}. 
Hence, the map
$(\id\otimes\varepsilon'')\kappa$ is defined after the 
localization, and we may form the algebra homomorphism
\begin{align}\label{diag5}
\varepsilon_{\loc}
 =\overline\phi_3\overline\phi_2^{-1}
 (\id\otimes\varepsilon'')\kappa(z_1)^*(\iota_1)_*^{-1}:
 \calA_\mu^\rho\longrightarrow\calA_{\mu'}^{\rho'}[(S')^{-1}].
\end{align}
In particular
only the stated localization is specialized.

We next prove that \eqref{diag5} has unlocalized image and is onto.
Let $\eta$ be a minuscule cocharacter of $G$. Decompose its Weyl orbit
into Levi orbits as in \eqref{P1} before applying $\varepsilon''$.
A term with representative $\nu'\oplus\nu''$ is killed if
$\nu''\ne0$, by \eqref{epsilon2}. Thus
\begin{align}\label{form0}
(\frakS_G\eta)\cap(\Lambda_{T'}\times\{0\})=\emptyset
\quad\Longrightarrow\quad
\varepsilon_{\loc}(\bfM_{G,N}^\eta(f))=0.
\end{align}
If this intersection is nonempty, its elements form one $\frakS_{G'}$-orbit.
Choose a representative $\eta'\oplus0$ and $\tau\in\frakS_G$
with $\tau\eta=\eta'\oplus0$. Replace the function $f$ by
$\tau f$ and henceforth write $\eta$ for $\eta'$.
For the minuscule generators we may take each coordinate of $\eta_i$
in $\{0,1\}$ or in $\{-1,0\}$, allowing different signs at different
vertices. The individual cocharacters $\omega_{i,\pm1}$ already suffice
to generate the algebra, by the proof of \cite[Prop.~4.2.2]{VV25}.

We define 
$$D_1=\Hom_I(\overrightarrow U_1,V')\subset\tilde X_1
,\quad
D_2=\Hom_I(V'',V')\subset\tilde X_2$$ 
where $D_2$ is the {first} summand of $\tilde X_2$.
These are precisely the summands dualized in $\phi_2$ and $\phi_3$.
Let
\[
d_{1,\eta}=b_{T',D_1}^\eta\big|_{\chi_1},\quad
d_{2,\eta}=b_{T',D_2}^\eta\big|_{\gamma''}
\]
be the restrictions of the functions introduced in \eqref{b0}.
Both $d_{j,\eta}$ are invertible. 
The following is proved in Appendix~\ref{sec:c}.

\begin{Lemma}\label{lem:onto}
We have
\begin{align*}
\Wedge_{G,\eta\oplus0}\big|_{T'\times\gamma''}
 =u_\eta\,\Wedge_{G',\eta}\,
          \Wedge_{T'\times\chi_2,X_2,\eta},\quad
\Wedge_{T'\times T'',M,\eta\oplus0}\big|_{T'\times\gamma''}
 =\Wedge_{T'\times\chi_1,X_1,\eta}
\end{align*}
where 
\[
u_\eta=\prod_{i,r,s}\Big(\frac{-\zeta_i^{2\gamma''_{i,s}}}{\cbfw'_{i,r}}\Big)^{\eta_{i,r}}.
\]
The elements $u_\eta,d_{1,\eta},d_{2,\eta}$ are invariant under
$\frakS_{G'_\eta}$ and satisfy $v_{\sigma\eta}=\sigma(v_\eta)$
for $\sigma\in\frakS_{G'}$.
\end{Lemma}

Put $c_\eta=d_{2,\eta}(d_{1,\eta})^{-1}(u_\eta)^{-1}$.
Applying \eqref{P1}, \eqref{P2} and \eqref{Fourier} to \eqref{diag5} gives
\begin{align}\label{form1}
\begin{split}
(\iota_{T'\subset G',N'})_*^{-1}
 \varepsilon_{\loc}(\bfM_{G,N}^{\eta\oplus0}(f))
 =\sum_{\sigma\in\frakS_{G'}/\frakS_{G'_\eta}}
 \bfM_{T',N'}^{\sigma\eta}
 \left(\sigma\left(c_\eta\,
       f\big|_{T'\times\gamma''}\,\Wedge_{G',\eta}^{-1}\right)\right).
\end{split}
\end{align}
All factors in the parentheses, including $c_\eta$, are acted on by
$\sigma$. The Weyl character formula identifies the right side with
\[
\bfM_{G',N'}^\eta
 \left(c_\eta f\big|_{G'_\eta\times\gamma''}\right).
\]
This proves that the images of the minuscule generators are unlocalized,
and hence define a map 
$$\varepsilon:\calA_\mu^\rho\to\calA_{\mu'}^{\rho'}.$$

For the surjectivity, note that the specialization
\[
R_{G_{\eta\oplus0}}\longrightarrow R_{G'_\eta},\quad
f\longmapsto f\big|_{G'_\eta\times\gamma''}
\]
is onto. 
As $c_\eta$ is an invertible element of $R_{G'_\eta}$, every target function
 lifts after multiplication by $c_\eta^{-1}$.
Lemma~\ref{lem:surjectivity} now proves surjectivity of $\varepsilon$.

At charge zero all Euler and Fourier factors are $1$, so
\begin{align}\label{form2}
\varepsilon(\bfM_{G,N}^0(f))
 =\bfM_{G',N'}^0(f|_{G'\times\gamma''}).
\end{align}
In particular \eqref{formula-A2} specializes to
\begin{align}\label{A-A}
\varepsilon(A_i^+(u))=A_i^{\prime+}(u)\,a_{\gamma_i''}(u).
\end{align}
Using \eqref{psi-A} and \eqref{Z-A-gamma} gives
\[
 \varepsilon\Psi(\psi_i^+(u))
 =\frac{Z_{\rho,\gamma'',i}(u)}{Z_{\rho',i}(u)}
       \Psi'(\psi_i^+(u))
 =c''_i\Psi'(\psi_i^+(u)),
\]
where $\Psi'$ is the target truncation map. Likewise,
$\varepsilon\Psi(\phi_i^+)=\zeta_i^{\|\gamma_i''\|}\Psi'(\phi_i^+)$
by the determinant-square-root formula; the minus branch follows
from the central relation. These are precisely the Cartan constants
of $c''Z$. The minuscule formulas preserve highest weight
degree, and surjectivity preserves simplicity. Hence pullback sends
$L(Z)$ to $L(c''Z)$, whose normalized monomial is unchanged.
\end{proof}

\begin{Remark}\label{prop:fusion}
Let us also quote the following useful result.
We do not write the proof here.
Let 
$$\rho'\in{}^0\!\Lambda_{\lambda'}^+
,\quad
\rho''\in{}^0\!\Lambda_{\lambda''}^+
,\quad
\rho=\rho'\oplus\rho''
,\quad
\lambda=\lambda'+\lambda''
,\quad
\alpha=\alpha'+\alpha''.$$
Then $\bmu=\bmu'+\bmu''$ by \eqref{blam}.
Further, the following holds
\begin{align}\label{fusion}L(Z')\in\scrO_{\bmu'}^{\rho'}
\,,\,
L(Z'')\in\scrO_{\bmu''}^{\rho''}
\Rightarrow
L(Z'Z'')\in\scrO_{\bmu}^{\rho}.\end{align}
\end{Remark}

\appendix

\bigskip\section{Morita equivalence}\label{sec:Morita}

\medskip\subsection{The equivalence}
All modules in this appendix are left modules. We allow algebras with
local units: thus
$\T=\bigoplus_{d,d'\in J}\e_d\T\e_{d'}$ and
$\bfT=\bigoplus_{v,v'\in\scrP}e_v\bfT e_{v'}$, where the
idempotents are pairwise orthogonal, and modules are unitary,
$M=\bigoplus_d\e_dM$ or $M=\bigoplus_ve_vM$.
The sets $J$ and $\scrP$ need not be finite. Infinite sums of the
specified idempotents are multiplier idempotents, acting on a module
componentwise; every multiplication of elements involves only finitely
many summands. Tensor products below are balanced over the displayed
algebra, also in this locally unital setting.

Fix a surjection $\pi:\scrP\to J$. For a repeated index $\pi(v)$,
regard its occurrences as distinct objects: the algebra
$\bigoplus_{v,v'}\e_{\pi(v)}\T\e_{\pi(v')}$ has finite support
matrix multiplication. This convention is essential in the following
compatibility hypothesis.

\begin{Proposition}\label{prop:1}
Suppose there are nonzero finite dimensional spaces $V_v$ and
isomorphisms
\begin{equation}\label{Phi}
 \e_{\pi(v)}\T\e_{\pi(v')}
 \cong e_v\bfT e_{v'}\otimes\operatorname{Hom}_{\bbC}(V_{v'},V_v)
\end{equation}
which preserve composition, including the identity at each object.
Then $\T$ and $\bfT$ have equivalent categories of unitary modules.
\end{Proposition}

Choose a section $\sigma:J\to\scrP$ and a rank-one projection
$p_d\in\operatorname{End}(V_{\sigma(d)})$ for every $d$.
Let $\omega_d\in\e_d\T\e_d$ correspond to
$e_{\sigma(d)}\otimes p_d$, and put
\[
 \theta=\sum_de_{\sigma(d)},\quad \omega=\sum_d\omega_d.
\]
Choose a nonzero vector in each line $\operatorname{im}p_d$.
These choices identify the one dimensional spaces
$\operatorname{Hom}(\operatorname{im}p_{d'},\operatorname{im}p_d)$
compatibly with composition.

\begin{Lemma}\label{lem:2}
The idempotents $\theta$ and $\omega$ are full, and there is an
algebra isomorphism
\[
 A:=\theta\bfT\theta\cong\omega\T\omega.
\]
Consequently $M\mapsto\theta M$ and $N\mapsto\omega N$ are
Morita equivalences with $A$-modules.
\end{Lemma}

\begin{proof}
Taking the rank-one corners of \eqref{Phi} gives the displayed
isomorphism, with multiplication preserved by the choices of vectors.
Matrix units in
$\e_d\T\e_d\cong e_{\sigma(d)}\bfT e_{\sigma(d)}
\otimes\operatorname{End}(V_{\sigma(d)})$
express $\e_d$ as a finite sum of elements of $\T\omega_d\T$.
Hence $\omega$ is full.
To prove fullness of $\theta$, set
$\mathcal C=\bigoplus_{v,v'}\e_{\pi(v)}\T\e_{\pi(v')}$.
Selecting the objects $\sigma(d)$ is a full corner of $\mathcal C$:
the identity of the object $v$ factors through its duplicate
$\sigma(\pi(v))$. Under \eqref{Phi} this expresses
$e_v\otimes\operatorname{id}_{V_v}$ through the selected objects.
Taking matrix coefficients gives $e_v\in\bfT\theta\bfT$.
Thus $\theta$ is full as well. For a full (possibly multiplier)
idempotent $e$, multiplication gives
$$Re\otimes_{eRe}eR\cong R,\quad eR\otimes_RRe\cong eRe.$$
These identities prove the asserted equivalences.
\end{proof}

In particular, the correct $(\bfT,\T)$- and $(\T,\bfT)$-bimodules
are
\begin{align}\label{Morita-PQ}
 P=\bfT\theta\otimes_A\omega\T,
 \quad Q=\T\omega\otimes_A\theta\bfT.
\end{align}
They satisfy 
$$P\otimes_\T Q\cong\bfT
,\quad
Q\otimes_\bfT P\cong\T.$$
Thus the mutually inverse equivalences
are $\Phi(M)=P\otimes_\T M$ and
$\Psi(N)=Q\otimes_\bfT N$, proving Proposition~\ref{prop:1}.
In the geometric application they preserve the corresponding finitely generated, locally finite
nilpotent categories. Here locally finite means that each specified
idempotent subspace is finite dimensional; it does not mean that a
module for an infinite position-labelled algebra is finite dimensional
as a vector space.

\medskip\subsection{Transporting the restriction and induction functors $E$, $F$ by the equivalence}
\label{sec:Morita-functors}
For every $\alpha\in\bbN I$ choose algebras
$\T_\alpha,\bfT_\alpha$ as above and equivalence bimodules
$P_\alpha,Q_\alpha$. Fix $i\in I$, write
$\beta=\alpha+\delta_i$, and suppose we have a specified algebra map
\[
 \phi_{i,\alpha}:\T_\alpha\longrightarrow
 f_{i,\alpha}\T_\beta f_{i,\alpha}.
\]
It preserves local units and sends the source identity, when present,
to $f_{i,\alpha}$. Define
\[
 B^E_{i,\alpha}={}_{\phi_{i,\alpha}}(f_{i,\alpha}\T_\beta),
 \quad
 B^F_{i,\alpha}=(\T_\beta f_{i,\alpha})_{\phi_{i,\alpha}}.
\]
The first is a $(\T_\alpha,\T_\beta)$-bimodule and the second a
$(\T_\beta,\T_\alpha)$-bimodule; their indicated actions use
$\phi_{i,\alpha}$. Set
$$E_{i,\alpha}=B^E_{i,\alpha}\otimes_{\T_\beta}-
,\quad
F_{i,\alpha}=B^F_{i,\alpha}\otimes_{\T_\alpha}-.$$

\begin{Proposition}\label{prop:2}
Under these Morita equivalences, the transported functors are
represented by
\begin{align}\label{Morita-transport}
 \mathcal B^E_{i,\alpha}
 =P_\alpha\otimes_{\T_\alpha}B^E_{i,\alpha}
                 \otimes_{\T_\beta}Q_\beta,\quad
 \mathcal B^F_{i,\alpha}
 =P_\beta\otimes_{\T_\beta}B^F_{i,\alpha}
                 \otimes_{\T_\alpha}Q_\alpha.
\end{align}
\end{Proposition}

\begin{proof}
Substitute $P\otimes_\T-$ and $Q\otimes_\bfT-$ into
$\Phi_\alpha E_{i,\alpha}\Psi_\beta$ and
$\Phi_\beta F_{i,\alpha}\Psi_\alpha$, and associate the balanced
tensor products. The outer factors supply exactly the source and
target actions in \eqref{Morita-transport}.
\end{proof}

For example, if $a=\theta e=e\theta$ in
$A=\theta\bfT\theta$, then
\[
 \theta\bfT e\theta=Aa,\quad
 \theta e\bfT\theta=aA.
\]
These are respectively a left and a right ideal. They are not
interchangeable, and $eN$ is naturally an $e\bfT e$-module;
a $\bfT_\alpha$-action on it requires a specified map
$\bfT_\alpha\to e\bfT_\beta e$.

\begin{Remark}
Different sections and rank one projections produce equivalent
module categories. 
In the geometric application we use the convolution bimodules
\eqref{Morita-geometric} associated with the refinement of $\bbZ$-flags into complete flags in \eqref{pi},
see \cite[proof of Prop.~2.1.4, (2.1.38), (2.1.42) and (2.2.19)]{VV25}.
Their action on simple perverse-sheaf labels is then fixed. 
\end{Remark}

\bigskip\section{Proof of Lemma \ref{lem:Fourier1}}\label{sec:b}

\setcounter{equation}{0}
\renewcommand{\theequation}{\thesection.\arabic{equation}}

Assume that $H$ is a torus. Euler classes and determinants are
multiplicative for direct sums. Thus, for $X=X_1\oplus X_2$ and
$Y=X_1\oplus X_2^\sharp$, the $X_1$-factors cancel in the quotient of
the multiplication constants. It suffices to prove
\begin{align}\label{b1}
\frac{a_{H,X_2}^{\gamma,\eta}}{a_{H,X_2^\sharp}^{\gamma,\eta}}
=b_{H,X_2}^{\gamma,\eta},
\quad
b_{H,X_2}^{\gamma,\eta}
=b_{H,X_2}^{\gamma}D_\gamma(b_{H,X_2}^{\eta})
(b_{H,X_2}^{\gamma+\eta})^{-1}.
\end{align}
We compute the ratio in the fraction field, and then use the
resulting identity in the representation ring.

Fix one weight of multiplicity $m$ in $X_2$ and write its loop
weights as $\cbfw_\lambda\bfzeta^{2c(n)}$, where $c(n)=c_0+\delta n$.
For a framing weight at $i$ take $\delta=d_i$, $c_0=0$ and
$a=(\lambda,\gamma_i)$, $b=(\lambda,\eta_i)$.
For an arrow $h:i\to j$ take
\[
\delta=d_{ij},\quad c_0=d_i+b_{ij}+\sigma_h,\quad
 a=-\bfc_{ji}(\lambda,\gamma_i)-\bfc_{ij}(\lambda,\gamma_j),
\]
and define $b$ by replacing $\gamma$ with $\eta$. In each case $a$
is the integral shift of this weight lattice under $z^\gamma$.
Put
\[
 t_n=\cbfw_\lambda^{-1}\bfzeta^{-2c(n)},\quad
 P(a)=\prod_{a\leqslant n<0}(1-t_n)^m,\quad
 B(a)=\prod_{a\leqslant n<0}(-t_n)^m.
\]
A product over an empty interval is $1$. Thus $P(a)$ is the Euler
factor of the corresponding summand of $(X_2)_\gamma$, $B(a)$ is
its signed inverse determinant, and $D_\gamma(t_n)=t_{n+a}$.
The contribution to $a_{H,X_2}^{\gamma,\eta}$ is
$P(a)D_\gamma(P(b))/P(a+b)$.

For integers $a,b$, define the finite interval
\begin{align}\label{b2}
J(a,b)=
\begin{cases}
\{n\in\bbZ\,;\,\max(0,a+b)\leqslant n<a\},&a>0>b,\\
\{n\in\bbZ\,;\,a\leqslant n<\min(0,a+b)\},&a<0<b,\\
\varnothing,&ab\geqslant0.
\end{cases}
\end{align}
Cancelling intervals gives
\begin{align}\label{b3}
\frac{P(a)D_\gamma(P(b))}{P(a+b)}
=\prod_{n\in J(a,b)}(1-t_n)^m,\quad
\frac{B(a)D_\gamma(B(b))}{B(a+b)}
=\prod_{n\in J(a,b)}(-t_n)^m.
\end{align}
For example, when $a<0<b$, the first numerator contributes
$[a,0)$ and the denominator cancels $[a+b,0)$ if $a+b<0$;
this gives the second interval in \eqref{b2}. The other
opposite-sign case gives $[\max(0,a+b),a)$, so both signs are covered.

Under partial duality, the charge shifts become $-a,-b$ and the
loop weights are reflected by $n\mapsto-n-1$. For framing weights
this uses the additional factor $\bfzeta^{2d_i}$ in $X_i^\sharp$.
For arrow weights it follows from
\[
 c_h(n)+c_{h^\vee}(-n-1)=0,
 \quad c_h(n)=d_i+b_{ij}+\sigma_h+d_{ij}n.
\]
Consequently the dual contribution, after reindexing
$J(-a,-b)$ by this reflection, is
\begin{align}\label{b4}
\prod_{n\in J(a,b)}(1-t_n^{-1})^m.
\end{align}
The identity $1-t=-t(1-t^{-1})$, together with \eqref{b3},
proves \eqref{b1} for this weight. Multiplying over all weights
proves it for $X_2$.

Since $a_{H,X}^{\gamma,\eta}
=a_{H,X_1}^{\gamma,\eta}a_{H,X_2}^{\gamma,\eta}$ and similarly for
$Y$, Proposition \ref{prop:Abelian} now shows that
\[
\bfM_{H,X}^\gamma(f)\longmapsto
\bfM_{H,Y}^\gamma(b_{H,X_2}^\gamma f)
\]
preserves multiplication. Its inverse multiplies the charge-$\gamma$
coefficient by $(b_{H,X_2}^\gamma)^{-1}$, which is again a Laurent
unit. These maps fix the coefficient ring and commute with the
specialization at $(\zeta,\rho)$. This proves the lemma, including
the case $X_2=0$, when the map is the identity.

\renewcommand{\theequation}{\thesubsection.\arabic{equation}}
\setcounter{equation}{0}

\bigskip\section{Proof of Lemma \ref{lem:onto}}\label{sec:c}

Put $x_{i,r}=\cbfw'_{i,r}$ and $y_{i,s}=\zeta_i^{2\gamma''_{i,s}}$.
Write $\epsilon=\eta_{i,r}\in\{-1,0,1\}$. 
All Euler factors below are
computed from \eqref{X-gamma} and \eqref{Lambda1}-\eqref{Lambda3}.

\medskip\subsection{Gauge roots and the two auxiliary framing summands}
For one character $x$ of $V'$ and one character $y$ of $V''$, we have
\[
\begin{array}{c|ccc}
\epsilon&1&-1&0\\ \hline
\Wedge_G/\Wedge_{G'}&1-y/x&1-x/y&1\\
\Wedge_{X_2}&1-x/y&1-y/x&1.
\end{array}
\]
To check the second row, the dualized summand of $X_2$ has flavour
$\gamma''$ and loop shift $d_i$; for $\epsilon=1$ its quotient
in \eqref{X-gamma} has weight $y/x$. The unchanged summand has
flavour $\gamma''-1$; for $\epsilon=-1$ its quotient has weight
$x/y$, because the flavour shift cancels the loop factor
$\zeta_i^{-2}$. The other summand contributes zero in each case.
Thus the quotient of the two rows is $(-y/x)^\epsilon$.
Taking the product proves the first identity, for positive and negative
charges and any mixture of signs at distinct vertices.

\medskip\subsection{Arrow factors}
Fix an arrow $h:i\to j$, put $g=d_{ij}$, and let $b=b_{ij}$.
The cross matter has two summands, each involving just one remaining
gauge space. Its nonzero quotient weights are as follows:
\[
\begin{array}{c|c|c}
\text{summand}&\text{charge}&\text{weights}\\ \hline
\Hom(V'_i,V''_j)&\eta_{i,r}=1&
 (y_{j,s}/x_{i,r})\zeta^{b+2d_j-2d_i+2gn},\quad
          0\leqslant n<d_i/g\\[2pt]
\Hom(V''_i,V'_j)&\eta_{j,r}=-1&
 (x_{j,r}/y_{i,s})\zeta^{b+2gn},\quad
          0\leqslant n<d_j/g.
\end{array}
\]
For the opposite sign or charge zero the corresponding quotient is
zero. The exponents follow by taking the negative part of the loop
lattice with offset $d_i+b+\sigma_h=d_j+b/2$ in \eqref{loop2}.

For the outgoing dualized summands of $X_1$, substitution of
$\chi_1$ gives the first row with $2d_jn$ instead of $2gn$.
These multisets agree: if $d_j\ne g$, then $|\bfc_{ji}|=d_i/g=1$.
For the incoming unchanged summands, the weights after substitution
are
\[
 (x_{j,r}/y_{i,s})\zeta^{-b-2d_i n},\quad
 1\leqslant n\leqslant|\bfc_{ij}|=d_j/g.
\]
Reverse this index. If $d_i=g$, use $b=-d_id_j/g$ to obtain the
second row; if $d_i\ne g$, then $d_j/g=1$ and the equality is immediate.
This includes the triple edge in type $G_2$.
The quotient weight multisets for $M$ and $X_1$ therefore agree for
every signed minuscule generator, proving the second Euler identity.

Finally all products and determinants are defined on the corresponding
centralizer modules. They are invariant under the stabilizer of the
charge; permuting the remaining gauge coordinates sends the factor for
$\eta$ to that for $\sigma\eta$. 
\qed

\medskip

\centerline{\textbf{AI disclosure}}

\smallskip

The paper was written by us and all ideas are ours. AI (ChatGPT) 
was used for proofreading purposes and to improve the presentation.

\end{document}